\documentclass[14pt]{article}
\usepackage[a4paper, margin = 3cm]{geometry}
\usepackage{amsmath, amssymb, amsthm, bbm, tikz-cd, url, hyperref, stmaryrd}
\usepackage{cleveref}%, showlabels

\usepackage[affil-it]{authblk}

\DeclareSymbolFont{bbold}{U}{bbold}{m}{n}
\DeclareSymbolFontAlphabet{\mathbbold}{bbold}

\usepackage{amsmath, amsthm, stmaryrd, amsfonts, cleveref, tikz-cd, enumitem}

\newcommand{\ind}{\leavevmode{\parindent=15pt\indent}}

\usepackage{aliascnt}

\newcommand{\newsharedtheorem}[3]{%
  \newaliascnt{#1}{theorem}%
  \newtheorem{#1}[#1]{#2}%
  \aliascntresetthe{#1}%
  \Crefname{#1}{#2}{#3}%
  \expandafter\def\csname #1autorefname\endcsname{#2}%
}

\theoremstyle{plain} %Theorem, Lemma, Corollary, Proposition, Conjecture, Criterion, Assertion
\newtheorem{theorem}{Theorem}[section]
\newtheorem*{theorem*}{Theorem}
\newsharedtheorem{corollary}{Corollary}{Corollaries}
\newtheorem*{corollary*}{Corollary}
\newsharedtheorem{proposition}{Proposition}{Propositions}
\newtheorem*{proposition*}{Proposition}
\newsharedtheorem{lemma}{Lemma}{Lemmas}
\newtheorem*{lemma*}{Lemma}
\newsharedtheorem{fact}{Fact}{Facts}
\newtheorem*{fact*}{Fact}
\newsharedtheorem{conjecture}{Conjecture}{Conjectures}
\newtheorem*{conjecture*}{Conjecture}
\newsharedtheorem{criterion}{Criterion}{Criteria}
\newtheorem*{criterion*}{Criterion}
\newsharedtheorem{assertion}{Assertion}{Assertions}
\newtheorem*{assertion*}{Assertion}
\newsharedtheorem{lem_def}{Lemma-Definition}{Lemma-Definitions}
\newtheorem*{lem_def*}{Lemma-Definition}
\newsharedtheorem{prop_def}{Proposition-Definition}{Proposition-Definitions}
\newtheorem*{prop_def*}{Proposition_Definition}
\newsharedtheorem{thm_def}{Theorem-Definition}{Theorem-Definitions}
\newtheorem*{thm_def*}{Theorem-Definition}

\theoremstyle{definition} %Definition, Condition, Problem, Example, Exercise, Algorithm, Question, Axiom, Property, Assumption, Hypothesis
\newsharedtheorem{example}{Example}{Examples}
\newtheorem*{example*}{Example}
\newsharedtheorem{examples}{Examples}{Examples}
\newtheorem*{examples*}{Examples}
\newsharedtheorem{definition}{Definition}{Definitions}
\newtheorem*{definition*}{Definition}
\newsharedtheorem{condition}{Condition}{Conditions}
\newtheorem*{condition*}{Condition}
\newsharedtheorem{problem}{Problem}{Problems}
\newtheorem*{problem*}{Problem}
\newsharedtheorem{exercise}{Exercise}{Exercises}
\newtheorem*{exercise*}{Exercise}
\newsharedtheorem{algorithm}{Algorithm}{Algorithms}
\newtheorem*{algorithm*}{Algorithm}
\newsharedtheorem{subroutine}{Subroutine}{Subroutines}
\newtheorem*{subroutine*}{Subroutine}
\newsharedtheorem{question}{Question}{Questions}
\newtheorem*{question*}{Question}
\newsharedtheorem{axiom}{Axiom}{Axioms}
\newtheorem*{axiom*}{Axiom}
\newsharedtheorem{property}{Property}{Properties}
\newtheorem*{property*}{Property}
\newsharedtheorem{assumption}{Assumption}{Assumptions}
\newtheorem*{assumption*}{Assumption}
\newsharedtheorem{hypothesis}{Hypothesis}{Hypotheses}
\newtheorem*{hypothesis*}{Hypothesis}

\theoremstyle{remark} %Remark, Note, Notation, Claim, Summary, Acknowledgment, Case, Conclusion
\newsharedtheorem{remark}{Remark}{Remarks}
\newtheorem*{remark*}{Remark}
\newsharedtheorem{note}{Note}{Notes}
\newtheorem*{note*}{Note}
\newsharedtheorem{scholium}{Scholium}{Scholia}
\newtheorem*{scholium*}{Scholium}
\newsharedtheorem{notation}{Notation}{Notations}
\newtheorem*{notation*}{Notation}
\newsharedtheorem{claim}{Claim}{Claims}
\newtheorem*{claim*}{Claim}
\newsharedtheorem{summary}{Summary}{Summaries}
\newtheorem*{summary*}{Summary}
\newsharedtheorem{acknowledgment}{acknowledgment}{acknowledgments}
\newtheorem*{acknowledgment*}{acknowledgment}
\newsharedtheorem{acknowledgement}{acknowledgement}{acknowledgements}
\newtheorem*{acknowledgement*}{acknowledgement}
\newsharedtheorem{case}{Case}{Cases}
\newtheorem*{case*}{Case}
\newsharedtheorem{conclusion}{Conclusion}{Conclusions}
\newtheorem*{conclusion*}{Conclusion}
\makeatletter
\def\thmheadbrackets#1#2#3{%
  \thmname{#1}\thmnumber{\@ifnotempty{#1}{ }\@upn{#2}}%
  \thmnote{ {\the\thm@notefont[#3]}}}
\makeatother

\newtheoremstyle{brackets}% Name
  {}% space above
  {}% space below
  {\itshape}% body font
  {}% indent
  {\bfseries}% head font
  {.}% punctuation after head
  { }% space after head (has to be space or dimension!)
  {\thmheadbrackets{#1}{#2}{#3}}% head spec

\theoremstyle{brackets}
\newsharedtheorem{theorembrackets}{Theorem}{Theorems}
\newtheorem*{theorembrackets*}{Theorem}

\makeatletter
\def\thmheadnoparens#1#2#3{%
  \thmname{#1}\thmnumber{\@ifnotempty{#1}{ }\@upn{#2}}%
  \thmnote{ {\the\thm@notefont#3}}}
\makeatother

\newtheoremstyle{noparens}% Name
  {}% space above
  {}% space below
  {\itshape}% body font
  {}% indent
  {\bfseries}% head font
  {.}% punctuation after head
  { }% space after head (has to be space or dimension!)
  {\thmheadnoparens{#1}{#2}{#3}}% head spec

\theoremstyle{noparens}
\newsharedtheorem{theoremnoparens}{Theorem}{Theorems}
\newtheorem*{theoremnoparens*}{Theorem}

\usepackage{xparse}
\DeclareDocumentCommand{\newmathcommand}{mO{0}m}{%
  \expandafter\let\csname old\string#1\endcsname=#1
  \expandafter\newcommand\csname new\string#1\endcsname[#2]{#3}
  \DeclareRobustCommand#1{%
    \ifmmode
      \expandafter\let\expandafter\next\csname new\string#1\endcsname
    \else
      \expandafter\let\expandafter\next\csname old\string#1\endcsname
    \fi
    \next
  }%
}

\newmathcommand{\H}{{\mathbb{H}}}

\newmathcommand{\L}{\mathbb{L}}

\newmathcommand{\O}{\mathbb{O}}
\newmathcommand{\P}{\mathbb{P}}

\newcommand{\R}{\mathbb{R}}
\newmathcommand{\S}{\mathbb{S}}

\newcommand{\Z}{\mathbb{Z}}
\newcommand{\Ac}{\mathcal{A}}

\newcommand{\Ec}{\mathcal{E}}
\newcommand{\Fc}{\mathcal{F}}

\newcommand{\Lc}{\mathcal{L}}

\newcommand{\Pc}{\mathcal{P}}

\newcommand{\Rc}{\mathcal{R}}

\DeclareMathOperator{\spn}{span}

\newmathcommand{\deg}{\operatorname{deg}}

\DeclareMathOperator{\Aut}{Aut}

\DeclareMathOperator{\cl}{cl}

\DeclareMathOperator{\Int}{Int}

\newmathcommand{\Big}{{\mathrm{Big}}}

\DeclareMathOperator{\argmax}{argmax}
\DeclareMathOperator{\argmin}{argmin}
\DeclareMathOperator{\co}{co}

\DeclareMathOperator{\aut}{\mathfrak{a}\mathfrak{u}\mathfrak{t}}

\newmathcommand{\div}{\operatorname{div}}

\newmathcommand{\char}{\operatorname{char}}

\DeclareMathOperator{\PrBands}{PrBands}
\DeclareMathOperator{\JBands}{JBands}
\DeclareMathOperator{\Fix}{Fix}
\DeclareMathOperator{\Id}{Id}

\newmathcommand{\unr}{\mathrm{unr}}

\DeclareMathOperator{\GL}{GL}

\newmathcommand{\Un}{\operatorname{Un}}

\newmathcommand{\sl}{\mathfrak{s}\mathfrak{l}}
\newcommand{\gl}{\mathfrak{g}\mathfrak{l}}

\newmathcommand{\un}{\mathfrak{u}}
\newmathcommand{\su}{\mathfrak{s}\mathfrak{u}}

\makeatletter
\renewcommand{\@cite}[2]{[{#1\if@tempswa ,\nobreakspace #2\fi}]}
\makeatother

\makeatletter
\def\@maketitle{%
  \newpage
  \null
  \vskip 2em%
  \begin{center}%
  \let \footnote \thanks
    {\Large\bfseries \@title \par}%
    \vskip 1.5em%
    {\normalsize
      \lineskip .5em%
      \begin{tabular}[t]{c}%
        \@author
      \end{tabular}\par}%
    \vskip 1em%
    {\normalsize \@date}%
  \end{center}%
  \par
  \vskip 1.5em}
  
\makeatother

\title{\sc \huge On the isometry groups of \\ Hilbert and Thompson geometries}

\author{Bas Lemmens%
\thanks{Email: \texttt{b.Lemmens@kent.ac.uk}}}
\affil{School of Engineering, Mathematics and Physics, University of Kent,  Canterbury CT2
7NX, UK}

\author{Mark Roelands%
\thanks{Email: \texttt{m.roelands@math.leidenuniv.nl}}}
\affil{Mathematical Institute, Leiden University, 2300 RA Leiden,
The Netherlands}

\author{Samuel Tiersma%
\thanks{Email: \texttt{s.j.tiersma@math.leidenuniv.nl}}}
\affil{Mathematical Institute, Leiden University, 2300 RA Leiden,
The Netherlands}

\author{Cormac Walsh%
\thanks{Email: \texttt{cormac.walsh@inria.fr}}}
\affil{Inria and CMAP, \'Ecole Polytechnique, CNRS, 91128, Palaiseau, France}

\begin{document}

\maketitle
\vspace{-5mm}
\date{}
\vspace{-5mm}

\begin{abstract}
\noindent We determine the isometry groups of Hilbert and Thompson geometries of arbitrary dimension: each surjective isometry of Hilbert's projective metric on $\P(C)$ is induced either by a gauge-preserving or a gauge-reversing bijection of $C$, while each surjective Thompson isometry arises as the product of a gauge-preserving and a gauge-reversing bijection. We hence obtain an equivalence of categories between pointed symmetric complete Hilbert geometries and unital JB-algebras. Finally, we show that the Hilbert and Thompson isometry groups have a natural structure of a Banach--Lie group, confirming a conjecture by de la Harpe.
\end{abstract}



\section{Introduction}\label{IntroSec}
David Hilbert introduced his eponymous metric in an 1894 letter to Felix Klein \cite{HilbLinie}. Classically, Hilbert's metric is defined on a non-empty convex bounded open subset $\Omega \subset \R^n$. The line $L$ through two distinct points $p, q \in \Omega$ intersects the boundary of $\Omega$ in two points $a$ and $b$, where we assume that $p$ lies between $a$ and $q$. The \emph{Hilbert distance} $d_H(p, q)$ is then defined as the logarithm of the cross ratio $(a, p, q, b)>1$, that is,
\begin{equation}
    d_H(p, q) := \log (a, p, q, b ) = \log \frac{|aq||bp|}{|ap||bq|}.
\end{equation}
Hilbert's metric has been extensively studied from the point of view of Finsler and metric geometry \cite{Funk29, Ber29, Buse70} and gives a solution to Hilbert's fourth problem \cite{HilProb, Handbook}. Further, it has found applications e.g.\ in the spectral theory of (non-)linear operators on cones, ergodic theory and fractal geometry, see
\cite{Garrett, Samelson57, Nuss88, Car95, Metz05, LemNussPF} and references therein.\\
\ind More generally, Hilbert's metric is well-defined on a non-empty subset $\Omega$ of a projective space $\P(V)$ provided that for each line $L$ in $\P(V)$ meeting $\Omega$, the intersection $\Omega \cap L$ is a connected, open subset of $L$ having two distinct boundary points. We call such a set $\Omega \subset \P(V)$ a \emph{Hilbert geometry}.\\
\ind Let $\Aut(\Omega, d_H)$ be the \emph{Hilbert isometry group} consisting of bijections $f\colon \Omega \to \Omega$ such that $$d_H(f(p), f(q))=d_H(p, q)\quad \quad \text{ for all }p,q \in \Omega.$$ The group $\Aut(\P(V), \Omega)$ consisting of all projective automorphisms of $\P(V)$ leaving $\Omega$ stable may be viewed as a subgroup of $\Aut(\Omega, d_H)$.\\
%Exceptional isometries
\ind De la Harpe initiated the study of the isometry groups of Hilbert geometries in \cite{DlH}. He showed that if $\Omega \subset \R^n$ has strictly convex closure, then $\Aut(\P(V), \Omega) = \Aut(\Omega, d_H)$, but that simplices in $\R^n$ admit additional Hilbert isometries.
The Hilbert isometry group was determined for polyhedral $\Omega$ by the first and fourth authors in \cite{LemWalPoly} and for general finite-dimensional $\Omega$ by the fourth author in \cite{Walsh_2017}. We mention that Speer proved independently that $\Aut(\P(V), \Omega)$ has index at most $2$ in the full isometry group \cite{Speer}. Moreover, Matveev and Troyanov treated the $2$-dimensional case \cite{MatTroy}, while Bosché considered Euclidean Jordan algebras \cite{Bosche}.\\
\ind Birkhoff introduced the following model for Hilbert geometries. Let $C$ be a non-empty, convex cone in a real vector space $V$ that is absorbing at each of its points and does not contain any affine line. Then $V$ is Archimedeanly ordered by the cone $V_+ := \{x\in V: x + C \subset C\}$ and has $C$ as its set of strong order units; we call $(V, C)$ an \emph{order unit space}. For $x,y\in C$ there is a well-defined \emph{gauge function}
\begin{equation}\label{MintroDef}
    M(x/y) := \inf\{\alpha > 0: x \le \alpha y\} \in (0, \infty).
\end{equation}
Let $\P(C) := \{[x]: x \in C\}$ be the set of rays in $C$, where $[x] = \R_{>0} x$. Then \emph{Hilbert's projective metric} on $\P(C)$ is given by
\begin{equation}
d_H([x], [y]) := \log M(x/y) + \log M(y/x).
\end{equation}
Indeed, $\P(C) \subset \P(V)$ is a Hilbert geometry, and Hilbert's projective metric coincides with the cross-ratio definition given above. In fact, each Hilbert geometry arises from an order unit space $(V, C)$ in this way, cf.\ \Cref{HgOUSSec}, so we may assume without loss that $\Omega = \P(C) \subset \P(V)$.\\
\ind A bijection $S\colon C \to C$ is called \emph{gauge-preserving} resp. \emph{gauge-reversing} if for all $x,y \in C$,
\begin{equation}
    M(S(x)/S(y))=M(x/y) \quad \text{ resp. } \quad M(S(x)/S(y))=M(y/x).
\end{equation}
By a result of Noll and Sch\"affer \cite{NollSch77, Schaeffer2}, the gauge-preserving bijections of $C$ are precisely the restrictions to $C$ of linear order automorphisms of $(V, C)$. On the other hand, $C$ admits a gauge-reversing bijection if and only if the completion of $V$ is order isomorphic to a unital JB-algebra \cite{OCJB}. We will define JB-algebras in \Cref{JBSec}; suffice it to give here the principal example, which is the space of self-adjoint elements $\Ac_{sa} := \{x\in \Ac: x^*=x\}$ in a C*-algebra $\Ac$ endowed with the \emph{Jordan product} $x \circ y := \frac{1}{2}(xy+yx)$. A unital JB-algebra $A$ is an order unit space $(A, A^{\circ}_+)$, where $A^{\circ}_+$ is the set of invertible squares.\\
\ind Each gauge-preserving or gauge-reversing bijection of $C$ descends to a bijective Hilbert isometry of $\P(C)$. If $C$ is finite-dimensional, then all bijective Hilbert isometries of $\P(C)$ arise in this way \cite{Walsh_2017}. For infinite-dimensional cones $C$, this result had been known only in particular cases. The case where $C$ is the cone of positive-definite operators on a complex Hilbert space has been treated by Molnár in \cite{MolnarTPOS}. Wortel together with the first and second authors determined the Hilbert isometries for strictly convex cones and for $C(X)$ spaces in \cite{LemRoeWor17}, and for JBW-algebras in \cite{LRWJBW}. Later, 
Wortel and the second author dealt with all unital JB-algebras in \cite{RoeWorHi}.\\
\ind The main result of this article, proved as \Cref{Satz}, determines the isometry groups of arbitrary 
Hilbert geometries.

\begin{theorem}\label{IntroThm0}
Let $(V, C)$ be an order unit space. Each bijective isometry of Hilbert's projective metric on $\P(C)$ is induced by either a gauge-preserving or a gauge-reversing bijection of $C$.
\end{theorem}

%Since each gauge-preserving bijection of $C$ extends to an order automorphism of $(V, C)$, it follows that $\Aut(\P(V), \P(C))$ has index at most $2$ in the full isometry group.
We remark that Hilbert's projective metric has been defined more generally on a so-called \emph{part} of the positive cone of an Archimedean ordered vector space. Our theorem also covers this setting, because each part can be viewed as the open cone of an order unit space, namely the principal order ideal generated by any of its elements.\\
% \ind De la Harpe asked which Hilbert geometries $\Omega$ admit an exceptional Hilbert isometries that is not projective. In \Cref{properInclusion} we show that a complete Hilbert geometry $\P(C)$ admits such an exceptional Hilbert isometry if and only if $C$ is the open cone of a unital JB-algebra which has dimension at least $3$ and is not a spin factor (a JBW-factor of type $\mathrm{I}_2$).\\
% There exists an equivalence of categories
% \begin{equation*}
%     \{\text{pointed Hilbert geometries }\} \leftrightarrow \{{\text{order unit spaces}}\}.
% \end{equation*}
% and
% Since there exist (non-separable) complete order unit spaces without a strictly positive state, Hilbert's projective metric strictly generalizes the classical Hilbert metric on a domain.
% %The projection $\tau\colon V_\Omega \to \R$ is a strictly positive state with $\tau^{-1}(1) \cap C_\Omega \cong \Omega$. 
% It is a classical fact that a domain $\Omega$ admitting ... affinely isomorphic to a ball. Exceptional Hilbert isometries are induced by a gauge-reversing bijection.
\ind It is illuminating to reformulate our result in the language of symmetric spaces. %A metric space $(X, d)$ is called \emph{symmetric} if for each $p\in X$ there exists an involutive isometry $s_p\colon X \to X$ having $p$ as isolated fixed point.
Élie Cartan classified the hermitian symmetric spaces in the 1930s using Lie-algebraic techniques \cite{Car35}. Later, Koecher \cite{Koe} and Loos \cite{Loos1977lecturenotes} gave an algebraic classification of the hermitian symmetric spaces of non-compact type in terms of Jordan structures. Kaup showed that the category of all simply connected symmetric complex Banach manifolds with base-points is equivalent to the category of J*-triple systems \cite{Kaup77}. Analogously, we will prove that the symmetric complete Hilbert geometries have an algebraic classification in terms of unital JB-algebras. 

\begin{theorem}\label{IntroThm1}
The category of pointed complete symmetric Hilbert geometries with base-point preserving symmetric projective maps is equivalent to the category of unital JB-algebras with injective unital Jordan homomorphisms. 
\end{theorem}

\textbf{Thompson's metric.} For certain applications in analysis, it is desirable to have a metric similar to Hilbert's metric but which is defined on pairs of points in the cone $C$ rather than on pairs of rays. One therefore considers \emph{Thompson's metric} \cite{Thompson63}, which is the function $d_T\colon C \times C \to \R_{\ge 0}$ defined by
\begin{equation}
    d_T(x, y) := \max\{ \log M(x/y), \log M(y/x)\}.
\end{equation}
The isometry group $\Aut(C, d_T)$ of Thompson's metric has been determined when $C$ is finite-dimensional by the fourth author in \cite{Walsh_2017} and when $C$ is the cone of positive invertible elements in $B(H)$, in a unital C*-algebra or in a unital JB-algebra in \cite{MolnarTPOS}, \cite{HatMol} resp.\ \cite{LRWJBW}.\\
\ind For general, not necessarily complete, order unit spaces, bijective Thompson isometries are described in \Cref{dTIsowhat} as follows.

\begin{theorem}\label{IntroThm2}
Let $(V, C)$ and $(W, D)$ be order unit spaces. Let $\Phi\colon C \to D$ be a bijective Thompson isometry. Then there uniquely exist order decompositions $C = C_0 \times C_1$ and $D = D_0 \times D_1$, a gauge-preserving bijection $\Phi_0 \colon C_0 \to D_0$ and a gauge-reversing bijection $\Phi_1 \colon C_1 \to D_1$ such that for all $x_0\in C_0$ and $x_1\in C_1$ one has
\begin{equation}
\Phi(x_0+x_1)=\Phi_0(x_0)+\Phi_1(x_1).
\end{equation}
\end{theorem}

Moreover, we prove in \Cref{ses} that the Thompson isotropy group of a point $v\in C$ is the semi-direct product of the group of gauge-preserving bijections of $C$ fixing $v$, and a normal elementary abelian $2$-group whose elements correspond to the projection bands in $V$ having a compatible JB-algebra structure.\\
\ind De la Harpe conjectured that the group of Hilbert isometries is naturally a Lie group. We confirm his conjecture in \Cref{BLgroupTHM}, and show the same assertion for Thompson's metric.

\begin{theorem}\label{IntroThm3}
Let $(V, C)$ be a complete order unit space. Then the Thompson isometry group $\Aut(C, d_T)$ and Hilbert isometry group $\Aut(\P(C), d_H)$ have a natural structure of a Banach--Lie group.
\end{theorem}

\textbf{Outline.} In \Cref{HgOUSSec}, we set up the dictionary between Hilbert geometries and order unit spaces. In \Cref{JBSec}, we discuss JB-algebras and their relation to gauge-reversing bijections. Sections 4 through 11 are dedicated to the proof of \Cref{IntroThm0}.\\
\ind Let $\Phi\colon \P(C) \to \P(D)$ be a bijective Hilbert isometry, where $(V, C)$ and $(W, D)$ are complete order unit spaces. We extend $\Phi$ to a certain partial compactification obtained by adding points at infinity known as \emph{Busemann points}. % \ind First, we consider Thompson's metric. We study singleton Busemann points, which come in two flavours: Funk and reverse-Funk. The Funk singletons are given by $\log \psi$, where $\psi$ is a pure state on $K$. The sets of pure states $\psi$ for which $\log \psi \circ \Phi$ is of the same Funk type, or of the different reverse-Funk type, form two complementary closed split faces of the state space of $(V, C)$, which determine the desired decomposition.\\
In \Cref{BusSec} we recall the description of Busemann points for Hilbert's metric obtained in \cite{WalshID}. \Cref{ddGpSec} introduces two numerical quantities attached to pairs of Busemann points, the \emph{detour cost} and \emph{Gromov product}. We study geodesics and the triangle inequality in \Cref{TriaSec} and prove a geometric characterization of unique geodesics in \Cref{ugeoSec}. For infinite-dimensional order unit spaces, there need not exist any unique geodesics, which is the reason why many of the arguments for the finite-dimensional case in \cite{Walsh_2017} break down.\\
\ind Each Busemann point is built up from two components. We call two Busemann points \emph{akin} if they have one of these components in common. A key step in the proof is \Cref{flipOrNot} which shows that $\Phi$ preserves akin pairs of Busemann points.
% \ind {\color{red} Observe that Hilbert's metric is the sum $d_H = d_F + d_R$ of two asymmetric pseudo-metrics $d_F(x, y)=M(x/y)$ and $d_R(x, y)=M(y/x)$ called the \emph{Funk} and \emph{reverse-Funk} metric.} Correspondingly, each Busemann point is the sum of a Funk and a reverse-Funk Busemann point. We call two Busemann points \emph{akin} if they have one of these components in common, and prove in \Cref{pureSec} that $\Phi$ preserves akin pairs of Busemann points. {\color{red} The essential ingredient is \Cref{PcPhi}, which implies that a maximal akin subset of a detour part is an $\ell_1$-irreducible quasi-metric space in the detour cost.} To each non-strictly positive pure state $\psi$ on $V$ we associate a set $R(\psi)$ parametrizing all Busemann points whose Funk component is $\log \psi$.
% The proof then splits into two cases: the sets $R(\psi)$ are preserved by both $\Phi$ and $\Phi^{-1}$, or not. The second case is handled in \Cref{FlipSec}, where we show that $\Phi$ is induced by a gauge-reversing bijection. They key result is \Cref{swm} proving connectedness of the graph whose nodes are the Busemann points parametrized by the sets $R(\psi)$ and whose edges are given by pairs of akin Busemann points. The first case is dealt with in \Cref{noFlipSec}, which is perhaps the most technical section of this work. We prove in this case that $\Phi$ maps straight-line segments to straight-line segments by solving systems of equations involving the Gromov product. In \Cref{SatzSec}, we conclude the proof of \Cref{IntroThm0} and obtain several corollaries. 
Later on, we formulate \Cref{RR} saying that the action of $\Phi$ on a suitable set of Busemann points is governed by a bijection between the non-strictly positive pure states of $V$ and of $W$. Under this assumption, we prove that $\Phi$ is induced by a gauge-preserving bijection in \Cref{noFlipSec}. If this assumption is violated, we prove that $\Phi$ is induced by a gauge-reversing bijection in \Cref{FlipSec}. In \Cref{SatzSec}, we conclude the proof of \Cref{IntroThm0} and obtain several corollaries.\\
\ind We show in \Cref{DlHquestion} that the isometry group of a complete Hilbert geometry $\Omega \subset \P(V)$ acts transitively if and only if its group of collineations $\Aut(\P(V), \Omega)$ acts transitively, as has been conjectured by de la Harpe. We show in \Cref{BanMfd} and \Cref{FinslerRem} that $\Omega$ has a natural structure of a Banach--Finsler manifold, and prove that Hilbert isometries are automatically real-analytic in \Cref{Analytic}. In \Cref{ProjSymSec}, we complete the classification in \Cref{IntroThm1} by treating the remaining case of a symmetric Hilbert geometry in which all symmetries are projective maps. Along the way, we prove Cartan's uniqueness theorem for Hilbert symmetries in \Cref{CUTtheorem}.\\
\ind In \Cref{ThompsonSec}, we study Thompson isometries and prove \Cref{IntroThm2}. The structure of the Thompson isometry group as well as its isotropy subgroups is studied in \Cref{groupSec}. Finally, in \Cref{BLSec} we construct a natural Banach--Lie group structure on the Thompson isometry group and its subquotient, the Hilbert isometry group, thus proving \Cref{IntroThm3}.

% More generally, I believe that Isom(C) is naturally a Lie group, and that its
% closed subgroup Coll(C) is also open, namely that the connected component
% of Coll(C) coincides with that of Isom(C).
% It would be interesting to know exactly for which convex sets C C V one
% has Coll(C) = Isom(C). 
% In connection with the remark following Proposition 3, I believe that Isom(C)
% is transitive on C if and only if Coll(C) is transitive on C.

% We answer all these questions in the 
\section{Hilbert geometries and order unit spaces}\label{HgOUSSec}
Let $V$ be a real vector space and $\P(V)$ the projective space consisting of all lines in $V$. Note that each line $L \cong \P(\R^2)$ in $\P(V)$ is homeomorphic to the circle $\mathbbold{S}^1$. A non-empty subset $\Omega$ of $\P(V)$ is called a \emph{Hilbert geometry} if for each line $L$ in $\P(V)$ the complement $L \setminus \Omega$ is closed, connected and contains more than one point. In other words, for each line $L$, either $L \cap \Omega$ is empty or is a connected component of the circle $L$ with two points removed.

%Equivalently, a Hilbert geometry is a non-empty, convex, absorbing subset $\Omega$ of $E$ which does not wholly contain any affine line.\\
\ind Let $p, q \in \Omega$ be distinct points, and $L$ the line connecting $p$ and $q$. Let $a$ and $b$ be the two endpoints of $L \setminus \Omega$ such that $p$ lies between $a$ and $q$. Then the Hilbert distance $d_H(p, q)$ between $p$ and $q$ (relative to $\Omega$) is defined to be the  logarithm of the cross-ratio $(a, p, q, b) > 1$, i.e.
\begin{equation}
    d_H(p, q) = \log (a, p, q, b) = \log \frac{|aq||bp|}{|ap||bq|}.
\end{equation}
Explicitly, let $\ell\colon \R \cup \{\infty\} \to L$ be a projective isomorphism such that $\ell(\infty)$ belongs to the interior of $L \setminus \Omega$. Let $t_a, t_p, t_q, t_b \in \R$ be the inverse images of $a$, $p$, $q$ resp. $b$ under $\ell$.
%, and let $-\infty \le s_a < s_p < s_q < s_b \le \infty$ be such that
%$$\{t\in \R: \ell(t) \in \Omega\} = \{t\in \R: s_a < t < s_b\}, \quad \ell(s_p) = p, \quad \ell(s_q) = q.$$
Then the Hilbert distance $d_H(p,q)$ is given by
\begin{equation}
d_H(p, q) := \log(t_a, t_p, t_q, t_b) = \log \frac{(t_b-t_p)(t_q-t_a)}{(t_b-t_q)(t_p-t_a)}.
\end{equation}
%Here, if $s_a = -\infty$ or $s_b = +\infty$ then the ratios $(s_q-s_a)/(s_p-s_a)$ resp.\ $(s_b-s_p)(s_p-s_q)$ are taken to be $1$.
If $p=q\in \Omega$, we set $d_H(p,q)=0$. The map $d_H\colon \Omega \times \Omega \to [0,\infty)$ is a metric on $\Omega$ called \emph{Hilbert's metric}.

\ind Garrett Birkhoff described in \cite{Garrett} a model of Hilbert geometries in the setting of order unit spaces. We will give a geometric definition of order unit spaces which differs from the customary order-theoretic definition. We reconcile the two definitions in \Cref{reconcile}.\\
\ind Let $V$ be a real vector space and $C \subset V$ a subset.
We call $C$ \emph{absorbing} if for each $x\in C$ and $h\in V$ there exists $\delta > 0$ such that $$\{x+th: |t|<\delta\} \subset C.$$ We call $C$ an \emph{open cone} if 
$$\emptyset \neq C = \R_{>0}C = C+C.$$

\begin{definition}\label{VCvDef}
An \emph{order unit space} is a triple $(V, C, v)$, where $V$ is a real vector space, $C$ an absorbing open cone that does not contain any affine line, and $v\in C$.
\end{definition}

Let $V$ be an Archimedean ordered vector space. Let $v \in V_+$ be a \emph{(strong) order unit}, i.e.\ for each $x\in V$ there exists $\lambda > 0$ such that $x\le \lambda v$. The \emph{order unit norm} $\lVert \cdot \rVert_v$ on $V$ is defined by
$$\lVert x\rVert_v := \inf \{\lambda > 0: -\lambda v \le x \le \lambda v\}.$$
We denote by $V^{\circ}_+$ the $\lVert\cdot\rVert_v$-interior of $V_+$, equivalently, $V^{\circ}_+$ is the set of order units in $V$. It is not difficult to see that $(V, V^{\circ}_+, v)$ is an order unit space in the sense of \Cref{VCvDef}. The converse is shown in the following lemma.

\begin{lemma}\label{reconcile} Let $(V, C, v)$ be an order unit space. Define
$$V_+ := \{x\in V: x + C \subset C\}.$$
Then $(V, V_+)$ is an Archimedean ordered vector space with strong order unit $v$ and $V^{\circ}_+ = C$.
\end{lemma}
\begin{proof}
It is not difficult to prove that $V_+$ is a cone, i.e.\ $V_+ = \R_{\ge 0}V_+ = V_+ + V_+$. We show that the cone $V_+$ is pointed, that is, $V_+ \cap -V_+ = \{0\}$.\\
\ind Suppose that $x \in V_+ \cap -V_+$ is non-zero. For all $\lambda > 0$ we have $x + \lambda v \in C$ and $-x + \lambda v \in C$. Since $C=\R_{>0}C$, we find that $v \pm \lambda^{-1}x \in C$ for all $\lambda > 0$. Since also $v\in C$, it follows that $C$ contains the affine line $\{v+\lambda x: \lambda \in \R\}$, contradiction.\\
\ind Therefore, $(V, V_+)$ is an ordered vector space. We now prove that $C = V^{\circ}_+$, i.e. $C$ is the set of order units of $V$.
Suppose first that $z\in V_+^{\circ}$. Then there exists $\lambda > 0$ such that $\lambda z \ge v$, hence $z = (z - \lambda^{-1}v)+\lambda^{-1}v \in V_+ + C \subset C$.\\
\ind Conversely, let $z\in C$ and let $x\in V$ be arbitrary. Because $C$ is absorbing, there exist $\lambda \in (0,1)$ and $y\in C$ such that $z = \lambda x + (1-\lambda)y$. Then $\lambda^{-1}z = x + \lambda^{-1}(1-\lambda)y \in x + C$ holds, so $\lambda^{-1}z - x \in C \subset V_+$. In other words, we have $\lambda^{-1} z \ge x$, as desired.\\
\ind Finally, we show that $V$ is Archimedean, i.e. if $\{\lambda x: \lambda > 0\}$ is bounded above, then $-x \in V_+$. Let $y$ be an upper bound of $\{\lambda x: \lambda > 0\}$, so $\lambda^{-1}y - x \in V_+$ for all $\lambda > 0$. Let $z\in C$ be arbitrary. Because $z$ is an order unit of $(V, V_+)$, there exists $\lambda > 0$ such that $\lambda z - y \in C$. We find that
$$-x + z = (-x + \lambda^{-1}y) + (z - \lambda^{-1}y) \in V_+ + C \subset C.$$ This shows that $-x + C \subset C$, hence $-x \in V_+$, as desired.\\
\ind We conclude that $(V, V_+)$ is an Archimedean ordered vector space with $v\in C = V_+^{\circ}$. 
\end{proof}

Occasionally, when the choice of order unit $v\in C$ is irrelevant to our considerations, we will suppress it from our notation and by abuse of language call the pair $(V, C)$ an order unit space, as we did in the introduction. \\
\ind For a point $x\in V \setminus \{0\}$, we denote by $[x]$ its image under the natural map $q\colon V \setminus \{0\} \to \P(V)$. It is not difficult to see that if $(V, C)$ is an order unit space, then $$\P(C) := \{[x]: x \in C\} \subset \P(V)$$ is a Hilbert geometry. We will show that each Hilbert geometry arises in this way. First, we prove that finite-dimensional Hilbert geometries are open. Given a finite-dimensional real vector space $V$, we endow $V$ with its unique Hausdorff linear topology and $\P(V)$ with the quotient topology.

\begin{lemma}\label{OpenLem}
Let $V$ be a finite-dimensional vector space and let $\Omega \subset \P(V)$ be a Hilbert geometry. Then $\Omega$ is open in $\P(V)$.
\end{lemma}
\begin{proof}
We prove the statement by induction on $\dim V$. In the base case $\dim V = 2$, where $\P(V)$ is itself a line, the set $\Omega = \Omega \cap \P(V)$ is open in $\P(V)$ by assumption.\\
\ind Now let $n\ge 2$ and assume the statement is true for all Hilbert geometries with $\dim V \le n$. Suppose that $\dim V = n + 1$ and let $p \in \Omega$. Choose a line $L$ in $\P(V)$ through $p$, and 
a point $q$ in $L \setminus \Omega \neq \emptyset$. Let us choose homogeneous coordinates $(X_0 : X_1 : \ldots : X_n)$ on $\P(V)$ such that $p = (0 : 0 : \ldots : 0 : 1)$ and $q = (1 : 0 : 0 : \ldots : 0)$. Since $L \cap \Omega$ is a neighborhood of $p$ in $L$, we have $r_{\pm} := (\pm \gamma : 0 : 0 : \ldots : 0 : 1) \in \Omega$ for some $\gamma > 0$. Consider the hyperplane $H_{\pm}:  X_0 \mp \gamma X_n = 0$ through $r_{\pm}$. Then $\Omega \cap H_{\pm}$ is a Hilbert geometry in $H_{\pm}$ of dimension $n$, hence by the inductive hypothesis $\Omega \cap H_{\pm}$ is an open neighborhood of $r_{\pm}$ in $H_{\pm}$. Therefore, there exist $\delta_{\pm} > 0$ such that
\begin{equation*}
    \{(\pm \gamma: x_1 : x_2 : \ldots : x_{n-1}: 1) : |x_i| < \delta_{\pm}\} \subset H_{\pm} \cap \Omega. 
\end{equation*}
Let $\epsilon = \min\{\gamma, \delta_+, \delta_-\}$. We now claim that
\begin{equation*}
    N := \{(x_0: x_1 : x_2 : \ldots : x_{n-1} : 1): |x_i| < \epsilon\} \subset \Omega.
\end{equation*}
Indeed, suppose that there exists $m := (x_0: x_1 : x_2 : \ldots : x_{n-1} : 1) \in N \setminus \Omega$, so $|x_i| < \epsilon$. Let $L'$ be the line through $m$ and $q$. Because $L' \setminus \Omega$ is a connected subset of $L'$, it follows that for some sign $\sigma \in \{\pm 1\}$ we have $\{(y : x_1 : x_2 : \ldots : x_{n-1} : 1): y \in x_0 + \sigma \R_{\ge 0}\} \subset L' \setminus \Omega$. Since $|x_0| < \epsilon \le \gamma$, we find that $(\sigma \gamma:  x_1 : x_2 : \ldots : x_{n-1} : 1) \in L' \setminus \Omega$. However, for $1\le i\le n-1$ we have $|x_i| < \epsilon \le \delta_{\sigma}$, so that $(\sigma \gamma: x_1 :  x_2 : \ldots : x_{n-1} : 1) \in H_{\sigma} \cap \Omega$, contradiction. We conclude that $N \subset \Omega$ is a neighborhood of $p$. Since $p\in \Omega$ was arbitrary, $\Omega$ is open in $\P(V)$.
\end{proof}

\begin{lemma}\label{OmegaCLem}
Let $\Omega \subset \P(V)$ be a Hilbert geometry and $b\in \Omega$. Then there exists an order unit space $(V, C, v)$ such that $\Omega = \P(C)$ and $b = [v]$.
\end{lemma}
\begin{proof} Let $M := q^{-1}(\Omega) \subset V \setminus \{0\}$. Let $U \subset V$ be a two-dimensional subspace of $V$ with $M \cap U \neq \emptyset$. Let $L := \P(U)$ be the projective line in $\P(V)$ which meets $\Omega$. By assumption, $L \cap \Omega$ is a connected open subset of $L$, and $L \setminus \Omega$ has two boundary points $[z]$ and $[w]$, where $(z, w)$ is a basis of $U$. Since $q^{-1}(L \cap \Omega) = M \cap U$, after possibly replacing $w$ by $-w$ we find that
\begin{equation}
    M \cap U = (\R_{>0}z+\R_{>0}w) \cup (\R_{<0}z + \R_{<0}w).
\end{equation}
Using \Cref{OpenLem} for (3), we readily obtain the following consequences.
\begin{enumerate}[label={\upshape(\arabic*)}]
\item For all $x,y \in M$ exactly one of the line segments $[x,y]$ and $[x, -y]$ is contained in $M$.
\item $M$ does not contain any affine line.
\item For each subspace $H \subset V$ of finite dimension, $H \cap M$ is an open subset of $H$.
\end{enumerate}
% \ind Indeed, because $\R x \cap M = \R_{>0}x \cup \R_{<0}x$ this is clear if $y \in \R x$. If $x$ and $y$ span a two-dimensional linear subspace $U$, the claim follows from our assumption on $\P(U) \setminus \Omega$.\\ %there exist linearly independent $r, s \in U$ such that $M \cap U = (\R_{>0}r+\R_{>s}) \cup (\R_{><0}r+\R_{<s})$ and the claim is likewise clear.\\
% 
% \textit{Claim A.} The set $M$ is absorbing.\\
% Let $x\in M$ and $h \in V \setminus \{0\}$. Let $L \subset \P(V)$ be the projective line through $[x-h]$, $[x]$, and $[x+h]$. By assumption, $L \cap \Omega$ is an open neighbhorhood of $[x]$ in $L$, hence there exists $\delta > 0$ such that $[x+th]\in \Omega$ whenever $|t|<\delta$. Therefore, $x+th \in M$ whenever $|t|<\delta$, showing that $M$ is absorbing.\\
% \ind 
\ind Now choose $v\in M$ such that $[v]=b$ and set 
\begin{equation}\label{MCeq}
C := \{x\in M: [v, x] \subset M\}.
\end{equation}
Note that $M$ is the disjoint union of $C$ and $-C$ by (1). We claim that $C$ is absorbing.\\
\ind Indeed, let $x\in C$ and $h\in V \setminus \{0\}$. Let $H$ be the linear subspace spanned by $x$, $v$ and $h$. Then (3) yields that $H \cap M$ is an open subset of $H$. As the compact interval $[x, v]$ is contained in the open subset $H \cap M$, a compactness argument shows there exists $\epsilon > 0$ such that the convex hull of $x-\epsilon h$, $x+\epsilon h$ and $v$ is contained in $M$. Consequently, $[x-\epsilon h, x + \epsilon h] \subset C$ yields the claim.\\
\ind Next, we show that $C$ is convex. Let $x,y\in C$. First we show that $[x,y] \subset M$. If $[x,y]$ is not included in $M$, then $[x, -y] \subset M$. Since $C$ and $-C$ are absorbing, the connected segment $[x, -y]$ is the disjoint union of its open intersections with $C$ resp.\ $-C$, which are both non-empty since $x\in C$ and $-y\in -C$, contradiction. The same argument applied now to $[x, y] \subset M$ shows that $[x,y] \cap -C = \emptyset$, hence $[x,y]\subset C$. We conclude that $C$ is convex.\\
\ind Finally, we show that $C = \R_{>0}C$. Let $x\in C$; then $\R x \setminus \{0\} = q^{-1}([x]) = M \cap \R x$ is the union of the convex sets $C \cap \R x$ and $(-C) \cap \R x$. It follows that $C\cap \R x = \R_{>0}x$, hence $C = \R_{>0}C$. We conclude that $C$ is an absorbing, open cone, which does not contain any affine lines. Therefore, $(V, C, v)$ is an order unit space.
\end{proof}

It follows that each Hilbert geometry may be viewed as a convex subset of an affine space, namely the complement of a hyperplane. 

\begin{corollary}\label{HendrikCor} Let $\Omega \subset \P(V)$ be a Hilbert geometry. Then there exists a hyperplane $H$ in $V$ such that $\Omega \subset \P(V) \setminus \P(H)$. Further, there exists an affine isomorphism $\tau\colon H \stackrel{\sim}{\to} \P(V) \setminus \P(H)$ such that $\tau^{-1}(\Omega)$ is a convex subset of $H$.
\end{corollary}
\begin{proof}
Let $(V, C, v)$ be an order unit space with $\Omega = \P(C)$ as in \Cref{OmegaCLem}.
Choose a positive linear functional $\psi\colon V \to \R$ with $\psi(v) = 1$ and set $H := \ker \psi$. Then $C \cap H = \emptyset$, hence $\Omega \cap \P(H) = \emptyset$, that is, $\Omega \subset \P(V) \setminus \P(H)$. Therefore, the affine isomorphism $\tau\colon H \cong \P(V) \setminus \P(H)$, $x \mapsto [v+x]$ induces a bijection from $\Theta := \tau^{-1}(\Omega)$ onto $\Omega$. To show $\Theta$ is convex, let $a,b \in \Theta$ be distinct, and let $L$ be the line through $\tau(a)$ and $\tau(b)$. Then $L \cap \Omega \subset \P(V) \setminus \P(H)$ is a line segment in $\Omega$ connecting $\tau(a)$ and $\tau(b)$, hence $\tau^{-1}(L \cap \Omega)$ is a line segment in $\Theta$ connecting $a$ and $b$, as desired.
\end{proof}

% Let $\Omega \subset E$ be a Hilbert geometry. For each $p \in \Omega$ we let $|\cdot|_p$ be the Minkowski norm on $E$ of the set $(\Omega - p) \cap (p - \Omega)$. The various norms $|\cdot|_p$ and $|\cdot|_q$ are equivalent, and we say the Hilbert geometry $(\Omega, E)$ is \emph{complete} if $E$ is complete with respect to one (each) of these norms. Each pointed Hilbert geometry $(\Omega, p)$ defines an order unit space $(V_E, C_\Omega, (p, 1))$ given by
% \begin{equation}\label{VCDef}
% V_E = E \oplus \R, \quad C_\Omega = \{\lambda(q, 1): \lambda > 0, q \in \Omega) \subset E \oplus \R\}.
% \end{equation}
% Moreover, the map $(E, |\cdot|_p) \to (V_E, \lVert \cdot \rVert_p)$, $x \mapsto (x, 1)$ is an isometry.\\
We now consider morphisms. Let $\Omega_1 \subset \P(V_1)$ and $\Omega_2 \subset \P(V_2)$ be two Hilbert geometries. A map $f\colon \Omega_1 \to \Omega_2$ is called a \emph{projective map} if there exists an injective linear map $T_f\colon V_1 \to V_2$ such that $f([x])=[T_f(x)]$ for all $x\in q^{-1}(\Omega_1)$; then $f$ extends to an injective map of the ambient projective spaces.\\
\ind Choose base-points $b_i \in \Omega_i$ such that $f(b_1)=b_2$. Let $(V_i, C_i, v_i)$ be order unit spaces as in \Cref{OmegaCLem}, so that $\Omega_i = \P(C_i)$ and $[v_i] = b_i$. Then $T_f(v_1) \in \R v_2$, and after replacing $T_f$ by a suitable multiple we can assume that $T_f(v_1)=v_2$. Let $M_i := q^{-1}(\Omega_i)$, and recall that $C_i = \{x \in V_i: [x, v_i] \subset M_i\}$ by \eqref{MCeq}. Since $T_f(v_1)=v_2$ and $T_f(M_1) \subset M_2$ it follows that $T_f(C_1) \subset C_2$. Therefore, $T_f$ is a positive unital linear map, and it is the unique such map inducing $f$.\\
\ind Conversely, a positive unital injective linear map $T\colon V_1 \to V_2$ maps $C_1$ into $C_2$ and hence induces a projective map $f_T\colon \P(C_1) \to \P(C_2)$ with $f_T([v_1])=[v_2]$. It is clear that the assignments $T \mapsto f_T$ and $f\mapsto T_f$ are functorial, so we have established the following theorem.

%We call $\Omega_1$ and $\Omega_2$ \emph{projectively equivalent} if there exists a bijective projective map $f\colon \Omega_1 \to \Omega_2$; the inverse $f^{-1}$ is then also projective.
% In sum, we have defined a functor from the category of Hilbert geometries and projective maps to the category of order unit spaces and injective positive linear maps. We now construct a quasi-inverse to this functor.

% \ind Let $V$ be an order unit space with open cone $C$ and order unit $v$. Choose some state $\tau$ on $V$, i.e.\ a positive linear functional $\tau \colon V \to \R$ with $\tau(v) = 1$. Then 
% \begin{equation}\label{OmegaEDef}
% \Omega_C := \{x\in \ker(\tau): v + x \in C\} \subset E_\tau := \ker \tau
% \end{equation}

% is a Hilbert geometry containing $0$. In fact, $$\Omega_C \cap -\Omega_C = \{x \in E_\tau: v\pm x \in C\} = \{x\in E_\tau: \lVert x\rVert_v < 1\}$$ is bounded in the norm $\lVert\cdot\rVert_v$, hence does not contain any line. A different choice of state $\tau$ gives a projectively equivalent Hilbert geometry.

\begin{theorem}\label{equivalence}
The above functors define an equivalence of categories between the category of pointed Hilbert geometries and base-point preserving projective maps and the category of order unit spaces and injective positive unital linear maps.
\end{theorem}

Let $(V, C)$ be an order unit space. G. Birkhoff gave an order-theoretic expression for Hilbert's metric on $\P(C)$, which will be of primary importance. For each $x\in V$ and order unit $u\in C$ we define
\begin{equation}\label{mxudef}
m(x/u) := \sup \{\alpha \in \R: \alpha u \le x\}
\end{equation}
and
\begin{equation}\label{Mxudef}
M(x/u) := \inf \{\beta \in \R: x \le \beta u\}.
\end{equation}
Observe that for $\lambda, \mu > 0$ we have $m(\lambda x/\mu u) =(\lambda/\mu)m(x/u)$ and $M(\lambda x/\mu u)=(\lambda / \mu)M(x/u)$.

\begin{proposition}[G. Birkhoff]
Let $(V, C, v)$ be an order unit space. Then for all $x,y \in C$ we have
\begin{align}\label{dHMdef}
d_H([x],[y]) &= \log (M(x/y)M(y/x))\\
&= \log M(x/y) - \log m(x/y). \nonumber
\end{align}
\end{proposition}

\begin{proof}
See \cite[Thm. 2.2, p. 279]{LemmensNussbaum2014}. Note that the second equality follows from $M(y/x)=m(x/y)^{-1}$.
\end{proof}

The order unit space $(V, C, v)$ is called \emph{complete} if $(V, \lVert\cdot\rVert_v)$ is a Banach space. The following lemma follows by combining results in \cite{ZKP}, \cite{Bir62} and \cite{Nuss}, cf.\ the discussion preceding \cite[Prop. 2.2]{AGN}.

\begin{lemma}\label{CHatVHatnew}
Let $(V, C, v)$ be an order unit space. Then $(\P(C), d_H)$ is complete if and only if $(V, \lVert\cdot\rVert_v)$ is a Banach space. Moreover, let $(\hat{V}, \hat{C}, v)$ be the completion of $(V, C, v)$ with respect to the order unit norm $\lVert\cdot\rVert_v$. Then $(\P(\hat{C}), d_H)$ is the completion of the metric space $(\P(C), d_H)$.
\end{lemma}
\begin{proof}
It suffices to prove the final assertion. We will show that the metric space $(\P(\hat{C}), d_H)$ is complete and contains $\P(C)$ as a dense subset. Completeness is stated in \cite[Prop. 2.2]{AGN}. For the second statement, note that $\Sigma := \{x\in C: \lVert x\rVert_v = 1\}$ and $\hat{\Sigma} := \{x\in \hat{C}: \lVert x\rVert_v = 1\}$ are naturally in bijection with $\P(C)$ resp.\ $\P(\hat{C})$. According to \cite[Prop. 1.1]{Nuss}, the topologies on $\Sigma$ (resp.\ on $\hat{\Sigma}$) induced by $\lVert\cdot\rVert_v$ and $d_H$ are equivalent. Since $\hat{V}$ is the $\lVert\cdot\rVert_v$-completion of $V$, it follows that $\Sigma$ is $\lVert\cdot\rVert_v$-dense in $\hat{\Sigma}$. Therefore, $\P(C)$ is $d_H$-dense in $\P(\hat{C})$, as remained to be shown.
\end{proof}

Let $(W, D, w)$ be a second order unit space. A bijection $T\colon C \to D$ is called \emph{gauge-preserving} if for all $x,y\in C$ one has
\begin{equation}\label{gPresDef}
M(T(x)/T(y))=M(x/y).
\end{equation}
The following theorem has been shown by Noll and Sch\"affer.

\begin{theorem}\label{ThmB}
Let $(V, C, v)$ and $(W, D, w)$ be order unit spaces and let $T\colon C \to D$ be a gauge-preserving bijection. Then $T$ has a unique extension to a linear order isomorphism from $V$ to $W$.
\end{theorem}
\begin{proof}
    See \cite{NollSch77, Schaeffer2} (Theorem~B).
\end{proof}

A bijection $S\colon C \to D$ is called \emph{gauge-reversing} if 
for all $x,y\in C$ one has
\begin{equation}\label{gRevDef}
M(S(x)/S(y))=M(y/x).
\end{equation}
If $S\colon C \to D$ is a gauge-preserving or gauge-reversing bijection, then $S(\lambda x)=\lambda S(x)$ resp.\ $S(\lambda x)=\lambda^{-1}S(x)$ for all $\lambda > 0$ and $x\in C$. It follows that $S$ descends to a bijection $\Phi\colon \P(C) \to \P(D)$ given by $\Phi([x])=[S(x)]$ for all $x\in C$. It is easy to check that $\Phi$ is in fact a Hilbert isometry. The main result of the present article, \Cref{Satz}, is that each bijective Hilbert isometry arises in this way.

\begin{definition} 
Let $(X, d)$ be a metric space and $p\in X$. A \emph{symmetry} of $X$ at $p$ is an involutive isometry $s_p\colon X \to X$ having $p$ as an isolated fixed point. We say that $X$ is \emph{symmetric} if for each point $p\in X$ there exists a symmetry $s_p$ of $X$ at $p$.
\end{definition}

We will show in \Cref{CUTtheorem} that a symmetry of a complete Hilbert geometry at a point is unique, if it exists. Moreover, we will prove in \Cref{Thm1Intro} that a complete Hilbert geometry is symmetric if and only if it is projectively equivalent to $\P(A^{\circ}_+)$ for some unital JB-algebra $A$. We discuss JB-algebras in the next section.

\section{JB-algebras and gauge-reversing bijections}\label{JBSec}
We define JB-algebras and discuss their relation with gauge-reversing bijections. We shall be rather brief and refer to \cite{HOSt84} and \cite{AS03} for comprehensive accounts of the theory of JB-algebras.

\begin{definition}
\begin{enumerate}[label={\upshape(\arabic*)}]
\item A real \emph{Jordan algebra} is a real vector space $A$ with a commutative, bilinear, but not necessarily associative product $(x,y)\mapsto x \circ y$ satisfying for all $x,y \in A$ the Jordan identity:
\begin{equation}
x \circ (y \circ x^2) = (x \circ y) \circ x^2,
\end{equation}
where $x^2 := x\circ x$. We say that $A$ is \emph{unital} if it has an identity element $e\in A$ such that $x\circ e=x$ for all $x\in A$.
\item A JB-algebra is a real Jordan algebra $A$ which at the same time is a Banach space in a norm $\lVert\cdot\rVert$ satisfying for all $x,y\in A$ 
\begin{align*}
    \lVert x\circ y \rVert &\le \lVert x\rVert \lVert y \rVert,\\
    \lVert x\rVert^2 &\le \lVert x^2+y^2\rVert.
\end{align*}
\end{enumerate}
\end{definition}

\begin{example} Let $\Ac$ be a real or complex C*-algebra, and let $\Ac_{sa} := \{x\in \Ac: x^* = x\}$ be its real linear subspace of self-adjoint elements. On $\Ac_{sa}$ we define the \emph{Jordan product} by
\begin{equation}
    x \circ y := \tfrac{1}{2}(xy+yx).
\end{equation}
Then $\Ac_{sa}$ is a JB-algebra under $\circ$ and the restriction of the C*-norm of $\Ac$.
\end{example}

Let $A$ be a JB-algebra. Then the set of squares in $A$ forms a pointed convex cone
\begin{equation}\label{cosDef}
A_+ := \{x^2: x\in A\}.
\end{equation}
The cone $A_+$ makes $A$ into an Archimedean ordered vector space. If $A$ has an identity element $e$, then $(A, A_+^{\circ}, e)$ is an order unit space and the order unit norm $\lVert\cdot\rVert_e$ coincides with the given norm. An element $x\in A_+$ belongs to the open cone, i.e.\ the interior of $A_+$, if and only if $x$ is invertible. Two unital JB-algebras are isomorphic if and only if their underlying order unit spaces are isomorphic \cite[Thm. 2.80]{AS03}.

\begin{example}\label{HilbSpinFactor}
Let $(E, \langle \cdot, \cdot \rangle)$ be a real inner product space of dimension at least $2$. Then there exists a unique Jordan product on $V_E := \R \oplus E$ such that $(0, h)^2 = (\langle h,h\rangle, 0)$ for each $h\in E$ and $(1, 0)$ is the identity element. Endow $V_E$ with the norm $\lVert (\lambda, h)\rVert := |\lambda|+\langle h,h\rangle^{1/2}.$ The cone of invertible squares in $V_E$ is given by
\begin{equation}
    (V_E)_+^{\circ} = \{(\lambda, h) \in \R \oplus E: \lambda > \langle h,h\rangle^{1/2} \}.
\end{equation}
\ind Now assume that $E$ is a Hilbert space. Then $V_E$ is a JB-algebra called a \emph{spin factor}. We show that the Hilbert geometry $\Omega_E := \P((V_E)^{\circ}_+)$ is projectively equivalent to the open unit ball of $E$. The state $\tau \colon V_E \to \R$ given by $\tau((\lambda, h))=\lambda$ is strictly positive, so as in \Cref{HendrikCor} we find the desired isomorphism
\begin{equation}
\Omega_E = \P((V_E)^{\circ}_+) \cong \{h \in E: (1, h) \in (V_E)^{\circ}_+\} = \{h \in E: \langle h,h\rangle < 1\}.
\end{equation}
It follows that under the equivalence of categories in \Cref{equivalence}, the order unit spaces underlying JB-algebra spin factors correspond to the Hilbert geometries on the open unit balls of Hilbert spaces of dimension at least $2$.
\end{example}

For each $x\in A^\circ_+$ denote by $j(x)=x^{-1}$ the inverse of $x$. Then $j$ is a gauge-reversing bijection on $A^\circ_+$ (clearly $j$ is homogeneous of degree $-1$; it is shown in \cite[Lemma 1.31]{AS03} that $j$ is an order anti-isomorphism). The Hilbert isometry induced by $j$ is a Hilbert symmetry of $\P(A^\circ_+)$ at the point $[e]$.\\
\ind Gauge-reversing bijections characterize JB-algebras among the complete order unit spaces.  

\begin{theorem}\label{MAINTHM}
Let $(V, C, v)$ be a complete order unit space. Then there exists a structure of Jordan algebra on $V$ such that $(V, \lVert\cdot\rVert_v)$ is a JB-algebra with unit element $v$ and cone of squares $V_+$ if and only if there exists a gauge-reversing bijection on $C$.
\end{theorem}
\begin{proof}
See \cite[Thm. 1.1]{OCJB}.
\end{proof}

For each $a \in A$, we define the \emph{quadratic representation map}
\begin{equation}\label{UaDef}
    U_a\colon A \to A, \quad U_a(x) := 2a \circ (a \circ x) - a^2 \circ x.
\end{equation}
For each $a\in A$, the map $U_a$ is a positive operator \cite[Thm. 1.25]{AS03} with $U_a(e)=a^2$. Moreover, $a\in A$ is invertible if and only if $U_a \in \Aut(A, A^{\circ}_+)$, i.e.\ $U_a$ is an order isomorphism. By the functional calculus (see \cite[Prop. 1.21]{AS03}), each $a\in A_+$ has a unique positive square root $a^{1/2}\in A_+$.

\begin{lemma}
The open cone $A^\circ_+$ of a unital JB-algebra is homogeneous, i.e.\ the group $\Aut(A, A^{\circ}_+)$ acts transitively on $A^\circ_+$.
\end{lemma}
\begin{proof}
Let $a\in A^\circ_+$. Then $a^{1/2}$ is also invertible, and $U_{a^{1/2}}\in \Aut(A, A^\circ_+)$ sends the identity element $e$ to $U_{a^{1/2}}(e)=(a^{1/2})^2=a$. Hence the orbit of $e$ under $\Aut(A, A^\circ_+)$ is equal to $A^\circ_+$.
\end{proof}

\begin{lemma}\label{JBSym}
Let $A$ be a unital JB-algebra. Then the metric space $(\P(A^\circ_+), d_H)$ is symmetric.
\end{lemma}
\begin{proof}
We have discussed that inversion $j\colon A^{\circ}_+ \to A^{\circ}_+$ is a gauge-reversing bijection which induces a symmetry of $\P(A^{\circ}_+)$ at $[e]$. Since $\Aut(A, A^\circ_+)$ acts transitively on $A^{\circ}_+$, hence on $\P(A^{\circ}_+)$, by conjugating the symmetry at $[e]$ one obtains a symmetry at a general element $[a] \in \P(A^\circ_+)$. Explicitly, the gauge-reversing bijection  
$U_{a^{1/2}} \circ j \circ U_{a^{-1/2}} = U_a \circ j$ descends to a symmetry of $\P(A^{\circ}_+)$ at $[a]$.
\end{proof}

\section{Busemann points}\label{BusSec}
In the theory of metric spaces, it is frequently useful to study isometries by extending them to a (partial) compactification. We will use the \emph{horocompactification} pioneered by Gromov. In fact, we only consider a suitable subset of the horoboundary consisting of limits of almost geodesic nets, called \emph{Busemann points}. Expositions of the theory of Busemann points for the (additive) Hilbert distance can be found in \cite{WalshID} and \cite{LRW25}. For this reason, we will just state those results which are required for the proof in the multiplicative language, referring to these references for proofs whenever possible.\\
\ind Let $(V, C, v)$ be a complete order unit space and let $\P(C)$ be the associated projective Hilbert geometry. It will be convenient to work with an $\R_{>0}$-valued distance function satisfying a multiplicative triangle inequality, instead of the usual `additive' Hilbert distance $d_H\colon \P(C) \times \P(C) \to [0, \infty)$. Therefore we define the \emph{multiplicative Hilbert distance} $e_H\colon \P(C) \times \P(C) \to \R_{>0}$ by setting for $x,y\in C$:
\begin{equation}\label{eH}
e_H([x], [y]) = e_H(x,y) = \exp d_H([x],[y]) = M(x/y)M(y/x).
\end{equation}
For $x,y \in C$ we define the (multiplicative) \emph{Funk distance} $e_F(x,y)$ and \emph{reverse-Funk distance} $e_R(x,y)$ by
\begin{equation}\label{eF}
e_F(x, y) := M(x/y), \quad e_R(x, y) := e_F(y, x) = M(y/x).
\end{equation}
Then it holds that 
\begin{equation}\label{eHFR}
e_H([x], [y])=e_F(x,y)e_R(x,y).
\end{equation}
We write
\begin{equation}
    K := \{\phi \in V^*_+: \phi(v) = 1\}
\end{equation}
for the \emph{state space} of $(V, C, v)$. Then $K$ is a weak*-compact convex subset of the dual cone $V^*_+$. We write $\partial_e K$ for the set of extremal points of $K$. By the Krein--Milman theorem, $K$ is the weak*-closed convex hull of $\partial_e K$.\\
\ind Whenever we say that a function $f\colon K \to [-\infty, \infty]$ is continuous, it is meant that $f$ is continuous with respect to the weak*-topology on $K$ and the standard topology on $[-\infty, \infty]$. By Kadison's theorem \cite[Thm. II.1.8]{Alfsen71}, we have a natural isomorphism 
\begin{equation}\label{VAK}
V \cong A(K) := \{a\colon K \to \R: a \text{ is affine and continuous}\}.
\end{equation}
Via this isomorphism, we identify the cones $C$ resp.\ $V_+$ with the sets of $\R_{>0}$- resp.\ $\R_{\ge 0}$-valued affine continuous functions on $K$.
We define 
\begin{equation}\label{Cusc}
C_{usc} := \{a\colon K \to [0, \infty): a \text{ is affine and upper semi-continuous}\}
\end{equation}
and
\begin{equation}\label{Clsc}
C_{lsc} := \{f\colon K \to (0, \infty]: f \text{ is affine and lower semi-continuous}\}.
\end{equation}
It follows from \cite[Cor. I.1.4]{Alfsen71} that each $a\in C_{usc}$ is the pointwise infimum of a decreasing net in $C$, and that each $f\in C_{lsc}$ is the pointwise supremum of an increasing net in $C$. Note that $C \subset C_{usc} \cap C_{lsc}$, so the following lemmas apply in particular when all points belong to $C$.

\begin{definition}\label{Mdef}
For arbitrary functions $a,f\colon K \to [0, \infty]$, we define the \emph{gauge function}
\begin{equation}
M(a/f) := \inf\{\beta \in [0, \infty]: a \le \beta f\} \in [0, \infty].
\end{equation}
\end{definition}

In the special case that $a\in C_{usc}$ and $f\in C_{lsc}$, the function $a/f\colon K \to [0, \infty)$ is well-defined and upper semi-continuous. Since $K$ is compact, it attains its maximum and we have
\begin{equation}
M(a/f) = \max_K(\tfrac{a}{f}) = \max_{\psi \in K} \tfrac{a(\psi)}{f(\psi)} \in [0, \infty).
\end{equation}

\ind We will use the following lemma twice a day, and thrice on Sundays.
\begin{lemma}\label{Mcont} Let $(x_\alpha)_\alpha$ be a net in $C_{usc}$ and $(y_\alpha)_\alpha$ be a net in $C_{lsc}$. Assume that for each $\lambda > 1$ there exists $\alpha_0$ such that for all $\alpha_0 \le \alpha \le \alpha'$ one has $x_{\alpha'}\le \lambda x_\alpha$ and $y_{\alpha'} \ge \lambda^{-1}y_\alpha$.
Then the nets $(x_\alpha)_\alpha$ and $(y_\alpha)_\alpha$ have pointwise limits $a\in C_{usc}$ resp.\ $f\in C_{lsc}$. Moreover,
\begin{equation}
    \lim_\alpha M(x_\alpha/y_\alpha) = M(a/f).
\end{equation}
\end{lemma}
\begin{proof}
This is shown in \cite[Lemma 2.4 and Thm. 6.3]{WalshID}.
\end{proof}
% Now assume these conditions hold. Then the net of upper-semicontinuous functions $\log x_\alpha\colon K \to [-\infty, \infty)$ is almost non-increasing, hence it converges pointwise to an upper-semicontinuous function $\log a\colon K \to [-\infty, \infty)$, where $a\in C_{usc}$. Similarly, $(y_\alpha)_\alpha$ converges pointwise to some $f\in C_{usc}$. Now the net $\log x_\alpha - \log y_\alpha\colon K \to [-\infty, \infty)$ converges pointwise on $K$ to $\log a - \log f$, hence by \Cref{optPathProp} also $\log M(x_\alpha/y_\alpha) = \sup_K (\log x_\alpha - \log y_\alpha)$ converges to $M(a/f) = \sup_K (\log a - \log f)$, whence $\lim_\alpha M(x_\alpha/y_\alpha)=M(a/f).$

For $a\in C_{usc}$, $f\in C_{lsc}$ and $z\in C$ we define
\begin{align}\label{xigh}
\xi_{a,f}([z]) := \xi_{a,f}(z) = M(a/z)M(z/f).
\end{align}
For $p \in \P(C)$ we also set
\begin{align}\label{xip}
    \xi_p(q) := e_H(q, p)e_H(v, p)^{-1}.
\end{align}
Note that if $x, y \in C$ are chosen such that $[x]=[y]=p$ and $M(x/v)=M(v/y)=1$, then
 \begin{align}\label{xipxyz}
     \xi_p([z]) = M(x/z)M(z/y) = \xi_{x,y}(z).
\end{align}

\begin{definition} A net $(p_\alpha)_\alpha$ in $\P(C)$ is called \emph{almost geodesic} if $\lim_\alpha e_H([v], p_\alpha) = \infty$ and for each $\lambda > 1$ there exists $\alpha_0$ such that for all $\alpha_0 \le \alpha \le \alpha'$ one has $$\lambda e_H([v], p_{\alpha'}) \ge e_H([v], p_\alpha)e_H(p_\alpha, p_{\alpha'}).$$
\end{definition}

It can be shown that the notion of almost geodesic net does not depend on the base-point $[v]$.

\begin{lemma}\label{ageo} Let $(p_\alpha)_\alpha$ be a net in $\P(C)$ with $\lim_\alpha e_H([v], p_\alpha) = \infty$. Let $x_\alpha$, $y_\alpha \in p_{\alpha}$ such that $M(x_\alpha/v)=M(v/y_\alpha)=1$. Then the following are equivalent:
\begin{enumerate}[label={\upshape(\arabic*)}]
    \item the net $(p_\alpha)_\alpha$ is almost geodesic;
    \item the nets $(x_\alpha)_\alpha$ and $(y_\alpha)_\alpha$ satisfy the hypotheses of \Cref{Mcont}.
\end{enumerate}
Moreover, if $a \in C_{usc}$ and $f\in C_{lsc}$ denote the pointwise limit of $(x_\alpha)_\alpha$ resp.\ $(y_\alpha)_\alpha$, then we have $M(a/v)=M(v/f)=1$ and $M(a/f)=0$, and $(\xi_{p_\alpha})_{\alpha}$ converges pointwise to $\xi_{a,f}$.
\end{lemma}
\begin{proof}
Since $e_H = e_F \cdot e_R$ and all functions satisfy the triangle inequality, we see that the net $(p_\alpha)_\alpha$ is $e_H$-almost geodesic if and only if the net $(x_\alpha)_\alpha$ is $e_R$-almost geodesic and the net $(y_\alpha)_\alpha$ is $e_F$-almost geodesic.  The net $(x_\alpha)$ is $e_R$-almost geodesic if and only if for each $\lambda > 1$ there exists $\alpha_0$ such that for all $\alpha_0 \le \alpha \le \alpha'$ one has, by virtue of the normalizations $M(x_\alpha/v)=M(x_{\alpha'}/v)=1$, that $$ \lambda = \lambda M(x_{\alpha'}/v) = \lambda e_R(v, x_{\alpha'}) \ge  e_R(v, x_\alpha)e_R(x_\alpha, x_{\alpha'}) = M(x_\alpha/v)M(x_{\alpha'}/x_\alpha)=M(x_{\alpha'}/x_\alpha)$$
and this is equivalent to $x_{\alpha'} \le \lambda x_\alpha$. Similarly one shows that the net $(y_\alpha)_\alpha$ is $e_F$-almost geodesic if and only if for each $\lambda > 1$ there exists $\alpha_0$ such that for all $\alpha_0 \le \alpha \le \alpha'$ one has $y_{\alpha'} \ge \lambda^{-1}y_\alpha$, proving the equivalence of the conditions.\\
\ind It follows from \Cref{Mcont} that $M(a/v)=\lim_\alpha M(x_\alpha/v) = 1$ and $M(v/f) = \lim_\alpha M(v/y_\alpha) = 1$. Moreover, by the same lemma $M(a/f)$ equals
\begin{equation*}
\lim_\alpha M(x_\alpha/y_\alpha) = \lim_\alpha M(x_\alpha/v)M(y_\alpha/v)^{-1} = \lim_\alpha (M(v/y_\alpha)M(y_\alpha/v))^{-1} = \lim_\alpha e_H(v, y_\alpha)^{-1} = 0.
\end{equation*}
For each $z\in C$ we also have $\lim_\alpha M(x_\alpha/z) = M(a/z)$ and $\lim_\alpha M(z/y_\alpha) = M(z/f)$, which using \eqref{xipxyz} yields $$\lim_\alpha \xi_{p_\alpha}([z]) = \lim_\alpha M(x_\alpha/z)M(z/y_\alpha) = M(a/z)M(z/f) = \xi_{a,f}([z]).$$
Therefore, $(\xi_{p_\alpha})_\alpha$ converges pointwise to $\xi_{a,f}$.
\end{proof}

\begin{definition}\label{BCdef} A function $\xi\colon \P(C) \to (0, \infty)$ is called a \emph{Busemann point} (of $(\P(C), e_H, [v])$) if there exists an almost geodesic net $(p_\alpha)_\alpha$ in $\P(C)$ such that $\xi_{p_\alpha}(q) \to \xi(q)$ for all $q\in \P(C)$.
\end{definition}

The set of Busemann points of $(\P(C), e_H, [v])$ has been determined by the fourth author in \cite{WalshID}. For an introduction to the general theory of Busemann points in metric spaces we refer to \cite{LRW25}.

\begin{theorem}
The set of Busemann points of $(\P(C), e_H, [v])$ is given by
\begin{equation}\label{BC}
B(C) := \{\xi_{a,f}: a \in C_{usc}, f \in C_{lsc}, M(a/v)=M(v/f)=1, M(a/f)=0\}.
\end{equation}
\end{theorem}
\begin{proof}
We have shown in \Cref{ageo} that each Busemann point belongs to $B(C)$. The converse is shown in \cite[Thm. 6.3, Thm. 7.1, Thm. 8.2 and Prop. 8.8]{WalshID}. We note that additive distance functions are used in the reference, but using the homeomorphism $\exp\colon \R \to (0, \infty)$ one can cast these results in the form of our multiplicative notation.
\end{proof}

It is convenient to define
\begin{equation}\label{RC}
    R(C) := \{a\in C_{usc}: M(a/v) = 1\} \setminus C
\end{equation}
and
\begin{equation}\label{FC}
    F(C) := \{f\in C_{lsc}: M(v/f) = 1\} \setminus C,
\end{equation}
so that
\begin{equation}
    B(C) = \{\xi_{a,f}: a \in R(C), f \in F(C), M(a/f)=0\}.
\end{equation}

For each $a \in R(C)$ and $f \in F(C)$ we write
\begin{equation}\label{F(a)}
F(a) := \{f \in F(C): \xi_{a,f} \in B(C)\} = \{f \in C_{lsc}: M(v/f)=1, M(a/f)=0\}
\end{equation}
and
\begin{equation}\label{Rf}
R(f) := \{a \in R(C): \xi_{a,f} \in B(C)\} = \{a \in C_{usc}: M(a/v)=1, M(a/f)=0\}.
\end{equation}

Let $F$ be a weak*-closed non-empty proper face of $K$. Then we define $I^{\infty}_F \in F(C)$ by
\begin{align}
    I^{\infty}_F(\psi) := \begin{cases}
        1 &\text{ if } \psi \in F,\\
        \infty &\text{ if }\psi \not\in F.
    \end{cases}
\end{align}
If $F = \{\psi\}$ with $\psi \in \partial_e K$, we write $I^\infty_\psi$ for $I^{\infty}_{\{\psi\}}$. Let $\psi \in \partial_e K$. We put $R(\psi) := R(I^\infty_\psi)$, so
\begin{equation}\label{R(psi)}
    R(\psi) = \{a\in C_{usc}: M(a/v)=1, a(\psi)=0\}.
\end{equation}
For $a \in R(\psi)$ we define $\xi_{a, \psi} := \xi_{a, I^\infty_\psi}$, so for $x\in C$ we have
\begin{equation}\label{xiapsi}
\xi_{a,\psi}([x]) = M(a/x)\psi(x).
\end{equation}

% where , $M(g/v)=1=M(v/h)$ and $M(g/h)=0$ (the last condition is equivalent to $h^{-1}(\R_{>0}) \cap g^{-1}(\R_{>0}) = \emptyset$).
% We remark that $g$ and $h$ are uniquely determined by $\xi_{g,h}$ in view of the following lemma.

% \begin{lemma}
% Let $\xi_{g,h} = \eta_g + \zeta_h$ be a Hilbert Busemann point. Let $\eta$ and $\zeta$ be Funk resp. reverse-Funk horofunctions such that $\xi_{g,h} = \eta + \zeta$. Then $\eta = \eta_g$ and $\zeta = \zeta_h$.
% \end{lemma}
% \begin{proof}
% Since $\xi_{g,h}$ is a Busemann point, we have $\delta_H(\xi_{g,h},\xi_{g,h})=0$. By [LemWal, Phdr, Thm. 4.9], we have that
% $\delta_H(\eta + \zeta, \eta_g + \zeta_h) = \delta_R(\eta, \eta_g) + \delta_F(\zeta, \zeta_h).$ We conclude that
% $$\delta_R(\eta, \eta_g) + \delta_F(\zeta, \zeta_h) = \delta_H(\eta + \zeta, \eta_g + \zeta_h) = \delta_H(\xi_{g,h},\xi_{g,h}) = 0.$$
% Since $\delta_R(\eta,\eta_g) \ge 0$ and $\delta_F(\zeta,\zeta_h) \ge 0$, it follows that $\delta_R(\eta, \eta_g) = \delta_F(\zeta, \zeta_h) = 0$, hence $\eta = \eta_g$ and $\zeta = \zeta_h$.
% \end{proof}

\section{Detour distance and Gromov products}\label{ddGpSec}
We introduce several numerical quantities from the theory of Busemann points which are invariant under base-point preserving isometries. We keep the notation of the preceding section.

\begin{definition} Let $\xi_{a,f}, \xi_{b,g} \in B(C)$.
\begin{enumerate}[label={\upshape(\arabic*)}]
\item The \emph{detour cost} from $\xi_{a,f}$ to $\xi_{b,g}$ is defined by
\begin{equation}
    \mathfrak{d}(\xi_{a,f}, \xi_{b,g}) := \sup_{q\in \P(C)} \xi_{a,f}(q)^{-1}\xi_{b,g}(q).
\end{equation}
\item The \emph{detour distance} between $\xi_{a,f}$ and $\xi_{b,g}$ is defined as the symmetrization of the detour cost:
\begin{equation}
    \mathfrak{e}(\xi_{a,f}, \xi_{b,g}) := \mathfrak{d}(\xi_{a,f}, \xi_{b,g})\mathfrak{d}(\xi_{b,g}, \xi_{a,f}).
\end{equation}
\item The \emph{Gromov product} of $\xi_{a,f}$ and $\xi_{b,g}$ is defined by
\begin{equation}
    (\xi_{a,f} \mid \xi_{b,g})_v := \inf_{q\in \P(C)} \xi_{a,f}(q)\xi_{b,g}(q).
\end{equation}
\end{enumerate}
We say that $\xi_{a,f}$ and $\xi_{b,g}$ belong to the same \emph{detour-part} if $\mathfrak{e}(\xi_{a,f}, \xi_{b,g}) < \infty$.
\end{definition}

\begin{lemma}\label{detourLem}
Let $\xi_{a,f}$ and $\xi_{b,g}$ be Busemann points of $(\P(C), e_H, [v])$. 
Then the (multiplicative) detour cost from $\xi_{a,f}$ to $\xi_{b,g}$ is given by
\begin{equation}\label{detourFormula}
    \mathfrak{d}(\xi_{a,f}, \xi_{b,g}) = M(b/a)M(f/g) \in [1,\infty].
\end{equation}
Moreover, we have
\begin{equation}\label{detge1}
\mathfrak{d}(\xi_{a,f}, \xi_{b,g}) = 1 \iff b \le a \text{ and } g \ge f.
\end{equation}

%In particular, $\mathfrak{d}(\xi_{a,f}, \xi_{b,g}) < \infty$ iff there exists $\lambda, \mu > 1$ such that $b \le \lambda a$ and $\mu g \ge f$.
\end{lemma}
\begin{proof}
The first formula is proven in \cite[Thm. 6.4, Thm. 7.2, Thm. 8.3]{WalshID}. Since we have $M(a/v)=M(b/v)=1$, it follows that $M(b/a)=M(b/a)M(a/v)\ge M(b/v)= 1$ with equality if and only if $b\le a$. Similarly one proves that $M(f/g)\ge 1$ with equality if and only if $f \le g$.
\end{proof}

The lemma below is cited from \cite[Thm. 8.4]{WalshID}.

\begin{lemma}
Let $\xi_{a,f}$ and $\xi_{b,g}$ be Busemann points of $(\P(C), e_H, [v])$. 
Then the (multiplicative) detour distance between $\xi_{a,f}$ and $\xi_{b,g}$ is given by
\begin{equation}\label{detdef}
    \mathfrak{e}(\xi_{a,f}, \xi_{b,g}) = M(b/a)M(a/b)M(f/g)M(g/f) \in [1, \infty].
\end{equation}
\end{lemma}
\begin{proof}
The equation is clear from \eqref{detourFormula}. %In particular, $\mathfrak{d}(\xi_{a,f}, \xi_{b,g}) < \infty$ iff there exists $\lambda, \mu > 1$ such that $\lambda^{-1}a \le b \le \lambda a$ and $\mu g \ge f \ge \mu^{-1}g$.
\end{proof}

It follows from \eqref{detge1} and \eqref{detdef} that two Busemann points $\xi_{a,f}$ and $\xi_{b,g}$ are equal if and only if their detour distance $\mathfrak{e}(\xi_{a,f}, \xi_{b,g})$ is equal to $1$, and that this happens only if $a=b$ and $f=g$; see \cite[Thm. 8.4]{WalshID}. The following lemma proves a stronger uniqueness property, where functions of the shape $M(a/\cdot)$ and $M(\cdot/f)$ are replaced by arbitrary functions $\eta, \zeta\colon C \to (0,\infty)$ satisfying a triangle inequality.

\begin{lemma}\label{BusemannFactorUniqueness}
Let $\xi=\xi_{a,f}$ be a Busemann point of $(\P(C), e_H, [v])$ with $M(a/v)=M(v/f)=1$. Suppose that $\xi = \zeta \cdot \eta$, where the functions $\zeta, \eta \colon C\to(0,\infty)$
satisfy $\zeta(v)=\eta(v)=1$ and
\[
\zeta(x)\le M(y/x)\zeta(y),
\qquad
\eta(x)\le M(x/y)\eta(y)
\]
for all $x,y\in C$. Then for all $x\in C$ we have
\[
\zeta(x)=M(a/x),
\qquad
\eta(x)=M(x/f).
\]
\end{lemma}
\begin{proof}
Choose an almost geodesic net $([y_\alpha])_\alpha$ in $\P(C)$ converging
to $\xi$, and choose representatives $y_\alpha\in C$ with $M(y_\alpha/v)=1$. By \cite[Lemma 4.4]{LRW25} we have
\begin{equation}\label{BusemannCalibration}
M(y_\alpha/v)\zeta(y_\alpha) \cdot M(v/y_\alpha)\eta(y_\alpha)= e_H(v,y_\alpha)\xi(y_\alpha)\longrightarrow 1.
\end{equation}
Since the inequalities $M(y_\alpha/v)\zeta(y_\alpha) \ge \zeta(v)=1$ and $M(v/y_\alpha)\eta(y_\alpha) \ge \eta(v) = 1$ hold, it follows that $\lim_\alpha M(y_\alpha/v)\zeta(y_\alpha) = \lim_\alpha M(v/y_\alpha)\eta(y_\alpha) = 1$.
For each $x\in C$ we have
\begin{equation}
    \zeta(x) \le M(y_\alpha/v)\zeta(y_\alpha) \cdot \frac{M(y_\alpha/x)}{M(y_\alpha/v)} \to 1 \cdot M(a/x).
\end{equation}
Similarly, $\eta(x) \le M(x/f)$. Since $\zeta(x)\eta(x)=\xi(x)=M(a/x)M(x/f)$, both inequalities must be equalities, so $\zeta(x)=M(a/x)$ and $\eta(x)=M(x/f)$.
\end{proof}

\begin{theorem}\label{GrThm}
Let $\xi_{a,f}$ and $\xi_{b,g}$ be Busemann points of $(\P(C), e_H, [v])$. 
Then the (multiplicative) Gromov product between $\xi_{a,f}$ and $\xi_{b,g}$ is given by
\begin{equation}\label{GDef}
    (\xi_{a,f} \mid \xi_{b,g})_v = M(b/f)M(a/g) \in [0,1].
\end{equation}
\end{theorem}
\begin{proof}
Using \Cref{ageo} we can find nets $(x_\alpha)_{\alpha}$ and $(y_\alpha)_{\alpha}$ in $C$ with $p_\alpha := [x_\alpha] = [y_\alpha]$ satisfying the hypotheses of \Cref{Mcont} such that $\xi_{x_\alpha, y_\alpha}$ converges to $\xi_{a,f}$. It is shown in \cite[Prop. 4.2]{CaDP} that for each almost geodesic net $(q_\beta)_\beta$ converging to $\xi_{b,g}$ one has
%We can find a net $((x_\alpha, \tilde{x}_{\alpha}))_{\alpha}$ in $C \times C$ with $[\tilde{x}_{\alpha}]=[x_\alpha]$ for each $\alpha$, such that $(x_\alpha)_\alpha$ is a nonincreasing net converging to $a$ and $(\tilde{x}_\alpha)_\alpha$ is a nondecreasing net converging to $f$. Since $\xi_{b,g}$ is a Busemann point, we can find an almost geodesic $([y_\beta])_\beta$ converging to $\xi_{b,g}$. We obtain that
\begin{align*}
(\xi_{a,f}\mid\xi_{b,g})_v
&= \lim_{\alpha, \beta} e_H(x_\alpha, q_\beta)e_H(x_\alpha, v)^{-1}e_H(v, q_\beta)^{-1}\\
&= \lim_\alpha \left(e_H(x_\alpha, v)^{-1}\lim_\beta e_H(x_\alpha, q_\beta)e_H(v, q_\beta)^{-1}\right)\\
&= \lim_\alpha e_H(x_\alpha, v)^{-1}\xi_{b,g}(x_\alpha).
\end{align*}
%Note that $e_H(x_\alpha, v) = M(x_\alpha/v)M(v/x_\alpha)$ and $\xi_{b,g}(x_\alpha) = M(b/x_\alpha)M(x_\alpha/g)$. 
Since $\lambda y_\alpha = x_\alpha$ for some $\lambda > 0$ we have
$M(v/y_\alpha) = M(v/x_\alpha)\lambda$ and $M(b/y_\alpha) = M(b/x_\alpha)\lambda$, which gives
\begin{align*}
e_H(x_\alpha, v)^{-1}\xi_{b,g}(x_\alpha)
&= M(x_\alpha / v)^{-1}M(x_\alpha/g)M(v/x_\alpha)^{-1}M(b/x_\alpha)\\
&= M(x_\alpha / v)^{-1}M(x_\alpha/g)M(v/y_\alpha)^{-1}M(b/y_\alpha).
\end{align*}
Using \Cref{Mcont} and $M(a/v)M(v/f)=\xi_{a,f}(v)=1$, we find that
%Since $(x_\alpha)_\alpha$ is a nonincreasing net and $(\tilde{x}_\alpha)_\alpha$ is a nondecreasing net, we have that each of the nets $(x_\alpha/v)_\alpha$, $(x_\alpha/g)_\alpha$, $(v/\tilde{x}_\alpha)_\alpha$ and $(b/\tilde{x}_\alpha)_\alpha$ is a nonincreasing net of upper semicontinuous functions on $K$ converging pointwise to $a/v$, $a/g$, $v/f$ resp.\ $b/f$, from where $\lim_\alpha M(x_\alpha/v)=M(a/v)$ and similarly for the other three nets.
%Since $M(a/v)=1=M(v/f)$, we find that
\begin{align*}
    \lim_\alpha e_H(x_\alpha, v)^{-1}\xi_{b,g}(x_\alpha)
    &= M(a/v)^{-1}M(a/g)M(v/f)^{-1}M(b/f)\\
    &= M(a/g)M(b/f),
\end{align*}
hence $(\xi_{a,f}\mid \xi_{b,g})_v= M(a/g)M(b/f)$. Since $a,b\le v\le f,g$, we have $M(a/g), M(b/f) \in [0,1]$, hence $M(a/g)M(b/f)\in [0,1]$.
\end{proof}

%%FOF%%
We have the following characterization of when the Gromov product, which takes values in $[0,1]$ by \Cref{GrThm}, is either $0$ or $1$.

\begin{corollary}
Let $\xi_{a,f}$, $\xi_{b,g}$ be Busemann points of $(\P(C), e_H, [v])$.
\begin{enumerate}[label={\upshape(\arabic*)}]
    \item We have $(\xi_{a,f} \mid \xi_{b,g})_v > 0$ if and only if there exist $\phi_1, \phi_2 \in K$ such that $b(\phi_1) > 0$, $f(\phi_1) < +\infty$, $a(\phi_2) > 0$ and $g(\phi_2) < +\infty$.
    \item We have $(\xi_{a,f} \mid \xi_{b,g})_v = 1$ if and only if there exist $\phi_1, \phi_2 \in K$ such that $b(\phi_1) = 1 = f(\phi_1)$ and $a(\phi_2) = 1 = g(\phi_2)$.
\end{enumerate} 
\end{corollary}
\begin{proof}
For each $a\in R(C)$ and $f\in F(C)$, by upper semi-continuity of $a/f\colon K \to [0,\infty)$, there exists $\psi \in K$ with $a(\psi)/f(\psi)=M(a/f)$. The result now readily follows from \eqref{GDef}.
\end{proof}

We remark that the definitions of the Busemann boundary and the related sets given in this and the preceding section are dependent on the choice of order unit $v\in C$ despite its suppression in the notation. However, it is true for
general metric spaces that there exists a homeomorphism preserving the detour distance between the Busemann boundaries defined relative to two different base-points. We will make this bijection explicit in the forthcoming \Cref{couRem}.

\section{Geodesics and the triangle inequality}\label{TriaSec}
In this section, we prove various preliminary results related to geodesics and the triangle inequality. Although straight-line segments in the Hilbert geometry are always geodesic, there could be many more geodesics. In order to study this phenomenon, we examine the equality case in the triangle inequality in \Cref{mi}. We prove that Busemann functions are $1$-Lipschitz in \Cref{optPathProp} and also examine the equality case there. In \Cref{dcKcrit} we give a Hilbert-metric characterization of the states which are not strictly positive, and in \Cref{dcK} we show there are enough such states to norm $V$. Finally, we describe the Busemann limit of a straight-line geodesic in \Cref{straight} and in \Cref{straightdp}.\\
\ind We keep the notation of \Cref{BusSec} and \Cref{ddGpSec}.
For $a \in C_{usc}$ and $f \in C_{lsc}$ we set
$$\argmax(a/f) := \{\psi \in K: \tfrac{a(\psi)}{f(\psi)} = M(a/f)\}.$$
Note that for all $\lambda, \mu \in (0, \infty)$ one has
\begin{equation}\label{Mh1-1}
M(\lambda a/\mu f) = (\lambda/\mu)M(a/f)
\end{equation}
and 
\begin{equation}\label{dull}
\argmax(a/f)=\argmax(\lambda a/\mu f),
\end{equation} as we have already seen in case $a,f\in C$. If $M(a/f)>0$, then the function $g = M(a/f)f-a$ is affine and lower semi-continuous and $\argmax(a/f)=g^{-1}(0)$ is a weak*-closed face of $K$. This is also true when $M(a/f)=0$, because $\argmax(a/f)=K$ in this case.

\begin{lemma}\label{Maxftr} For all $a\in C_{usc}$, $x\in C$ and $f\in C_{lsc}$ with $a\neq 0$ and $f\not\equiv\infty$, the inequality
\begin{equation}\label{Mtriangel}
    M(a/f) \le M(a/x)M(x/f)
\end{equation}
holds with equality if and only if
\begin{equation}
    \argmax(a/x) \cap \argmax(x/f) \neq \emptyset,
\end{equation}
in which case $\argmax (a/x) \cap \argmax(x/f) = \argmax(a/f)$.
\end{lemma}
\begin{proof}
It follows from $a\le M(a/x)x$ and $x\le M(x/f)f$ that $a\le M(a/x)M(x/f)f$, hence $M(a/f)\le M(a/x)M(x/f)$.\\
\ind Suppose that $M(a/x)M(x/f)=M(a/f)$. Let $\psi \in K$ such that $a(\psi)/f(\psi) = M(a/f)$. Then
$$M(a/f)=a(\psi)/f(\psi) =(a(\psi)/x(\psi))(x(\psi)/f(\psi)) \le M(a/x)M(x/f)=M(a/f),$$
forcing $M(a/x)=a(\psi)/x(\psi)$ and $M(x/f)=x(\psi)/f(\psi)$, that is, $\psi \in \argmax(a/x)\cap \argmax(x/f)$.\\
\ind Conversely, if $\psi \in \argmax(a/x)\cap \argmax(x/f)$, then
$$M(a/f) \ge a(\psi)/f(\psi) = (a(\psi)/x(\psi))(x(\psi)/f(\psi)) = M(a/x)M(x/f) \ge M(a/f),$$
hence we have $M(a/x)M(x/f)=M(a/f)$. Incidentally, we deduce from the above equation that $\argmax(a/x)\cap \argmax(x/f) = \argmax(a/f)$.
\end{proof}

\begin{lemma}\label{mi} Let $x, y, z \in C$. Then
\begin{equation}
e_H([x],[y])e_H([y],[z])=e_H([x],[z])
\end{equation}
holds if and only if
\begin{equation*}
    \argmax (x/y) \cap \argmax(y/z) \neq \emptyset \neq \argmax (y/x) \cap \argmax (z/y),
\end{equation*}
in which case we have both
\begin{equation}\label{zyxxyz}
    \argmax(x/y)\cap \argmax(y/z)=\argmax(x/z)
\end{equation}
and
\begin{equation}\label{xyzzyx}
\argmin(x/y)\cap \argmin(y/z)=\argmin(x/z).
\end{equation}
\end{lemma}
\begin{proof}
We have that $e_H(x,y)e_H(y,z)=e_H(x,z)$ if and only if $e_F(x,y)e_F(y,z)=e_F(x,z)$ and $e_R(x,y)e_R(y,z)=e_R(x,z)$, that is, $M(x/y)M(y/z)=M(x/z)$ and $M(y/x)M(z/y)=M(z/x)$. The lemma now follows from \Cref{Maxftr}, on noting that $\argmin(x/y)=\argmax(y/x)$.
\end{proof}

\begin{proposition}\label{optPathProp} Let $\xi_{a,f} \in B(C)$ and let $x,y \in C$. Then we have
$$e_H(x,y)^{-1} \le \xi_{a,f}(x)\xi_{a,f}(y)^{-1} \le e_H(x,y).$$
The minimum is achieved if and only if
\begin{equation}\label{ximin}
\argmax \left(\frac{a}{x}\right) \cap \argmax\left(\frac{x}{y}\right) \neq \emptyset \neq \argmax \left(\frac{x}{f}\right) \cap \argmax\left(\frac{y}{x}\right).
\end{equation}
The maximum is achieved if and only if
\begin{equation}\label{ximax}
\argmax\left(\frac{a}{y}\right) \cap \argmax\left(\frac{y}{x}\right) \neq \emptyset \neq \argmax \left(\frac{y}{f}\right) \cap \argmax\left(\frac{x}{y}\right).
\end{equation}
\end{proposition}
\begin{proof}
We first prove that $\xi_{a,f}(y) \le \xi_{a,f}(x)e_H(x,y)$ holds with equality if and only if \eqref{ximin} is satisfied. By \Cref{Maxftr}, we have $M(a/y) \le M(a/x)M(x/y)$ with equality if and only if we have $\argmax(a/x) \cap \argmax(x/y) \neq \emptyset$. Similarly, $M(y/f) \le M(x/f)M(y/x)$ and equality holds precisely when $\argmax(x/f) \cap \argmax(y/x) \neq \emptyset$. Taking the product of these inequalities informs us that
$$\xi_{a,f}(y) = M(a/y)M(y/f) \le M(a/x)M(x/y) \cdot M(x/f)M(y/x) = \xi_{a,f}(x)e_H(x,y),$$
the equality case being given by \eqref{ximin}. The result for the other inequality follows by interchanging the roles of $x$ and $y$.
\end{proof}

%Let $\partial_s K = \{\psi \in \partial_e K : \exists 0 \neq g \in C_{usc}, g(\psi) = 0\}$. Similarly, let $\delta_s L$ be the set of $\psi \in \partial_e L$ for which $R(\psi)$ is nonempty.

We let $\partial_c K$ be the subset of $\partial_e K$ consisting of $\psi$ for which $R(\psi)$ contains a continuous function:
\begin{equation}\label{deltacKDef}
\partial_c K := \{\psi \in \partial_e K: R(\psi) \cap \partial V_+ \neq \emptyset \}.    
\end{equation} In other words, $\partial_c K$ is the set of pure states $\psi$ on $(V, C, v)$ which are not strictly positive, i.e.\ there exists a non-zero $a\in V_+$ such that $\psi(a) = 0$. A Hilbert-metric criterion for membership of $\partial_c K$ is provided by the following lemma. 

\begin{lemma}\label{dcKcrit}
Let $\psi \in \partial_eK$. Then $
\psi \in \partial_c K$ if and only if there exist $a \in R(\psi)$ and distinct $p,q\in \P(C)$ such that $\xi_{a,\psi}(p) \xi_{a, \psi}(q)^{-1}=e_H(p,q)$.
\end{lemma}
\begin{proof}
Suppose that $\psi \in \partial_c K$. Then by definition there exists $0 \neq a\in \partial V_+$ with $a(\psi) = 0$. After multiplying $a$ by a positive real number, we may assume that $M(a/v)=1$, so that $a \in R(\psi)$. Let $x = \frac{1}{2}(a+v) \in C$ and note that $a\le x\le v$ and $\psi \in \argmin (a/v) = \argmin (x/v)$. Set $p := [v]$ and $q := [x]$. We find that $e_H(p,q)=M(x/v)M(v/x)= 2$ as well as $\xi_{a,\psi}(p)=\xi_{a,\psi}(v)=1$ and $\xi_{a,\psi}(q) = M(a/x)\psi(x) = \frac{1}{2}$. Therefore we have $\xi_{a,\psi}(p)\xi_{a,\psi}(q)^{-1}=2=e_H(p,q)>1$, as desired.\\
\ind Conversely, suppose $a \in R(\psi)$ and distinct $p,q \in \P(C)$ satisfy $\xi_{a, \psi}(p)\xi_{a, \psi}(q)^{-1}=e_H(p,q)$. Choose $x,y\in C$ with $p=[x]$ and $q=[y]$. We may assume that $M(x/y)=1$, hence $y-x \in \partial V_+ \setminus \{0\}$. Since \eqref{ximax} gives $\psi \in \argmax (x/y)$, we find $(y-x)(\psi)=0$. Then $\lVert y-x\rVert^{-1}(y-x) \in V_+ \cap R(\psi)$, from where $\psi \in \partial_c K$.
\end{proof}

\begin{lemma}
\label{dcK}
Assume $\dim V \ge 2$. For all $x,y \in C$ we have
\begin{equation}
    M(x/y) = \max_{\phi \in \partial_c K} \frac{\phi(x)}{\phi(y)}.
\end{equation}
\end{lemma}
\begin{proof}
First of all, it is clear that $M(x/y) \ge \phi(x)/\phi(y)$ for each $\phi \in K$. To prove the reverse inequality, set $\lambda := M(x/y)$. Because $V_+$ is norm-closed, we have $\lambda y - x \in \partial V_+$. If $x \neq \lambda y$ then the set $\{\rho \in K: (\lambda y - x)(\rho)=0\}$ is a non-empty weak*-closed face of $K$, which by the Krein--Milman theorem contains an extreme point $\phi$. Then $\phi \in \partial_c K$ and $\phi(x)=\lambda \phi(y)$. If $\lambda y = x$, then we take an arbitrary $\phi \in \partial_c K$. Note that $\partial_c K \neq \emptyset$, because otherwise by the same argument any two elements of $C$ would be linearly dependent, which contradicts $\dim V \ge 2$.
\end{proof}

Let $a\in \partial V_+$ and $x \in V_+$ be linearly independent such that $a+ x \in C$. We define the following function 
\begin{equation}
\ell_{a,x}\colon (0,\infty) \to \P(C), \quad \ell_{a,x}(t) := [a + t^{-1}x],
\end{equation}
which parametrizes the image in $\P(C)$ of an open line segment in $C$. Since the Hilbert geometry attached to a $2$-dimensional order unit space is isometric to $\R$, it follows that $\ell_{a,x}$
is a geodesic. We will call $\ell_{a,x}$ a \emph{straight-line geodesic}. In the following lemma, we determine the Busemann limit of a straight-line geodesic.

\begin{lemma}\label{straight}
Let $a\in \partial V_+$ and $x \in V_+$ be linearly independent such that $a+ x \in C$. Let $\tilde{x}$ be the positive multiple of $x$ such that $\min \{\tilde{x}(\psi): \psi \in K \cap a^{-1}(0)\} = 1$ and let $\tilde{a}$ be the positive multiple of $a$ such that $M(\tilde{a}/v)=1$. 
Then $\ell_{a,x}$ is a (non-unit speed) geodesic which converges as $t\to \infty$ to the Busemann point $\xi_{\tilde{a}, f}$, where $f(\psi) :=I^{\infty}_{a^{-1}(0)}(\psi)\tilde{x}(\psi)$ for $\psi \in K$.
\end{lemma}
\begin{proof}
Since $\ell_{\tilde{a},\tilde{x}}$ is merely a reparametrization of $\ell_{a,x}$, we may assume without loss of generality that $a = \tilde{a}$ and $x = \tilde{x}$. For each $t>0$, let $x_t := a + t^{-1}x$ and $\tilde{x}_t := tx_t = x+ta$. The net $(x_t)_{t>0}$ is non-increasing with pointwise limit $a$, while $(\tilde{x}_t)_{t>0}$ is non-decreasing and converges pointwise to $f$. These nets satisfy the hypotheses of \Cref{Mcont}, hence $M(x_t/y) \to M(a/y)$ and $M(y/\tilde{x}_t) \to M(y/f)$ as $t\to \infty$. Since $M(v/f)=M(a/v)=1$ and $[x_t]=[\tilde{x}_t]$, it follows for $y\in C$ that
\begin{align*}
\lim_{t\to \infty} e_H(\ell_{a,x}(t), y)e_H(\ell_{a,x}(t), v)^{-1}
&= \lim_{t\to \infty} M(x_t/y)M(x_t/v)^{-1}M(y/x_t)M(v/x_t)^{-1}\\
&= \lim_{t\to \infty} M(x_t/y)M(x_t/v)^{-1}M(y/\tilde{x}_t)M(v/\tilde{x}_t)^{-1}\\ &= M(a/y) \cdot 1 \cdot M(y/f) \cdot 1^{-1} = \xi_{a,f}(y). \qedhere
\end{align*}
\end{proof}

\begin{lemma}\label{straightdp}
Let $a \in \partial V_+ \setminus \{0\}$ and let $x,y \in V_+$ such that $a+x, a+y \in C$. Then the straight-line geodesics $\ell_{a,x}(t)$ and $\ell_{a,y}(t)$ converge as $t \to \infty$ to Busemann points in the same detour-part.
\end{lemma}
\begin{proof}
Let $\tilde{a} := M(a/v)^{-1}a \in R(C)$ and let $I := I^{\infty}_{a^{-1}(0)} \in F(C)$.
By \Cref{straight}, the limit Busemann points of $\ell_{a,x}$ and $\ell_{a,y}$ are given by $\xi_{\tilde{a},f}$ resp.\ $\xi_{\tilde{a},g}$, where $[f] = [I \cdot x]$ and $[g] = [I \cdot y]$. Since $a+x \in C$, the restriction of $x$ to $a^{-1}(0)$ is strictly positive and weak*-continuous, so there exists $\lambda > 1$ satisfying $\lambda^{-1} \le x(\psi) \le \lambda$ for all $\psi \in a^{-1}(0)$. Since $[f]=[I \cdot x]$, it follows that $M(f/I), M(I/f) \le \lambda < \infty$ and that $\xi_{\tilde{a},f}$ belongs to the same detour-part as $\xi_{\tilde{a}, I}$. Since $\xi_{\tilde{a},g}$ also belongs to this detour-part by the same argument, we conclude.
\end{proof}

\section{Unique geodesics}\label{ugeoSec}
De la Harpe gave a characterization of unique geodesics for Hilbert's metric \cite{DlH}.
In this section, we formulate and prove the analogous result for Hilbert's projective metric. This criterion generalizes a characterization of unique geodesics for Hilbert's metric on the open cone of a JB-algebra given by the first and second authors in \cite{LemRoeUGeo}. Let $(V, C, v)$ be an order unit space, not assumed to be complete.\\
\ind Given $a\in V_+$, we will denote the principal order ideal of $V$ generated by $a$ as $$I_a := \{x\in V: -\lambda a \le x \le \lambda a \text{ for some }\lambda > 0\}.$$

\begin{lemma}\label{gvLem} Let $v\in C$ and let $a\in [0,v]$. Then $a \in \partial_e [0,v]$ if and only if $I_a \cap I_{v-a} = \{0\}$.
\end{lemma}
\begin{proof} Suppose $a = \frac{1}{2}(a_1+a_2)$ where $0\le a_1,a_2\le v$ and $a_1\neq a\neq a_2$. Then $a_1, a_2 \in I_a$, hence $a_1 - a_2 \in I_a$. Similarly, $v-a=\frac{1}{2}((v-a_1)+(v-a_2))$ implies $v-a_1, v-a_2 \in I_{v-a}$, from where $a_1 - a_2 = (v-a_2)-(v-a_1) \in I_{v-a}$. We conclude that $0\neq a_1 - a_2 \in I_a \cap I_{v-a}$.\\
\ind Conversely, let $f \in I_a \cap I_{v-a}$ be non-zero. After scaling $f$, we may suppose $-a \le f\le a$ and $a-v\le f\le v-a$. Then $0\le a\pm f \le v$, so $a\pm f \in [0,v]$, while $a=\frac{1}{2}((a+f)+(a-f))$. Since $a+f \neq a-f$, we conclude that $a\not\in \partial_e [0,v]$.
\end{proof}

\begin{theorem}[de la Harpe]\label{DlHUgeo}
Let $E$ be a real linear space, and let $\Omega \subset E$ be a Hilbert geometry. Let $p, q \in \Omega$ and $r, s \in \partial \Omega$ be four distinct points such that $r$, $p$, $q$ and $s$ lie on a line in that order. Then the straight-line segment between $p$ and $q$ is not uniquely geodesic if and only if there exist non-zero $z, w \in E$ and a two-dimensional affine subspace $A \subset E$ such that $\{r\pm z, s \pm w\} \subset \overline{\Omega} \cap A$.
\end{theorem}
\begin{proof}
See \cite[Prop. 2]{DlH}.
\end{proof}

\begin{theorem}\label{ugeo}
Let $x,y \in C$ be linearly independent. Let $a, b \in \partial V_+$ such that $x \in \R_{>0}a+\R_{>0}y$ and $y \in \R_{>0}b+\R_{>0}x$. Then the following are equivalent:
\begin{enumerate}[label={\upshape(\arabic*)}]
\item there exists a unique geodesic between $[x]$ and $[y]$;
\item $\ell_{a,b}$ is uniquely geodesic;
\item $I_a \cap I_b = \{0\}$;
    \item $a/M(a/y) \in \partial_e [0,y]$;
    \item $b/M(b/x)\in \partial_e [0,x]$.
\end{enumerate}
\end{theorem}
\begin{proof}
First, we show that conditions (3), (4) and (5) are equivalent, for which we may assume that $M(a/y)=M(b/x)=1$. Note that $0\le a, y-a \le y$, and $a, y-a \in \partial V_+$, so that $[y-a] = [b]$. By \Cref{gvLem} we have $I_a \cap I_{y-a} = \{0\}$ if and only if $a \in \partial_e [0,y]$. Since $I_{y-a}=I_b$, we conclude that (3) and (4) are equivalent. By symmetry, (3) and (5) are also equivalent.\\
\ind We now prove that conditions (1) and (3) are equivalent. Assume that the straight-line segment between $[x]$ and $[y]$ is not uniquely geodesic. Then there exists $z\in C \setminus \spn \{x,y\}$ such that $e_H(x,z)e_H(z,y)=e_H(x,y)$. To show $I_a \cap I_b \neq \{0\}$, without loss of generality we may assume that $V = \spn \{x,y,z\}$. Let $\sigma$ be a strictly positive state on $V$. Let $H := \{w\in V: \sigma(w)=1\}$ be the corresponding base of $V_+$ and $\Omega := C \cap H$. After rescaling $a,b,x,y,z$, we can assume that $\{a,b,x,y,z\} \subset \overline{\Omega}$. By \Cref{DlHUgeo} there exist non-zero $u,w \in \sigma^{-1}(0)$ such that $a \pm u, b \pm w \in \overline{\Omega}$ and the four points $a\pm u, b\pm w$ are contained in a two-dimensional affine subspace. Therefore, these four points are linearly dependent in $V$, say
$$f := \lambda_0 (a+u) + \lambda_1 (a-u) = \lambda_2 (b+w) + \lambda_3 (b-w)$$
for suitable $\lambda_i \in \R$ not all zero. By symmetry, we may assume that $\lambda_0 \neq 0$ or $\lambda_1 \neq 0$.  Since $a+u$ and $a-u$ are linearly independent, it follows that $f\neq 0$. 
Since $a\pm u \in I_a$, while $b\pm w \in I_b$ it follows that $0 \neq f \in I_a \cap I_b$, as desired.\\
\ind Conversely, assume there exists $0 \neq f \in I_a \cap I_b$. Again, by working in $\spn \{a, b, f\}$ we may assume $V$ is finite-dimensional. Let $\sigma$ be a strictly positive state on $V$. We may normalize $a$ and $b$ so that $\sigma(a)=\sigma(b)=1$. On replacing $f$ by a suitable non-zero multiple, we may assume in addition that $\sigma(f)\ge 0$ and $\pm f \le a,b$.
Let
$$a_\pm := a \pm \tfrac{1}{1+\sigma(f)}(f-\sigma(f)a).$$
Since $a\pm f \ge 0$, we have $a_{\pm} \ge 0$ and $\sigma(a_\pm)=\sigma(a)=1$, hence $a_\pm \in \overline{\Omega}$.
Analogously,
$$b_\pm := b \pm \tfrac{1}{1+\sigma(f)}(f-\sigma(f)b) \in \overline{\Omega}.$$
Now $\{a_\pm, b_\pm\} \subset \spn \{a, b, f\} \cap \overline{\Omega}$ and $\spn \{a, b, f\} \cap \sigma^{-1}(1)$ is a $2$-dimensional plane. According to \Cref{DlHUgeo}, the straight-line segment connecting $x$ and $y$ in $\Omega$ is not uniquely geodesic, hence condition (1) is violated.\\
\ind Finally we consider condition (2). By definition $\ell_{a,b}$ is a unique geodesic if and only if for all $s < t$ the straight-line segment between the points $[x]:=\ell_{a,b}(t)$ and $[y]:=\ell_{a,b}(s)$ is a unique geodesic. Since property (3) does not depend on $s<t$, neither does (1), and it follows that (1) and (2) are equivalent.
\end{proof}

Therefore, the set of uniquely geodesic rays in $\P(C)$ emanating from the base-point $[v]$ is in bijection with the extreme points of the order interval $[0,v]$ different from $0$ and $v$. Note that $[0, v]$ is affinely isomorphic to the closed unit ball $[-v, v]$. It follows from the Krein--Milman and Banach--Alaoglu theorems that an order unit space which is a Banach dual space, e.g. a JBW-algebra, has an abundance of unique geodesics.
The following corollary generalizes the characterization of unique geodesics for Hilbert's metric from the setting of unital C*-algebras with a strictly positive state and finite-dimensional JB-algebras in \cite[Thm.\ 5.2 resp.\ Thm.\ 6.3]{LemRoeUGeo} to arbitrary unital JB-algebras. 

\begin{corollary}
Let $A$ be a unital JB-algebra and let $x,y \in A^\circ_+$ be linearly independent. Then there exists a uniquely geodesic segment between $[x]$ and $[y]$ if and only if the spectrum $\sigma(U_{y^{-1/2}}(x))$ consists of two points.
\end{corollary}
\begin{proof}
Let $e = 1_A$. After applying the gauge-preserving bijection $U_{y^{-1/2}},$ we may assume that $y=e$. We can assume in addition that $M(x/e)=1$ and thus write $x=(1-t)a+te$ with $t \in (0,1)$ and $a\in \partial A_+$ satisfying $M(a/e)=1$. By \Cref{ugeo} there exists a uniquely geodesic segment between $[x]$ and $[e]$ if and only if $a \in \partial_e [0, e]$. It is well known (see \cite[Prop. 1.40]{AS03}) that the extremal points of the positive unit ball in a JB-algebra are precisely the projections. On the other hand, an element $p$ in a JB-algebra is a non-trivial projection if and only if $\sigma(p) = \{0,1\}$. It follows that $a\in \partial_e [0,e]$ if and only if $\sigma(a)=\{0,1\}$. Since $a\in \partial A_+$ and $M(a/e)=1$, we have $\sigma(a)=\{0,1\}$ if and only if $\sigma(a)$ consists of two points. Since $\sigma(e)=\{1\}$ and $x=(1-t)a+te$, it follows that $\sigma(x)=t + (1-t)\sigma(a)$, so $\sigma(x)$ and $\sigma(a)$ have the same number of elements. The corollary follows.
\end{proof}

\section{Akinness is preserved}\label{pureSec}
Throughout Sections \ref{pureSec} to \ref{noFlipSec}, we work in the following setting. We let $(V, C, v)$ and $(W, D, w)$ be complete order unit spaces with state spaces $K$ resp.\ $L$. Moreover, $\Phi\colon \P(C) \to \P(D)$ is a bijective Hilbert isometry such that $\Phi([v])=[w]$. The following lemma shows that $\Phi$ induces a bijection between the respective sets of Busemann points, which preserves the numerical quantities defined in \Cref{ddGpSec}.

\begin{lemma} There exists a unique bijection $\Phi \colon B(C) \to B(D)$ such that
\begin{equation}\label{duh}
\Phi(\xi)(\Phi(p))=\xi(p)
\end{equation}
for all $\xi \in B(C)$ and $p\in \P(C)$. It preserves the detour cost, detour distance and Gromov product, i.e.\ for all $\xi_0, \xi_1 \in B(C)$ one has
\begin{equation}
    \mathfrak{d}(\xi_0, \xi_1)=\mathfrak{d}(\Phi(\xi_0), \Phi(\xi_1)), \quad \mathfrak{e}(\xi_0, \xi_1) = \mathfrak{e}(\Phi(\xi_0), \Phi(\xi_1)), \quad (\xi_0 \mid \xi_1)_v = (\Phi(\xi_0) \mid \Phi(\xi_1))_w.
\end{equation}
\end{lemma}
\begin{proof}
This is plain from the fact that almost geodesics, Busemann points, the detour cost, etc., are intrinsically defined in terms of the Hilbert metric and the base-points $[v]$ and $\Phi([v])=[w]$.
\end{proof}

\begin{definition}
We say that two Busemann points $\xi_1 =: \xi_{a_1,f_1}$ and $\xi_2 =: \xi_{a_2, f_2}$ of $(\P(C), e_H, [v])$ are \emph{akin} if $a_1 = a_2$ or $f_1 = f_2$ holds. A set $\Xi$ of Busemann points is called \emph{akin} if each pair of points $\xi_1, \xi_2 \in \Xi$ is akin.  
\end{definition}
Note that each akin set of Busemann points is included in $\{\xi_{a_0,f}: f \in F(a_0)\}$ for some $a_0 \in R(C)$ or in $\{\xi_{a,f_0}: a \in R(f_0)\}$ for some $f_0\in F(C)$.  

\ind The goal of this section is to prove that $\xi_1$ and $\xi_2$ are akin if and only if $\Phi(\xi_1)$ and $\Phi(\xi_2)$ are akin. We will first prove this statement under the assumption that $\xi_1$ and $\xi_2$ belong to the same detour-part, making use of the following lemma.

\begin{lemma}\label{Mabcd}
Let $(V, C, v)$ be an order unit space and let $b,c,d,e\in C$ be four points. Suppose that
\begin{enumerate}[label={\upshape(\arabic*)}]
    \item for all $x,y \in \{b,c,d,e\}$ we have $M(x/y)\ge 1$;
    \item for all $x \in \{b,c,d,e,b+e,c+d\}$ we have
    \begin{equation}\label{MM=MM}
    M(x/b)M(x/e)=M(x/c)M(x/d).    
    \end{equation}
\end{enumerate}
Then $\{b,e\}=\{c,d\}$.
\end{lemma}
\begin{proof}
%Because both members of \eqref{MM=MM} are homogeneous of degree $2$ in $x$, this equation holds whenever $x$ is a non-zero positive linear combination of $b,c,d,e$. 
We will use below that
\begin{equation}\label{ab>}
1+\alpha \beta \ge \alpha + \beta \quad \text{ for all } \alpha, \beta \in [1, \infty)
\end{equation} with equality if and only if $\alpha = 1$ or $\beta = 1$. Indeed, $1+\alpha\beta - \alpha - \beta = (1-\alpha)(1-\beta) \ge 0$, and equality occurs precisely when $\alpha = 1$ or $\beta = 1$.\\
\ind We now have the following chain of inequalities, justified below:
\begin{align*}
M((b+e)/b)M((b+e)/e) &=\\
(1+M(e/b))(1+M(b/e)) &=\\
(1+M(e/c)M(e/d))(1+M(b/c)M(b/d))  &=\\
M(b/c)M(b/d) + M(e/c)M(e/d) + 1 + M(b/c)M(e/d) \cdot M(b/d)M(e/c) &\ge \\
M(b/c)M(b/d) + M(e/c)M(e/d) + M(b/c)M(e/d) + M(b/d)M(e/c) &=\\
(M(b/c)+M(e/c))(M(b/d)+M(e/d)) &\ge\\
M((b+e)/c)M((b+e)/d) &=\\
M((b+e)/b)M((b+e)/e). &\phantom{=}
\end{align*}
The first equality holds because $M((b+e)/b)=M(b/b)+M(e/b)=1+M(e/b)$. In the second and final equality we have applied \eqref{MM=MM} with $x=b$ and $x=e$ resp. $x=b+e$. The third and fourth equalities are elementary. 
The first inequality stems from \eqref{ab>} with $\alpha := M(b/c)M(e/d)$ and $\beta := M(b/d)M(e/c)$. Finally, the second inequality holds because the gauge function is subadditive. This completes the justification of the chain of inequalities, and since the first and last of its members are equal, the first inequality must be an equality. As we saw above, this entails that either $\alpha$ or $\beta$ equals $1$. In case $\alpha = M(b/c)M(e/d) = 1$, by our assumption $M(b/c), M(e/d) \ge 1$ we find that $M(b/c)=1$ and $M(e/d)=1$, hence $b\le c$ and $e\le d$. Similarly, in case $\beta = 1$ we obtain $b\le d$ and $e\le c$.\\
\ind The same argument with the roles of $b,e$ and $c,d$ interchanged yields that $c \le b$ and $d\le e$ holds or that $c \le e$ and $d \le b$ holds. 
By interchanging $c$ and $d$ if necessary, we may assume that $b\le c$ and $e \le d$. In the first case we obtain $b \le c \le b$ and $d \le e \le d$, hence $b=c$ and $d=e$, so $\{b,e\}=\{c,d\}$. In the second case we obtain $b \le c \le e \le d \le b$, hence $b=c=d=e$ and $\{b,e\}=\{c,d\}$. The proof is complete.
\end{proof}
%Change b -> c -> d -> b.

%Explain idea behind proof.

\begin{theorem}\label{PcPhi}
Let $\xi_0$ and $\xi_1$ be Busemann points of $(\P(C), e_H, [v])$ which lie in the same detour-part. Then $\xi_0$ and $\xi_1$ are akin if and only if $\Phi(\xi_0)$ and $\Phi(\xi_1)$ are akin. 
\end{theorem}

\begin{proof} Write $\xi_0 = \xi_{a_0, f_0}$ and $\xi_1 = \xi_{a_1, f_1}$. Define $\xi'_0  := \xi_{a'_0, f'_0}  := \Phi(\xi_0)$ and $\xi'_1 := \xi_{a'_1, f'_1} := \Phi(\xi_1)$. It is to be shown that
\begin{equation}\label{akiniff}
a_0 = a_1 \text{ or }f_0 = f_1 \iff a'_0 = a'_1 \text{ or }f'_0 = f'_1.
\end{equation}

Let $\Pc$ be the detour-part of $\xi_0$ and $\xi_1$, and let $\Pc' := \Phi[\Pc]$. Let $\xi'_2 := \xi_{a'_0, f'_1}$ and $\xi'_3 := \xi_{a'_1, f'_0}$, which are also Busemann points in $\Pc'$. For each $\xi' \in \Pc'$, by expanding the detour cost using \eqref{detourFormula} we see that
\begin{align*}
\mathfrak{d}(\xi', \xi'_0)\cdot\mathfrak{d}(\xi', \xi'_1) &= \mathfrak{d}(\xi', \xi'_2)\cdot\mathfrak{d}(\xi', \xi'_3),\\
\mathfrak{d}(\xi'_0, \xi')\cdot \mathfrak{d}(\xi'_1, \xi') &= \mathfrak{d}(\xi'_2, \xi')\cdot\mathfrak{d}(\xi'_3, \xi').
\end{align*}
% Add explain on $\ell_1$-metric on $\R^1$; and that for $i=2,3$ one has
and for $i=2,3$ we have
\begin{equation}
\mathfrak{e}(\xi'_0, \xi'_i)\cdot\mathfrak{e}(\xi'_i, \xi'_1) = \mathfrak{e}(\xi'_0, \xi'_1).
\end{equation}
Set $\xi_2 := \xi_{a_2,f_2} := \Phi^{-1}(\xi'_2)$ and $\xi_3 := \xi_{a_3,f_3} := \Phi^{-1}(\xi'_3).$ Since $\Phi\colon \Pc \to \Pc'$ is a detour cost preserving bijection, for all $\xi \in \Pc$ we obtain
\begin{align}\label{Hf}
\mathfrak{d}(\xi, \xi_0)\cdot \mathfrak{d}(\xi, \xi_1) = \mathfrak{d}(\xi, \xi_2)\cdot \mathfrak{d}(\xi, \xi_3),\\
\label{Hr}
\mathfrak{d}(\xi_0, \xi)\cdot\mathfrak{d}(\xi_1, \xi) = \mathfrak{d}(\xi_2, \xi)\cdot\mathfrak{d} (\xi_3, \xi),
\end{align}
and for $i=2,3$ also
\begin{equation}\label{exi12}
\mathfrak{e}(\xi_0, \xi_i)\cdot\mathfrak{e}(\xi_i, \xi_1) =  \mathfrak{e}(\xi_0, \xi_1).
\end{equation}
\ind To prove the forward implication in \eqref{akiniff}, suppose first that $a_0 = a_1$. It follows from \eqref{exi12} that $M(a_0/a_i)M(a_i/a_1)=M(a_0/a_1)=1$, hence $a_i=a_0$ and $f_i \in F(a_0)$.\\
\ind Let 
$$\Fc^* := \{f \in C_{lsc}: M(f/f_0)M(f_0/f) < \infty\}$$
and observe that
\begin{equation}
    \Fc := \{f \in F(a_0): \xi_{a_0,f} \in \Pc\} = \{f\in \Fc^*: M(v/f)=1\}.
\end{equation}
Let $S = f_0^{-1}([1, \infty))$, which is a non-empty subset of $K$. We consider the order unit space $(\ell^\infty(S), \ell^\infty(S)^\circ_+, \mathbf{1}_S)$ and the injective affine homogeneous map
\begin{align*}
\iota\colon \Fc^* \to \ell^\infty(S)^\circ_+, \quad f \mapsto \frac{f|_S}{f_0|_S}.
\end{align*}

We shall show that the points  $b := \iota(f_0)$, $c := \iota(f_2)$, $d := \iota(f_3)$ and $e := \iota(f_1)$ satisfy the two conditions of \Cref{Mabcd}.
Since all $f,f'\in \Fc$ define Busemann points $\xi := \xi_{a_0, f}$ and $\xi' := \xi_{a_0,f'}$, we have that
$$\mathfrak{d}(\xi, \xi') = M(f/f') = M(f|_S/f'|_S) = M(\iota(f)/\iota(f')).$$
Therefore, \eqref{Hf} implies that for all $x = \iota(f)$ with $f\in \Fc$ we have $$M(x/b)M(x/e)=M(x/c)M(x/d).$$
This equation also holds if $x$ is a positive multiple of $\iota(f)$ for some $f\in \Fc$, hence for all $x\in \iota[\Fc^*]$. Since $\Fc^*$ is closed under addition and $\iota$ is additive, it follows that $\iota[\Fc^*]$ contains with $b,c,d,e$ also $b+e$ and $c+d$. We conclude that condition (2) of \Cref{Mabcd} is satisfied. Since $M(v/f_i)=1$ for all $i\in \{0,1,2,3\}$, it follows that $M(\iota(f_i)/\iota(f_j))=M(f_i/f_j) \ge 1$ for all $0\le i,j\le 3$, demonstrating condition (1). We now invoke \Cref{Mabcd} to obtain that $\{b,e\}=\{c,d\}$. Since $\iota$ is injective, this gives $\{\xi_0,\xi_1\}=\{\xi_2,\xi_3\}$. Applying $\Phi$ gives that $$\{\xi_{a'_0,f'_0}, \xi_{a'_1, f'_1}\} = \{\xi'_0, \xi'_1\} = \{\xi'_2, \xi'_3\} = \{\xi_{a'_0, f'_1}, \xi_{a'_1, f'_0}\},$$
from where $f'_0 = f'_1$ or $a'_0 = a'_1$.\\
\ind One reaches the same conclusion using similar arguments in case $f_0 = f_1$, so we only sketch the proof. Letting $i=2,3$ in \eqref{exi12}  gives that $M(f_0/f_i)M(f_i/f_1)=M(f_0/f_1)=1$, from where $f_i = f_0$. 
Let
\begin{equation}\label{GcDef}
\Rc^* := \{a \in C_{usc}: M(a/a_0)M(a_0/a) < \infty\}
\end{equation}
and observe that
\begin{equation}
    \Rc := \{a \in R(f_0): \xi_{a,f_0} \in \Pc\} = \{a\in \Rc^*: M(a/v)=1\}.
\end{equation}
Let $S = a_0^{-1}((0,1])$, a non-empty subset of $K$. Consider the order unit space $(\ell^\infty(S), \ell^\infty(S)^\circ_+, \mathbf{1}_S)$ and the injective affine homogeneous map
\begin{equation}
\iota\colon \Rc^* \to 
\ell^\infty(S)^\circ_+, \quad \iota(a) = \frac{a|_S}{a_0|_S}.
\end{equation}
For all $a,a' \in \Rc$, which define Busemann points $\xi := \xi_{a, f_0}$ and $\xi' := \xi_{a', f_0}$, we have
$$\mathfrak{d}(\xi', \xi) = M(a/a') = M(a|_S/a'|_S) = M(\iota(a)/\iota(a')).$$
Condition (2) of \Cref{Mabcd} follows as before from this equation and equation \eqref{Hr}. Condition (1) holds since $M(a_i/v)=1$ for $i\in \{0,1,2,3\}$, hence $M(\iota(a_i)/\iota(a_j))=M(a_i/a_j)\ge 1$ for all $0\le i,j\le 3$. The proof that $\Phi(\xi_0)$ and $\Phi(\xi_1)$ are akin is concluded in the same fashion as the previous case.\\
\ind The reverse implication in \eqref{akiniff} follows by applying the above to $\Phi^{-1}$.
\end{proof}

We proceed to prove that $\Phi$ preserves akinness also of Busemann points which lie in different detour-parts. Given a set $\Xi$ of Busemann points, we shall denote by $\cl \Xi$ the closure of $\Xi$ in the set of Busemann points with respect to the topology of pointwise convergence on $\P(C)$.

\begin{proposition}\label{Pcl}
Let $\xi_{a_0, f_0}$ be a Busemann point of $(\P(C), e_H, [v])$. Let $\Pc := \{\xi_{a,f}: a\in \Rc, f \in \Fc\}$ be the detour-part of $\xi_{a_0, f_0}$, where we have put $\Rc := \{a \in R(C): M(a/a_0)M(a_0/a) < \infty\}$ and $\Fc := \{f \in F(C): M(f/f_0)M(f_0/f) < \infty\}$.
\begin{enumerate}[label={\upshape(\arabic*)}]
\item We have
$$\{\xi_{a, f_0}: a \in R(f_0), M(a/a_0) < \infty\} \subset \cl \{\xi_{a, f_0}: a \in \Rc\} \subset \{\xi_{a,f_0}: a \in R(f_0)\}.$$
\item We have
$$\{\xi_{a_0, f}: f \in F(a_0), M(f_0/f) < \infty\} \subset \cl \{\xi_{a_0,f}: f \in \Fc\}   \subset \{\xi_{a_0, f}: f \in F(a_0)\}.$$
%\item For an arbitrary $\xi_{a_0,f_0} \in \Pc$ the set $\cl \Pc$ includes $$\{\xi: H(\xi_{a_0,f_0}, \xi) < \infty\} = \{\xi_{a, f}: M(a/a_0) < \infty, M(f_0/f) < \infty\}.$$
\end{enumerate}
\end{proposition}
\begin{proof}
(1) Let $a_1$ be such that $M(a_1/a_0) < \infty$. Then $(1-t)a_0 + ta_1 \to a_1$ uniformly on $K$ as $t \uparrow 1$, hence $\sup_K ((1-t)a_0 + ta_1) \to \sup_K a_1 = 1$ as $t \uparrow 1$. For each $t\in [0,1]$, we set $$a_t := \frac{(1-t)a_0 + ta_1}{\sup_K ((1-t)a_0 + ta_1)}.$$
Since $a_t \to a_1$ uniformly on $K$ as $t \uparrow 1$, it follows that $M(a_t/x) \to M(a_1/x)$ for each $x\in C$, hence $\xi_{a_t,f_0}$ converges to $\xi_{a_1,f_0}$ pointwise on $\P(C)$. Since $a_1 \le \lambda a_0$ for some $\lambda \in [0,\infty)$, we have that $a_t \in \Rc$ for each $t\in [0,1)$. We conclude that $\xi_{a_1, f_0} \in \cl \{\xi_{a, f_0}: a \in \Rc\}$.\\
\ind Now let $(\xi_{a_\alpha,f_0})_\alpha$ be a net which converges pointwise to some Busemann point $\xi = \xi_{a,f}$. After passing to a subnet, we may assume that $M(a_\alpha/x)$ converges to $\zeta(x)$ for each $x \in C$. Let us set $\eta(x) := M(x/f_0)$, so that $\zeta(x)\eta(x)=\xi_{a,f}(x)$. For all $x,y\in C$ we have by the triangle inequality $M(a_\alpha/x)\le M(y/x)M(a_\alpha/y)$, hence $\zeta(x)\le M(y/x)\zeta(y)$, and clearly $\eta(x)\le M(x/y)\eta(y)$. Applying \Cref{BusemannFactorUniqueness} to the decomposition $\xi = \zeta \cdot \eta$ shows that $M(x/f_0) = \eta(x) = M(x/f)$. Since each $f' \in C_{lsc}$ is the pointwise supremum of $\{x\in C: x\le f'\}$, it follows that $f = f_0$, as desired.\\
(2) Let $f_1 \in F(a_0)$ be such that $M(f_0/f_1) < \infty$. Let $(y_\beta)_\beta$ be a non-decreasing net in $C$ converging pointwise to $f_1$. Now fix some $t \in (0, 1)$. Then $(1-t)f_0 + ty_\beta \uparrow (1-t)f_0 + tf_1$, hence $\inf_K ((1-t)f_0 + ty_\beta) \to \inf_K ((1-t)f_0 + tf_1)$. Therefore, we have the pointwise convergence $$y_{t,\beta} := \frac{(1-t)f_0 + ty_\beta}{\inf_K ((1-t)f_0 + ty_\beta)} \to \frac{(1-t)f_0 + tf_1}{\inf_K ((1-t)f_0 + tf_1)} =: f_t,$$
and in fact $(y_{t,\beta})_\beta$ is an almost non-decreasing net converging to $f_t$. Therefore $(\xi_{a_0, y_{t,\beta}})_\beta$ is a net in $\Pc$ converging to $\xi_{a_0, f_t}$.\\
\ind We finish by showing that $\lim_{t\uparrow 1} \xi_{a_0, f_t}(x) = \xi_{a_0,f_1}(x)$ for each $x\in C$. Since $M(f_0/f_1)<\infty$, we can find $\lambda > 0$ such that $f_0 \le \lambda f_1$. Then we have $tf_1 \le (1-t)f_0 + tf_1 \le ((1-t)\lambda + t)f_1$, hence
$t \le \inf_K ((1-t)f_0 + tf_1) \le (1-t)\lambda + t$. This gives that
$$\frac{t}{(1-t)\lambda + t}\cdot f_1 \le f_t \le \frac{(1-t)\lambda + t}{t}\cdot f_1.$$
For each $x\in C$, we therefore have $$\lim_{t\uparrow 1} \xi_{a_0,f_t}(x) = M(a_0/x)\lim_{t\uparrow 1} M(x/f_t) = M(a_0/x)M(x/f_1) = \xi_{a_0,f_1}(x),$$ as desired.\\
\ind The inclusion $\cl \{\xi_{a_0, f}: f \in \Fc\} \subset \{\xi_{a_0, f}: f \in F(a_0)\}$ follows via a similar argument as in (1) from \Cref{BusemannFactorUniqueness} and is therefore omitted.
\end{proof}

\begin{lemma}\label{pureIneq} Let $f, f'\colon K \to (-\infty, \infty]$ be lower semi-continuous affine functions. If $f(\psi) \le f'(\psi)$ for each pure state $\psi \in \partial_e K$, then $f \le f'$.\\
\ind In particular, if $f \in F(C)$ is not of the form $I^\infty_\psi$ for some $\psi \in \partial_e K$, then $\partial_e K \cap f^{-1}(\R)$ consists of more than one point.

\end{lemma}
\begin{proof}
See \cite[Lemma 3.8]{OCJB}.
\end{proof}

\begin{lemma}\label{ghjLem} Let $a\colon K \to [-\infty, \infty)$ be an upper semi-continuous affine function, and let $\{f_j\}_j$ be a finite collection of lower semi-continuous affine functions $f_j\colon K \to (-\infty, \infty]$ such that for all $j$ and $\psi \in K$ we have $a(\psi) < f_j(\psi)$. Then there exists a continuous affine function $x\colon K \to \R$ such that for each $\psi \in K$ one has
$$a(\psi) < x(\psi) < \min_j f_j(\psi).$$
\end{lemma}
\begin{proof}
This lemma can be proved in a similar way to \cite[Lemma 8.6]{WalshID} and, in fact, follows from the cited lemma via multiplication by $-1$ of the functions involved.
\end{proof}

% \begin{remark}
% The analogue of the theorem with multiple lower bounds $a$ and one single upper bound $f$ is FALSE.
% \end{remark}

\begin{lemma}\label{cmGen} The following assertions hold.
\begin{enumerate}[label={\upshape(\arabic*)}]
    \item Let $f\in F(C)$. For each finite non-empty set $\{a_j: j\} \subset R(f)$ there exists $a\in R(f)$ with $M(a_j/a) < \infty$ for each $j$.
    \item  Let $a\in R(C)$. For each finite non-empty set $\{f_j: j\} \subset F(a)$ there exists $f \in F(a)$ with $M(f/f_j) < \infty$ for each $j$.
\end{enumerate}
\end{lemma}
\begin{proof}
(1) Indeed, we may take
$$a = \frac{\sum_j a_j}{\sup_K(\sum_j a_j)},$$
which satisfies $M(a_j/a) \le \sup_K \sum_j a_j \le \#\{a_j: j\} < \infty$.\\
(2) We construct inductively a non-decreasing sequence $(x_n)_{n=1}^{\infty}$ of continuous affine functions $x_n\colon K \to \R$ satisfying $na(\psi) < x_n(\psi) < \min \{f_j(\psi): j\}$ for each $\psi \in K$. Using \Cref{ghjLem} we obtain $x_1$ such that $a(\psi) < x_1(\psi) < \min\{f_j(\psi): j\}$ for each $\psi \in K$. Let $n\ge 1$ and suppose $x_n$ satisfying $na(\psi) < x_n(\psi) < \min\{f_j(\psi): j\}$ for each $\psi \in K$ has been constructed. Since $a^{-1}((0, 1]) \subset \bigcap_j f_j^{-1}(\infty)$, we have $(x_n + a)(\psi) < \min\{f_j(\psi): j\}$ for all $\psi \in K$,
so we can apply \Cref{ghjLem} to obtain $x_{n+1}$ such that $(x_n + a)(\psi) < x_{n+1}(\psi) < \min\{f_j(\psi): j\}$ for each $\psi \in K$. As we have $x_{n+1}(\psi) > (x_n + a)(\psi) > (n+1)a(\psi)$ and $x_{n+1}(\psi) > (x_n + a)(\psi) \ge x_n(\psi)$ for each $\psi \in K$, the induction step is complete.\\
\ind The non-decreasing sequence of continuous affine functions $(x_n)_{n=1}^{\infty}$ has a pointwise supremum that is an affine lower semi-continuous function $x_0 \colon K \to (0, \infty]$. Since $x_n \le f_j$ for each $n$ and $j$, we have $x_0 \le f_j$ for each $j$.  Note that $1 = \inf_K f_j \ge \inf_K x_0 \ge \inf_K x_1 > 0$. We now define
$$f = x_0/(\inf_K x_0) \in F(C)$$
and observe that $M(f/f_j) \le (\inf_K x_0)^{-1} < \infty$ for each $j$. 
We have $x_0(\psi)=\infty$ whenever $a(\psi)>0$, since for each $n$ we have $x_0 \ge x_n \ge na$. It follows that $M(a/f) = 0$, hence $f \in F(a)$, as desired.
\end{proof}

We can now prove that $\Phi$ preserves pairs of akin Busemann points.

\begin{proposition}\label{akinProp}
Let $\xi_0$ and $\xi_1$ be Busemann points of $(\P(C), e_H, [v])$. Then $\xi_0$ and $\xi_1$ are akin if and only if $\Phi(\xi_0)$ and $\Phi(\xi_1)$ are akin. 
\end{proposition}
\begin{proof}
Assume that $\xi_0$ and $\xi_1$ are akin. Using \Cref{cmGen} we can find a point $\xi$ that is akin to $\xi_i$ and satisfies $\mathfrak{d}(\xi, \xi_i) < \infty$ for $i=0,1$. Let $\Xi$ be the set of Busemann points in the same detour-part as $\xi$ that are akin to both $\xi_0$ and $\xi_1$. Using \Cref{Pcl} we find that $\xi_0$ and $\xi_1$ are contained in $\cl \Xi$. Since $\Phi$ is a homeomorphism, $\Phi(\xi_0)$ and $\Phi(\xi_1)$ are contained in $\cl \Phi[\Xi]$. By \Cref{PcPhi} we have that $\Phi[\Xi]$ is an akin subset of the detour-part of $\Phi(\xi)$, hence also $\cl \Phi[\Xi]$ is akin by \Cref{Pcl}. We conclude that $\Phi(\xi_0)$ and $\Phi(\xi_1)$ are akin.\\
\ind The converse follows by considering the isometry $\Phi^{-1}$.
\end{proof}

\begin{theorem}\label{flipOrNot}
Let $\xi_0 := \xi_{a_0,f_0}$ be a Busemann point of $(\P(C), e_H, [v])$ and let its image under $\Phi$ be $\xi'_0 := \xi_{a'_0, f'_0} := \Phi(\xi_{a_0,f_0})$. Then at least one of the following assertions holds.
\begin{enumerate}[label={\normalfont (\roman*)}]
    \item the extension $\Phi\colon B(C) \to B(D)$ satisfies $\Phi[\{\xi_{a,f_0}: a \in R(f_0)\}] = \{\xi_{a', f_0'}: a' \in R(f_0')\}$ and $\Phi[\{\xi_{a_0,f}: f \in F(a_0)\}] = \{\xi_{a'_0, f'}: f' \in F(a_0')\}$;
    \item the extension $\Phi\colon B(C) \to B(D)$ satisfies $\Phi[\{\xi_{a,f_0}: a \in R(f_0)\}] = \{\xi_{a'_0, f'}: f' \in F(a_0')\}$ and $\Phi[\{\xi_{a_0,f}: f \in F(a_0)\}]  = \{\xi_{a', f_0'}: a' \in R(f_0')\}$.
    
\end{enumerate}
\end{theorem}
\begin{proof}
It is to be shown that 
\begin{align}\label{RFPhi}
\{\Phi[\{\xi_{a,f_0}: a\! \in\! R(f_0)\}], \Phi[\{\xi_{a_0,f}: f\! \in\! F(a_0)\}]\} = \{\{\xi_{a'_0, f'}: f'\! \in\! F(a_0')\}, \{\xi_{a', f_0'}: a'\! \in\! R(f_0')\}\}.
\end{align}

A set $\Xi$ of Busemann points of $(\P(C), e_H, [v])$ is called \emph{maximal akin} if it is maximal among the set of akin subsets of the Busemann boundary $B(C)$. Equivalently, the set $\Xi$ is maximal akin precisely when $\Xi = \{\xi \in B(C): \xi \text{ is akin to }\xi'\text{ for each }\xi' \in \Xi\}$. A moment's reflection shows that the non-singleton maximal akin subsets of $B(C)$ containing $\xi_{0}$ are precisely the non-singleton sets among
$\{\xi_{a,f_0}: a \in R(f_0)\}$ and $\{\xi_{a_0,f}: f \in F(a_0)\}$. If one of the last two sets is a singleton, it equals $\{\xi_{a_0, f_0}\}$. Similarly, the non-singleton maximal akin subsets of $B(D)$ containing $\xi'_{0}$ are precisely the non-singleton sets among
$\{\xi_{a',f'_0}: a' \in R(f'_0)\}$ and $\{\xi_{a'_0,f'}: f' \in F(a'_0)\}$, and each singleton set among the last two sets equals $\{\xi_{a'_0, f'_0}\}$.\\
\ind Since $\Phi$ preserves akinness and $\Phi(\xi_{a_0,f_0})=\xi_{a'_0,f'_0}$, the map $\Phi$ transforms the non-singleton maximal akin subsets of $B(C)$ containing $\xi_0$ onto the non-singleton maximal akin subsets of $B(D)$ containing $\xi'_0$. Moreover, we trivially have $\Phi[\{\xi_{a_0, f_0}\}]=\{\xi_{a'_0, f'_0}\}$. It follows that \eqref{RFPhi} holds.
% There are at most two maximal akin subsets containing $\xi$, since each such set has the shape $R(f)$ or $F(a)$. We distinguish the following three cases:
% \begin{enumerate}[label={(\alph*)}]
%     \item there does not exist a point other than $\xi$ which is akin to $\xi$;
%     \item there exists only one maximal akin subset containing $\xi$ and this set is not a singleton
%     \item there exist two distinct maximal akin subsets containing $\xi$
% \end{enumerate}
% Note that $\xi$ and $\xi'$ belong to the same case because $\Phi$ preserves akin subsets of Busemann points by \Cref{akinProp}.\\
% \ind In case (a) we have $R(f)=F(a)=\{\xi\}$. Since case (a) also holds for $\xi'$ we have $R(f')=F(a')=\{\xi'\}$. It is now clear that \eqref{RFPhi} holds in case (a).\\
% \ind In case (b) we have that $\{R(f), F(a)\} = \{\{\xi\}, \{\xi: \xi\text{ is akin to }\xi\}$. Since case (b) also holds for $\xi' = \xi_{a', f'}$ we have $\{R(f'), F(a')\} = \{\{\xi'\}, \{\xi': \xi'\text{ is akin to }\xi'\}$. This proves that \eqref{RFPhi} holds in case (b).\\
% \ind In case (c) the maximal akin subsets containing $\xi$ are $R(f)$ and $F(a)$, and these are sent under $\Phi$ to the maximal akin subsets containing $\xi'$. Since case (c) also holds for $\xi'$, there are precisely two maximal akin subsets containing $\xi'$, to wit $R(f')$ and $F(a'_0)$. We conclude that \eqref{RFPhi} also holds in case (c).\\
% \ind The proof of the theorem is complete.
\end{proof}

Let us say that $\xi_0$ is \emph{flipped} by $\Phi$ if (ii) holds but not (i). Note that (i) and (ii) hold simultaneously if and only if $\xi_0$ is not akin to a Busemann point other than itself; we do \emph{not} say that $\xi_0$ is flipped in this case.

\begin{proposition}\label{SwapPropagate}
Consider a sequence of Busemann points
$$\xi_0, \xi_1, \xi_2, \ldots, \xi_r$$
such that $\xi_i$ and $\xi_{i+1}$ are akin for all $i < r$. Then $\xi_0$ is flipped if and only if $\xi_r$ is flipped.
\end{proposition}
\begin{proof}
By induction it suffices to treat the case $r=1$, which is trivial if $\xi_0 = \xi_1$. So assume that $\xi_0 := \xi_{a_0, f_0}$ and $\xi_1 := \xi_{a_1, f_1}$ are distinct and akin. Assume that $a_0 = a_1$ but $f_0 \neq f_1$ (the case $f_0 = f_1$ and $a_0 \neq a_1$ is similar). 
% Write $\Phi(\xi_0)=\xi_{a'_0, f'_0}$ and $\Phi(\xi)=\xi_{a',f'}$
% Assume that $\xi_0$ is flipped. Then $\{\xi_{a_1, f}: f \in R(a_1)\}) = \{\xi_{a_0, f}: f \in R(a_0)\})=\{\xi_{a, f'_0}: a \in R(f'_0)\}$ is a non-singleton set, hence $\xi_1$ is flipped. Similarly, if $\xi_1$ is flipped, then $\xi_0$ is flipped.
Then $\Xi := \{\xi_{a_0, f}: f \in F(a_0)\} = \{\xi_{a_1, f}: f \in F(a_1)\}$ is a non-singleton maximal akin subset of $B(C)$, and $\xi_0$ is flipped if and only if there exists $f' \in F(D)$ such that $\Phi[\Xi] = \{\xi_{a',f'}: a' \in R(f')\}$ if and only if $\xi_1$ is flipped.
\end{proof}

% \begin{proposition}\label{SwapPropagate}
% Let $\xi_{a, k}$ and $\xi_{a', k'}$ be distinct Busemann points. Assume there exists $r>0$ and a sequence of Busemann points
% $$\xi_0 = \xi_{a,k}, \xi_1, \xi_2, \ldots, \xi_r = \xi_{a', k'}$$
% such that $\xi_i$ and $\xi_{i+1}$ are distinct and akin for all $0\le i < r$. Then either they both get flipped or they both do not get flipped, that is:
% Let $\xi_{d, f} = \Phi(\xi_{a,k})$ and $\xi_{d', k'} = \Phi(\xi_{a', k'})$.
% Then either ($\Phi[R(a)]=R(d)$, $\Phi[F(k)]=F(f)$, $\Phi[R(a')]=R(d')$ and $\Phi[F(k')]=F(f')$) or ($\Phi[R(a)]=F(f)$, $\Phi[F(k)]=R(d)$,  $\Phi[R(a')]=F(f')$ and $\Phi[R(k')]=R(d')$).
% \end{proposition}

% Remark: if $R(f_0)$ and $F(a_1)$ intersect, then $\Phi[R(f_0)]$ and $\Phi[F(a_1)]$ are again of opposite type.

By \Cref{SwapPropagate}, for fixed $a_0 \in R(C)$ the Busemann points in $\{\xi_{a_0, f}: f \in F(a_0)\}$ are either all flipped or none of them are flipped. We will say that $F(a_0)$ is \emph{flipped} if the first alternative holds, and that $F(a_0)$ is \emph{not flipped} if the second holds. If $F(a_0)$ is flipped, then by \Cref{flipOrNot} there exists $f'_0\in F(D)$ such that $$\Phi[\{\xi_{a_0,f}: f \in F(a_0)\}] = \{\xi_{a',f'_0}: a' \in R(f'_0)\}.$$
If $F(a_0)$ is not flipped, then there exists $a'_0 \in R(D)$ such that
$$\Phi[\{\xi_{a_0,f}: f \in F(a_0)\}] = \{\xi_{a'_0,f'}: f' \in F(a'_0)\}.$$
\ind Similarly, given $f_0 \in F(C)$, we will say that $R(f_0)$ is flipped if one (hence every) Busemann point in $\{\xi_{a,f_0}: a \in R(f_0)\}$ is flipped, in which case by \Cref{flipOrNot} there exists $a'_0 \in R(D)$ such that $$\Phi[\{\xi_{a,f_0}: a \in R(f_0)\}] = \{\xi_{a'_0,f'}: f' \in F(a'_0)\}.$$
If $R(f_0)$ is not flipped, then there exists $f'_0 \in F(D)$ such that
$$\Phi[\{\xi_{a,f_0}: a \in R(f_0)\}] = \{\xi_{a',f'_0}: a' \in R(f'_0)\}.$$

\begin{lemma}\label{deltaechar}
Consider the following property of a set $\Xi \subset B(C)$:
$$\text{\upshape(*) there do not exist akin }\xi_0 \in \Xi\text{ and }\xi_1 \in B(C) \setminus \Xi\text{ with }\mathfrak{d}(\xi_0, \xi_1) < \infty.$$
\begin{enumerate}[label={\upshape(\arabic*)}]
\item Let $f\in F(C)$ such that $\Xi := \{\xi_{a,f}: a \in R(f)\}$ is non-empty. Then $f = I^\infty_\psi$ for some $\psi \in \partial_e K$ if and only if $\Xi$ satisfies (*).
\item Let $a\in R(C)$ such that $\Xi := \{\xi_{a,f}: f \in F(a)\}$ is non-empty. Then $a$ is an extremal vector of $C_{usc}$ if and only if $\Xi$ satisfies (*).
\end{enumerate}
\end{lemma}
\begin{proof}
(1) Suppose $f$ is not of the form $I^{\infty}_\psi$. By \Cref{pureIneq} we can choose two distinct pure states $\psi, \phi \in \partial_e K \cap f^{-1}(\R)$. Let $a \in R(f)$ be arbitrary, let $\xi_0 := \xi_{a,f} \in \Xi$ and let $\xi_1 := \xi_{a,\psi} \in B(C) \setminus \Xi$. By \eqref{detourFormula} we have $\mathfrak{d}(\xi_0, \xi_1) = M(f/I^\infty_\psi) = f(\psi) < \infty.$\\
\ind Conversely, suppose that $f = I^{\infty}_\psi$ and there exist akin $\xi_0 = \xi_{a,f} \in \Xi$ and $\xi_1 \in B(C) \setminus \Xi$ with $\mathfrak{d}(\xi_0, \xi_1) < \infty$. Since $\xi_1$ is akin to $\xi_0$ but not in $\Xi$, we have $\xi_1 = \xi_{a,h}$ for some $h\in F(a)$. Using \eqref{detourFormula} we find that $M(I^{\infty}_\psi/h) = \mathfrak{d}(\xi_0,\xi_1) < \infty$, forcing $h^{-1}(\R) = \{\psi\}$. Since $\inf_K h = 1$ we have $h(\psi)=1$, hence $h = I^\infty_\psi = f$. But then $\xi_1 = \xi_0 \in \Xi$, contradiction.\\
(2) By definition, $a$ is an extremal vector of $C_{usc}$ if and only if $b\in C_{usc}$ and $M(b/a)<\infty$ imply $b=\lambda a$ for some $\lambda \ge 0$. If moreover $M(a/v)=M(b/v)=1$ and $[a]=[b]$, then $a=b$. Part (2) now follows by the same argument as in part (1).
\end{proof}

\begin{lemma}\label{psiflip}
Let $\psi \in \partial_e K$ such that $R(\psi)$ is not flipped. Then there exists $\psi' \in \partial_e L$ such that
\begin{equation}\label{apsiprime}
    \Phi[\{\xi_{a,\psi}: a \in R(\psi)\}] = \{\xi_{a', \psi'}: a' \in R(\psi')\}.
\end{equation}
Moreover, we have $\psi \in \partial_c K$ if and only if $\psi'\in \partial_c L$.
\end{lemma}
\begin{proof}
Since $R(\psi)$ is not flipped, there exists $f'\in F(D)$ such that $\Phi$ sends
$\Xi := \{\xi_{a,\psi}: a \in R(\psi)\}$ onto $\Xi':=\{\xi_{a', f'}: a' \in R(f')\}.$
Since $\Xi$ satisfies condition (*) of \Cref{deltaechar} and the isometry $\Phi$ preserves akinness and the detour cost, it follows that $\Xi' = \Phi[\Xi]$ also satisfies condition (*) of \Cref{deltaechar}, hence $f' = I^{\infty}_{\psi'}$ for some $\psi'\in \partial_e L$.\\
\ind Assume that $\psi \in \partial_c K$. By \Cref{dcKcrit} there exist $\xi \in \Xi$ and distinct points $p,q \in \P(C)$ with $e_H(p, q) = \xi(p)\xi(q)^{-1}$. Let $\xi' = \Phi(\xi) \in \Xi'$. Since $\Phi$ is an $e_H$-isometry and $\xi'(\Phi(p))=\xi(p)$, $\xi'(\Phi(q))=\xi(q)$ by \eqref{duh}, we find that $e_H(\Phi(p), \Phi(q)) =\xi'(\Phi(p)) \xi'(\Phi(q))^{-1}.$
Using \Cref{dcKcrit} we conclude that $\psi'\in \partial_c L$. The converse is proved by the same argument applied to $\Phi^{-1}$.
\end{proof}

\begin{lemma}\label{xiadProp}
Let $\psi \in \partial_e K$ such that $R(\psi)$ is flipped. Then there exists an extremal vector $d'\in D_{usc}$ such that
\begin{equation}
    \Phi[\{\xi_{a,\psi}: a \in R(\psi)\}] = \{\xi_{d',f'}: f' \in F(d')\}.
\end{equation}
Moreover, the bijection $R(\psi) \to F(d')$ induced by $\Phi$ is gauge-reversing. 
\end{lemma}
\begin{proof}
The proof of the first statement is similar to the first paragraph of the proof of \Cref{psiflip}. Towards the gauge-reversing property, let $a_0, a_1 \in R(\psi)$ and let $f'_0, f'_1\in F(d')$ be such that $\Phi(\xi_{a_i,\psi})=\xi_{d', f'_i}$ for $i\in \{0,1\}$. Since $\Phi$ preserves the detour cost, we have by \Cref{detourLem}
\[
    M(a_1/a_0)=\mathfrak{d}(\xi_{a_0,\psi}, \xi_{a_1,\psi}) = \mathfrak{d}(\xi_{d', f'_0}, \xi_{d', f'_1}) = M(f'_0/f'_1). \qedhere
\]
\end{proof}

\begin{remark}\label{couRem}
In the proofs of the forthcoming \Cref{swm} and \Cref{line}, it will be advantageous to vary the choices of the distinguished order units $v\in C$ and $w\in D$ with $\Phi([v])=[w]$, which have remained fixed in our arguments thus far. Suppose we had chosen other order units $\tilde{v}\in C$ and $\tilde{w}\in D$ with $\Phi([\tilde{v}])=[\tilde{w}]$. 
%
% \ind For all $p,q\in \P(C)$, we define $\tilde{x}_p\colon \P(C) \to \R_{>0}$ by
% \begin{equation}
%     \tilde{x}_p(q) = e_H(q, p)e_H(\tilde{v}, p)^{-1},
% \end{equation}
% so that $\tilde{B}(C)$ is the set of pointwise limits of the nets $(\tilde{x}_{p_\alpha})$ for 
% Then we have
% \begin{equation}
%     \tilde{\xi}_p(q) = \xi_p(\tilde{v})^{-1}\xi_p(q).
% \end{equation}
% Now for each $\xi \in B(C)$, set $\tilde{\xi} := \xi(\tilde{v})^{-1}\xi.$
Let 
\begin{equation}
\tilde{K} := \{\phi \in V^*_+: \phi(\tilde{v})=1\}    
\end{equation}
be the state space of the order unit space $(V, C, \tilde{v})$. We define the sets $\tilde{C}_{usc}$, $\tilde{C}_{lsc}$,  $\tilde{B}(C)$, $\tilde{R}(C)$ and $\tilde{F}(C)$ as in \eqref{Cusc}, \eqref{Clsc},  \eqref{BC}, \eqref{RC} resp.\ \eqref{FC} but with $\tilde{K}$ instead of $K$ and $\tilde{v}$ instead of $v$. Moreover, for $\tilde{a} \in \tilde{R}(C)$, $\tilde{f}\in \tilde{F}(C)$ and $\psi \in \partial_e \tilde{K}$ we define $
\tilde{F}(\tilde{a})$, $\tilde{R}(\tilde{f})$ and $\tilde{R}(\psi)$ by \eqref{F(a)}, \eqref{Rf} and \eqref{R(psi)}. We will now compare the sets of Busemann points $B(C)$ and $\tilde{B}(C)$ of the pointed metric spaces $(\P(C), e_H, [v])$ and $(\P(C), e_H, [\tilde{v}])$ with each other. \\
\ind Further, note that $K$ and $\tilde{K}$ are both bases of the dual cone $V^*_+$, i.e.\ the scalar multiplication map $\R_{>0} \times K \to V^*_+ \setminus \{0_{V^*}\},$ $(\lambda, \psi) \mapsto \lambda \psi$ is bijective. In particular, we have a homeomorphism
\begin{equation}
    K \to \tilde{K}, \quad \psi \mapsto \psi(\tilde{v})^{-1}\psi,
\end{equation}
mapping $\partial_e K$ onto $\partial_e \tilde{K}$ and $\partial_c K$ onto $\partial_c \tilde{K}$.\\
\ind A function $g\colon V^*_+ \to [0, \infty]$ is called $\R_{\ge 0}$\emph{-linear} if $g(\psi+\phi)=g(\psi)+g(\phi)$ and $g(\lambda \psi)=\lambda g(\psi)$ for all $\psi, \phi \in V^*_+$ and $\lambda \in \R_{\ge 0}$, where we adopt the convention that $0\cdot (+\infty)=0$, so $g(0_{V^*_+})=0$.
Then we have a bijection
\begin{equation}
    \{f\colon K \to [0, \infty]: f \text{ is affine}\} \cong \{g\colon V^*_+ \to [0, \infty]: g\text{ is $\R_{\ge 0}$-linear}\}.
\end{equation}
Endow $V^*_+$ with the weak*-topology. The restriction maps define bijections
\begin{multline}
\{g\colon V^*_+ \to [0, \infty): g \text{ is $\R_{\ge 0}$-linear and u.s.c.}\}\\ \stackrel{\sim}{\to} \{f\colon K \to [0, \infty) : f \text{ is affine and u.s.c.}\} =: C_{usc}
\end{multline}
and
\begin{equation}
\{g\colon V^*_+ \to [0, \infty]: g \text{ is $\R_{\ge 0}$-linear, l.s.c. and strictly positive on }V^*_+\setminus \{0\}\} \stackrel{\sim}{\to} C_{lsc};
\end{equation}
see \cite[Rem. 3.2]{OCJB}. We identify affine functions on $K$ resp. $\tilde{K}$ with their $\R_{\ge 0}$-linear extensions to $V^*_+$, yielding $\R_{\ge 0}$-linear isomorphisms $C_{usc} \cong \tilde{C}_{usc}$ and $C_{lsc} \cong \tilde{C}_{lsc}$. We obtain natural bijections
\begin{align}
R(C) \to \tilde{R}(C), \quad a &\mapsto M(a/\tilde{v})^{-1}a =: \tilde{a},\label{RRtildeC}\\
F(C) \to \tilde{F}(C), \quad f &\mapsto M(\tilde{v}/f)f =: \tilde{f},\label{FFtildeC}\\
B(C) \to \tilde{B}(C), \quad \xi &\mapsto \xi([\tilde{v}])^{-1}\xi =: \tilde{\xi} \label{BBtildeC}.
\end{align}
These bijections assemble in the commutative diagram
% https://tikzcd.yichuanshen.de/#N4Igdg9gJgpgziAXAbVABwnAlgFyxMJZABgBpiBdUkANwEMAbAVxiRAB13gAKO0gMwCUAAk5YwwgErcAwiM54AtvGEAxWYMTCAsrwD0QgLzFOAXxCnS6TLnyEUAJnJVajFmwBCGi1ZAZseARETgCMLvTMrIgc7HgMsMAept6W1gF2RGRh1BHu0Zw8CljxMMB0lqKxxQn8pvLs4pVxCZLJck1YynAdJcCqbZo63EW95XojNXXChsIm7OamLjBQAObwRKD8AE4QikgAzNQ4EEhOrpFsw1WjFROltYKcinRocMeVAB5YAPrAd2W3a6TBa+ba7JBkEDHJAhHJuKIgXgCerPV7vThfX58Wo+TY7PaIWFQk6IM65BEYrCVVFvCA9BKUkF48GISHQxCHc55RHYlEvWnCK7NUrlUj0+51EDUBh0ABGMAYAAUbIF7CAtlgVgALHAWCimIA
\begin{center}
\begin{tikzcd}
{\{(a,f) \in R(C) \times F(C): M(a/f)=0\}} \arrow[rr, "{(a,f) \mapsto \xi_{a,f}}"] \arrow[d, "{(a,f) \mapsto (\tilde{a}, \tilde{f})}"']                                &  & B(C) \arrow[d, "\xi \mapsto \tilde{\xi}"] \\
{\{(\tilde{a}, \tilde{f}) \in \tilde{R}(C) \times \tilde{F}(C): M(\tilde{a}/\tilde{f}) = 0\}} \arrow[rr, "{(\tilde{a}, \tilde{f})\mapsto \xi_{\tilde{a}, \tilde{f}}}"] &  & \tilde{B}(C)            
\end{tikzcd}
\end{center}
Indeed, for $x\in C$ we have that
\begin{align*}
\widetilde{\xi_{a,f}}([x]) &:= \xi_{a,f}([\tilde{v}])^{-1}\xi_{a,f}([x])\\
&=M(a/x)M(x/f)M(a/\tilde{v})^{-1}M(\tilde{v}/f)^{-1}\\
&= M(M(a/\tilde{v})^{-1}a/x)M(x/(M(\tilde{v}/f)f))\\
&=M(\tilde{a}/x)M(x/\tilde{f})=: \xi_{\tilde{a}, \tilde{f}}([x]).
\end{align*}
\ind Now we consider fixed $a\in R(C)$ and $f\in F(C)$, corresponding to $\tilde{a} := M(a/\tilde{v})^{-1}a \in \tilde{R}(C)$ and $\tilde{f}=M(\tilde{v}/f)f \in \tilde{F}(C)$. We have $M(a/f)=0$ if and only if $M(\tilde{a}/\tilde{f})=0$. 
It follows that the bijection  \eqref{RRtildeC} maps $R(f)$ onto $\tilde{R}(\tilde{f})$ and that the bijection \eqref{FFtildeC} maps $F(a)$ onto $\tilde{F}(\tilde{a})$. Now specialize to the case $f=I^\infty_\psi$ where $\psi \in \partial_e K$. Setting $\tilde{\psi} := \psi(\tilde{v})^{-1}\psi \in \partial_e \tilde{K}$, we have $\widetilde{f} = \widetilde{I^{\infty}_\psi}=I^{\infty}_{\tilde{\psi}}$. Therefore, we obtain a bijection between $R(f)=R(\psi)$ and $\tilde{R}(\tilde{f})=\tilde{R}(\tilde{\psi})$.\\
\ind We conclude that the bijection $\xi \mapsto \tilde{\xi}$ preserves akinness; we claim it also preserves the detour distance. Indeed, using expression \eqref{detdef} for the detour distance and formula \eqref{Mh1-1}, we obtain  
\begin{equation}
    \mathfrak{e}(\widetilde{\xi_{a,f}}, \widetilde{\xi_{b,g}}) = \mathfrak{e}(\xi_{\tilde{a}, \tilde{f}}, \xi_{\tilde{b}, \tilde{g}}) = \mathfrak{e}(\xi_{a,f}, \xi_{b,g}).
\end{equation}
% Finally, we observe that
% \begin{equation}
% \widetilde{\xi_p}(q) := \xi_p(q) \cdot \xi_p([\tilde{v}])^{-1} = e_H(q,p)e_H(v,p)^{-1}e_H(v,p)e_H(\tilde{v}, p)^{-1} = e_H(q,p)e_H(\tilde{v}, p)^{-1},
% \end{equation}
% in conformity with \eqref{xip}.
\end{remark}

\section{A flip occurs}\label{FlipSec}
The notation of \Cref{pureSec} remains in place. We will prove in \Cref{GRcase} that if our isometry $\Phi$ flips $R(\psi)$ for some $\psi \in \partial_c K$, then $\Phi$ is induced by a gauge-reversing bijection.\\
\ind The following lemma allows us to assume that $R(\psi) \cap V_+$, which is non-empty by the assumption $\psi \in \partial_c K$, contains at least two functions.

\begin{lemma}\label{preswm} Suppose there exists $\psi \in \partial_c K$ such that $R(\psi)$ is flipped by $\Phi$. Then either there exists $\rho \in \partial_cK$ such that $|R(\rho) \cap V_+|\ge 2$ and $R(\rho)$ is flipped by $\Phi$ or there exists $\rho \in \partial_c L$ such that $|R(\rho)\cap W_+|\ge 2$ and $R(\rho)$ is flipped by $\Phi^{-1}$.
\end{lemma}
\begin{proof}
Assume that $|R(\psi)\cap V_+|\le 1$, for otherwise we are done. Since $\psi \in \partial_c K$, there exists a unique $a\in V_+ \cap R(\psi)$. Then $a$ is an extremal vector of $V_+$, hence all straight-line segments $\ell_{a,x}$ with $x\in C$ are uniquely geodesic by \Cref{ugeo}. We consider two cases: (i) $a^{-1}(0)$ consists of at least two points and (ii) $a^{-1}(0)=\{\psi\}$.\\
\ind (i) Since $a^{-1}(0)$ is a weak*-closed face of $K$ containing at least two points, the Krein--Milman theorem yields distinct pure states $\psi_1, \psi_2 \in \partial_e K$ with $\psi_i(a) = 0$. Choose $x_1, x_2\in C$ such that $\psi_1(x_1)/\psi_2(x_1) \neq \psi_1(x_2)/\psi_2(x_2)$. For $i \in \{1,2\}$, \Cref{straight} asserts that the Busemann limit of $\gamma_i := \ell_{a, x_i}$ is $\xi_{a, k_i}$ for some $k_i \in F(a)$, which satisfies
$$k_i(\psi_1)/k_i(\psi_2)=\psi_1(x_i)/\psi_2(x_i).$$ 
Our choice of $x_1$ and $x_2$ guarantees that $k_1 \neq k_2$.\\ \ind Since $\xi_{a, \psi}$ is flipped, $F(a)$ is flipped, so for some $f\in F(D)$ we have $$\Phi[\{\xi_{a,k}: k \in F(a)\}]=\{\xi_{d,f}: d \in R(f)\}.$$ Since $\gamma_i$ is uniquely geodesic, also $\Phi \circ \gamma_i$ is uniquely geodesic. Therefore, $\Phi \circ \gamma_i$ is a straight-line segment which converges to $\Phi(\xi_{a,k_i})=:\xi_{d_i, f}$. It follows from \Cref{straight} that $d_i\in \partial W_+$, and $d_1 \neq d_2$ since $k_1 \neq k_2$. Choose $\rho \in \partial_e L \cap f^{-1}(1)$ arbitrarily. Then $d_1, d_2 \in R(\rho)$ are continuous, hence $\rho \in \partial_c L$. Note that $R(f)$ is flipped by $\Phi^{-1}$, so the same holds for $\xi_{d_i, f}$. Since $\xi_{d_1, f}$ and $\xi_{d_1, \rho}$ are akin, $\xi_{d_1, \rho}$ is also flipped by $\Phi^{-1}$. We conclude that $R(\rho)$ is flipped by $\Phi^{-1}$ and contains two distinct continuous functions, namely $d_1$ and $d_2$.\\
\ind (ii) Assume that $a^{-1}(0)=\{\psi\}$, so that $F(a) = \{I^\infty_{\psi}\}$. Since $\xi_{a, \psi}$ is flipped, it must be akin to some other Busemann point. Since $F(a)$ is a singleton set, $R(\psi)$ cannot be a singleton set.
Now the limit of the straight-line geodesic $\ell_{a,v}$ is $\xi_{a, k}$ for some $k \in F(a)$ by \Cref{straight}, necessarily given by $k = I^{\infty}_\psi$. Moreover, $\Phi \circ \ell_{a,v}$ is uniquely geodesic, hence a straight-line segment, which converges to $\Phi(\xi_{a,\psi})=\xi_{d,f}$, say, and $d$ is continuous again by \Cref{straight}. It follows from \Cref{xiadProp} that $d$ is an extremal vector of $D_{usc}$, hence of $W_+$. Since $R(\psi)$ is not a singleton set, $F(d)$ is not a singleton set. Therefore, \Cref{pureIneq} gives that $d^{-1}(0)$ contains at least two points. Since $F(d)$ is flipped by $\Phi^{-1}$, we are now reduced to case (i).
% Let $y_1, y_2 \in D$ such that $\rho_1(y_1)/\rho_2(y_1) \neq \rho_1(y_2)/\rho_2(y_2)$. For $i \in \{1,2\}$, we set $\delta_i := \ell_{d,y_i}$ and let $\xi_{d,l_i}$  be its limit Busemann point. Then $\delta_1$ and $\delta_2$ are uniquely geodesic since $d$ is extremal in $W_+$, hence $\Phi^{-1} \circ \delta_1$ and $\Phi^{-1} \circ \delta_2$ are two unique geodesics in $\P(C)$ which converge to $\xi_{a_1, \psi}$ resp.\ $\xi_{a_2, \psi}$, say. Then $a_1$ and $a_2$ are continuous by \Cref{straight}, and $l_1 \neq l_2$ yields $a_1 \neq a_2$. Therefore, $a_1, a_2\in R(\psi) \cap V_+$ are the required continuous functions.
\end{proof}

The following theorem implies connectedness of the graph whose nodes are all Busemann points $\xi_{a, \phi}$ with $\phi \in \partial_c K$, where nodes are incident if and only if they are akin.

\begin{theorem}\label{swm} Let $\psi \in \partial_c K$ be such that $|R(\psi)\cap V_+| \ge 2$ and $R(\psi)$ is flipped by $\Phi$. Then for each $\phi \in \partial_c K$ at least one of the following statements holds:
\begin{enumerate}[label={\upshape(\roman*)}]
\item there exists non-zero $c\in C_{usc}$ with $c(\psi)=c(\phi)=0$;
\item there exist $\chi \in \partial_c K$ and non-zero $a,b\in \partial V_+$ such that $a(\psi)=a(\chi)=0$ and $b(\chi)=b(\phi)=0$.
\end{enumerate}
\end{theorem}
\begin{proof}
Choose $a_0, a_1 \in R(\psi) \cap V_+$ and $b\in R(\phi) \cap V_+$ with $a_0 \neq a_1$. After replacing $a_0$ by a suitable multiple of $M(a_1/a_0)a_0 - a_1$, we can additionally accomplish that 
\begin{equation}\label{Ma1a0inf}
M(a_1/a_0)=\infty.
\end{equation}
For each $t \in [0,1]$, let $a_t \in R(\psi) \cap V_+$ be the multiple of $(1-t)a_0 + ta_1$ with $M(a_t/v)=1$. We consider three cases which are clearly exhaustive.
\begin{enumerate}[label={
\upshape \arabic*.}]
    \item There exists $t\in [0,1]$ such that $a_t+b\in \partial V_+$;
    \item For each $t\in [0,1]$, the straight-line segment $\ell_{a_t, b}$ is uniquely geodesic;
    \item There exists $t\in [0,1]$ such that the straight-line segment $\ell_{a_t, b}$ is not uniquely geodesic.
\end{enumerate}
\textbf{Case 1.} Suppose $t\in [0,1]$ is such that $a_t+b \in \partial V_+$. Let $a :=a_t$. We can choose $\chi \in \partial_c K$ with $(a+b)(\chi)=0$. Since $0\le a,b\le a+b$, we have $a(\chi)=b(\chi)=0$ and $a(\psi)=b(\phi)=0$, so statement (ii) holds.\\
\ind Having treated Case 1, we assume henceforth that $a_t+b \in C$ for all $t\in [0,1]$.\\
\textbf{Case 2.} We again prove (ii). Define the $1$-parameter family of straight-line geodesics
\begin{align}
\Gamma \colon [0,1] \times (0,\infty) &\to \P(C),\\
\Gamma(t,u)&=\ell_{a_t,b}(u) = [a_t + u^{-1}b]. \notag
\end{align}
Define $\Delta\colon [0,1] \times (0,\infty) \to \P(D)$ by $\Delta = \Phi \circ \Gamma$. By assumption, $\Delta$ is also a $1$-parameter family of straight-line geodesics.
Let the limiting Busemann points for fixed $t\in [0,1]$ be
\begin{align*}
    \xi_{a_t, k_t} &:= \lim_{u \to \infty} \Gamma(t, u), & \xi_{b, l_t} &:= \lim_{u \rightarrow 0^+} \Gamma(t, u),\\
    \xi_{d_t, f_t} &:= \lim_{u \rightarrow \infty} \Delta(t, u), &
    \xi_{e_t, g_t} &:= \lim_{u\rightarrow 0^+} \Delta(t, u).
\end{align*}
\ind Let $s,t\in (0,1)$. Then $M(a_t/a_s) < \infty$ and $M(a_s/a_t) < \infty$, hence $a_s^{-1}(0)=a_t^{-1}(0)$. By \Cref{straight}, we have $[k_t] = [b\cdot I^{\infty}_{a_t^{-1}(0)}] = [b\cdot I^{\infty}_{a_s^{-1}(0)}] = [k_s]$, from where $k_t=k_s$.
Let $k \in F(C)$ be such that $k=k_t$ for all $t\in (0,1)$. Note that $\xi_{a_t, k_t}$ is flipped because it is akin to the flipped Busemann point $\xi_{a_t, \psi}$. It follows that $R(k)$ is flipped. Hence there exists $d\in R(D)$ such that for all $t\in (0,1)$ one has $\xi_{d_t, f_t} = \Phi(\xi_{a_t,k}) \in \{\xi_{d, f}: f \in F(d)\}$, that is, $d_t = d$.\\
\ind We claim that $[d] \neq [d_0]$. Suppose that $[d_0] = [d_t]$ for some $t\in (0,1)$. Then \Cref{straightdp} asserts that $\xi_{d_0, f_0}$ and $\xi_{d_t, f_t}$ have finite detour distance. But then also $\xi_{a_0, k_0}$ and $\xi_{a_t, k_t}$ have finite detour distance, hence $M(a_t/ a_0) < \infty$. Since $a_t$ is a multiple of $(1-t)a_0 + ta_1$, it follows that $M(a_1/a_0) < \infty$, contradicting \eqref{Ma1a0inf}.\\
\ind Now let $0 \le s,t\le 1$. We claim that  $e_s^{-1}(0)=e_t^{-1}(0)$. %Observe that $l_t \stackrel{hat}{=} a_tI^{\infty}_{b^{-1}(0)}$ and likewise for $l_s$. The restrictions of $a_t$ and $a_s$ to $b^{-1}(0)$ are strictly positive (for otherwise we were in case 1) and weak*-continuous, from where $M(l_s/l_t)<\infty$ and $M(l_t/l_s)<\infty$. 
Again \Cref{straightdp} yields that $\xi_{b,l_s}$ and $\xi_{b,l_t}$ have finite detour distance. Consequently, $\xi_{e_t, g_t}$ and $\xi_{e_s, g_s}$ also have finite detour distance. This implies that $M(e_t/e_s)<\infty$ and $M(e_s/e_t) < \infty$, from where $e_s^{-1}(0)=e_t^{-1}(0)$. Hence there exists a non-empty weak*-closed face $G$ of $L$ such that for all $t\in [0,1]$ we have
\begin{equation}
    G = e_t^{-1}(0).
\end{equation}
\ind Now let $t\in (0,1)$ and $u\in (0,\infty)$. Since $\Delta(t, u) = [d + u'e_t]$ for some $u'>0$, we have $G = e_t^{-1}(0) \subset \argmax_L (d/\Delta(t, u))$, that is $M(d/\Delta(t,u))\Delta(t, u)|_G = d|_G$. Since $\Delta$ is continuous on $[0,1] \times (0,\infty)$, this equation also holds for $t=0$, hence $G \subset \argmax(d/ \Delta(0, u))$.
 We now reparametrize and lift the unique geodesic $\Delta(0, \cdot)$ in $\P(D)$ to a straight-line segment in $D$ and define $\delta\colon (0,1)\to D$ by $\delta(u) = (1-u)d_0 + ue_0$. Note that we still have for each $u \in (0,1)$ that
 \begin{equation}
G \subset \argmax(d/ \delta(u)).
\end{equation}
\ind Choose $\sigma \in G$. Then $M(d/\delta(u))=\frac{\sigma(d)}{\sigma(\delta(u))} > 0$ and $\sigma(e_0) = 0$ hold, so $\sigma(d_0)>0$ as $d_0+e_0\in D$.
For each $u \in (0,1)$ define $d'_u \in \partial W_+$ by
\begin{equation}
    d'_u  := \frac{\sigma(d)}{\sigma(\delta(u))} \delta(u) - d.
\end{equation}
Since we have that $\lim_{u\rightarrow 0^+} \lVert \delta(u) - d_0\rVert_w = 0$ and 
$\lim_{u \rightarrow 0^+} \sigma(\delta(u))=\sigma(d_0)>0$, we obtain that $\lim_{u \rightarrow 0^+} \lVert d'_u - d'_0\rVert_w = 0$, where
\begin{equation}
    d'_0 := \frac{\sigma(d)}{\sigma(d_0)} d_0 - d.
\end{equation}
Note that $d'_0 \neq 0$ since we have proved above that $[d_0]\neq [d]$. Because $\partial W_+ = W_+ \setminus D$ is norm closed, we have $d'_0 \in \partial W_+$, hence $M(d/d_0)=\sigma(d)/\sigma(d_0)$. It follows that $d'_0$ does not depend on the choice of $\sigma \in G$. We also see that $\sigma(d'_0)=0$ and $M(d'_0/d_0) \le \frac{\sigma(d)}{\sigma(d_0)} < \infty$ for each $\sigma \in G$. Let $d'\in \partial W_+$ be the multiple of $d'_0$ such that $M(d'/w)=1$. We conclude that $d'\in R(D)$ satisfies $d'|_G=0$ and $M(d'/d_0)<\infty$.

%Since $\sigma(d'_0)=0$ for each $\sigma \in G$, we have $G \subset \argmax(d/d'_0)$. \\
\ind Since $M(d'_0/d_0) < \infty$ and $M(d_0/f_0)=0$, it follows that $M(d'/f_0)=0$. 
Moreover, because $g_0^{-1}(\R) \subset e_0^{-1}(0) = G$ and $d'|_G=0$ we have $M(d'/g_0)=0$. We obtain the following sequence in $B(D)$ in which successive terms are akin:
$$\xi_{d_0, f_0}, \xi_{d', f_0}, \xi_{d', g_0}, \xi_{e_0, g_0}.$$
Since $\xi_{a_0, \psi}$ and $\xi_{a_0, k_0}$ are akin and $R(\psi)$ is flipped by assumption, it follows by \Cref{SwapPropagate} that $\xi_{a_0, k_0}$ is flipped, hence $\xi_{d_0, f_0}$ is flipped. By the same lemma, applying $\Phi^{-1}$ transforms the displayed sequence in $B(D)$ to a sequence in $B(C)$ whose successive terms are again akin:
$$\xi_{a_0, k_0}, \xi_{a_0, k'}, \xi_{b, k'}, \xi_{b, l_0}.$$
To conclude, let $a := a_0$ and choose $\chi \in \partial_e K$ with $k'(\chi) \in \R$. Since $M(a_0/k')=M(b/k')=0$, we find that $a(\chi)=b(\chi)=0$ and hence $\chi \in \partial_c K$. We conclude that (ii) holds in Case 2.\\
\ind Before turning to Case 3, we will prove that condition (i) holds under the following assumption. 
\textbf{Assumption.} There exist two distinct $a,a'\in R(\psi) \cap V_+$ with $a(\phi)=a'(\phi)=1$.\\
\ind Replacing $a$ and $a'$ by two distinct proper convex combinations, say $a/3+2a'/3$ and $2a/3+a'/3$, we may assume in addition that $M(a/a')M(a'/a)<\infty$, that is, $\xi_{a,\psi}$ and $\xi_{a',\psi}$ belong to the same detour-part.
\\
\ind Since $R(\psi)$ is flipped, by \Cref{xiadProp} we have $\Phi(\xi_{a,\psi})=\xi_{d,f}$ and $\Phi(\xi_{a',\psi})=\xi_{d,f'}$ for some extremal $d\in D_{usc}$ and distinct $f, f'$. Since $a$ and $a'$ belong to the same detour-part, so do $f$ and $f'$. It follows from $M(f/f')M(f'/f)<\infty$ and $f\neq f'$ that $f$ and $f'$ cannot both take values in $\{1,\infty\}$. By interchanging $a$ and $a'$ if necessary, we can assume that there is $\rho \in L$ with $1 < f(\rho) < \infty$. Define $f_* \in D_{lsc}$ by $f_*(\chi) = (1+f(\chi))/2$ for $\chi \in L$. Then $f_*^{-1}(\R)=f^{-1}(\R)$, so $M(d/f_*)=M(d/f)=0$. Since $1\le f$ we have $f\ge f_*$. Since $\infty > f(\rho) > 1$, we have $f(\rho) > (1+f(\rho))/2 = f_*(\rho)$, hence $f_* \neq f$. Let $a_* \in R(\psi)$ such that $\Phi(\xi_{a_*,\psi})=\xi_{d, f_*}$, so $a_*(\psi)=0$. We have shown in \Cref{xiadProp} that the map $F(d) \to R(\psi)$ induced by $\Phi^{-1}$ is a gauge-reversing bijection; in particular it is order-reversing. Since $f > f_*$, it follows that 
\begin{equation*}
0 < a < a_* \le v, \quad a_* \in C_{usc}, \quad a \in \partial V_+.
\end{equation*}
By the Assumption we have $a(\phi)=1=v(\phi)$, hence $a\le a_* \le v$ gives $a_*(\phi)=1$. Since $a$ is continuous, we have that $a_* - a$ is upper semi-continuous, non-zero and positive. In view of $a_*(\psi)=a(\psi)=0$ and $a_*(\phi)=a(\phi)=1$, we have $(a_*-a)(\phi)=(a_*-a)(\psi)=0$. Let $c := a_* - a$. Then $c\in C_{usc}$ is non-zero with $c(\phi)=c(\psi)=0$, hence condition (i) holds.\\
\textbf{Case 3.} First, let us check using \Cref{couRem} that the validity of condition (i) is invariant under change of the distinguished order unit. Indeed, let $\tilde{v} \in C$ and $\tilde{w} \in D$ be such that $\Phi([\tilde{v}])=[\tilde{w}]$. Renormalize $\tilde{\psi} := \psi(\tilde{v})^{-1}\psi$ and $\tilde{\phi} := \phi(\tilde{v})^{-1}\phi$, so $\tilde{\psi}, \tilde{\phi} \in \partial_c \tilde{K}$ and $\tilde{R}(\tilde{\psi})$ is again flipped (cf.\ equation \eqref{rescale} in the forthcoming \Cref{couRem2}). The cones $C_{usc}$ and $\tilde{C}_{usc}$ may be identified with each other by extending their elements to $\R_{\ge 0}$-linear functions on $V^*_+$. Hence, if we can find non-zero $\tilde{c} \in \tilde{C}_{usc}$ with $\tilde{c}(\tilde{\psi})=\tilde{c}(\tilde{\phi})=0$, then the corresponding non-zero $c\in C_{usc}$ satisfies $c(\psi)=c(\psi(\tilde{v})\tilde{\psi})=\psi(\tilde{v})\tilde{c}(\tilde{\psi})=0$ and similarly $c(\phi)=0$. It thus remains to find $\tilde{v} \in C$ for which the above Assumption is satisfied, that is, there exist distinct $\tilde{a}, \tilde{a}' \in V_+$ with $M(\tilde{a}/\tilde{v})=M(\tilde{a}'/\tilde{v})=1$ and
\begin{equation}\label{SYM}
    \tilde{a}(\tilde{\psi})=\tilde{a}'(\tilde{\psi})=0, \quad \tilde{a}(\tilde{\phi})=\tilde{a}'(\tilde{\phi})=1.
\end{equation}
\ind Let $t\in [0,1]$ be such that the straight-line segment $\ell_{a_t,b}$ is not uniquely geodesic and set $a := a_t$. Since $\ell_{a_t,b}$ is not uniquely geodesic, there exist $s<u$ and $p \in \P(C)$ such that 
\begin{equation}\label{micond}
e_H(\ell_{a,b}(s), p)e_H(p, \ell_{a,b}(u))=e_H(\ell_{a,b}(s), \ell_{a,b}(u))
\end{equation}
but $p$ is not in the image of $\ell_{a,b}$. We choose $\tilde{v} := a + s^{-1}b$.
Let $x'\in [p]$ and $x\in [\ell_{a,b}(u)]$ such that $M(\tilde{v}/x)=M(\tilde{v}/x')=1$, so $x-\tilde{v}, x'-\tilde{v} \in V_+ \setminus \{0\}$.\\
\ind  Let $\tilde{a}$ and $\tilde{a}'$ be the multiples of $x-\tilde{v}$ resp.\ $x'-\tilde{v}$ with $M(\tilde{a}/\tilde{v})=M(\tilde{a}'/\tilde{v})=1$. Then $x=\frac{u}{s}(a+\frac{1}{u}b)=\frac{u}{s}a+\frac{1}{s}b$, so $x-\tilde{v}=(\frac{u}{s}-1)a\in \R_{>0}a$, hence $a$ and $\tilde{a}$ are multiples of each other. Let $\tilde{b}\colon \tilde{K} \to [0,1]$ be the multiple of $b$ with $M(\tilde{b}/\tilde{v})=1$. Since $\psi(a)=0$ and $\phi(b) = 0$, we have $\tilde{\psi}(\tilde{a})=0$ and $\tilde{\phi}(\tilde{b})=0$. Note that since $\tilde{v}\in \R_{>0}a+\R_{>0}b=\R_{>0}\tilde{a}+\R_{>0}\tilde{b} \subset C$ and $M(\tilde{a}/\tilde{v})=M(\tilde{b}/\tilde{v})=1$, we have $\tilde{v}=\tilde{a}+\tilde{b}$. We obtain $\tilde{\psi} \in \tilde{a}^{-1}(0)$ and $\tilde{\phi} \in \tilde{b}^{-1}(0) = \tilde{a}^{-1}(1)$.
Observe also that $\tilde{a}'\neq \tilde{a}$ since $x'\not\in \R_{>0}\tilde{a}+\R_{>0}\tilde{b}$, as $p=[x']$ is not in the image of $\ell_{a,b}$ by assumption.\\
\ind Since $x-\tilde{v}$ is a multiple of $\tilde{a}$, we have
$$\argmin(x/\tilde{v})=\argmin((x-\tilde{v})/\tilde{v})=\argmin(\tilde{a}/\tilde{v})=\tilde{a}^{-1}(0)$$ 
and
$$\argmax(x/\tilde{v})=\argmax((x-\tilde{v})/\tilde{v}) = \argmax(\tilde{a}/\tilde{v})=\tilde{a}^{-1}(1).$$
Analogously, since $x'-\tilde{v}$ is a multiple of $\tilde{a}'$, we deduce that $\argmin(x'/\tilde{v})=(\tilde{a}')^{-1}(0)$ and $\argmax(x'/\tilde{v})=(\tilde{a}')^{-1}(1)$.  Now according to \eqref{micond} we have $e_H([\tilde{v}], [x'])e_H([x'], [x])=e_H([\tilde{v}], [x])$. Therefore, equation \eqref{xyzzyx} of \Cref{mi} yields that
\begin{equation}
    \tilde{\psi} \in \tilde{a}^{-1}(0) = \argmin(x/\tilde{v}) \subset \argmin(x'/\tilde{v}) = (\tilde{a}')^{-1}(0),
\end{equation}
and similarly equation \eqref{zyxxyz} gives
\begin{equation}
    \tilde{\phi} \in \tilde{a}^{-1}(1) = \argmax(x/\tilde{v}) \subset \argmax(x'/\tilde{v}) = (\tilde{a}')^{-1}(1).
\end{equation}
We conclude that \eqref{SYM} holds, as remained to be shown.
%We now make a change of order units: select $v' = x_s$ as order unit for $(V, V_+)$ and pick $w' \in \Phi([v])$ to serve as order unit for $(W, W_+)$. We may replace $\psi$ by $\psi' := \psi/\psi(v')$ and $\phi$ by $\phi' := \phi'/\phi(v')$, so that $\psi', \phi' \in K'$. Because $R(\psi')$ is also flipped by $\Phi$ and the conclusion of the lemma is invariant under scaling, we can safely drop the primes.  %XXX: justify
%\ind Since $v \in \spn_+ \{a,b\}$ and $\phi \in b^{-1}(0)$, we have that $\phi \in \argmax(a/v)$. We claim that there exists another continuous $a'\in R(\psi)$ with $\phi \in \argmax(a'/v)$ and $a\neq a'$.\\
% Indeed, since $d_H(v,x')+d_H(x',x_t)=d_H(x,x_t)$ by \Cref{mi} we have $\phi \in \argmax(x_t/v) = \argmax(x_t/x') \cap \argmax(x'/v)$ and $\psi \in \argmax(v/x_t) = \argmax(x'/x_t) \cap \argmax(v/x')$. Let $a'$ be the multiple of $M(v/x')x' - v$ with $M(a'/v)=1$. 
\end{proof}

\begin{lemma}\label{globalswap}
Assume there exists $\psi \in \partial_c K$ such that $R(\psi)$ is flipped by $\Phi$ and contains two distinct continuous functions. Then for each $\phi \in \partial_c K$ there exists an extremal vector $d_\phi \in D_{usc}$ with $M(d_\phi/w)=1$ such that $\Phi[\{\xi_{a,\phi}: a \in R(\phi)\}]=\{\xi_{d_{\phi}, f'}: f'\in F(d_\phi)\}$.
\end{lemma}
\begin{proof}
Let $\phi \in \partial_c K$; we will prove that $R(\phi)$ is also flipped. By assumption, one of statements (i) and (ii) of \Cref{swm} holds.\\
\ind First assume (i) holds, so that there exists $c \in R(\psi) \cap R(\phi)$. Since $R(\psi)$ is flipped, $\xi_{c, \psi}$ is flipped. By \Cref{SwapPropagate} the akin Busemann point $\xi_{c,\phi}$ is also flipped, whence $R(\phi)$ is flipped.\\
\ind Now assume (ii) holds. Let $\chi \in \partial_cK$ and $a,b\in \partial V_+$ be non-zero with $a(\psi)=a(\chi)=0$ and $b(\phi)=b(\chi)=0$. We then apply \Cref{SwapPropagate} to the sequence of Busemann points
\begin{equation}
\xi_{a, \psi}, \xi_{a, \chi}, \xi_{b, \chi}, \xi_{b, \phi},    
\end{equation} 
whose successive terms are akin, to infer from $\xi_{a,\psi}$ being flipped by $\Phi$ that $\xi_{b, \phi}$ is flipped by $\Phi$. It follows that $R(\phi)$ is flipped by $\Phi$.\\
\ind Since $R(\phi)$ is flipped, \Cref{xiadProp} yields the extremal vector $d_\phi \in D_{usc}$ with the desired properties.
\end{proof}

The argument in the proof below originates from \cite[Lemma 7.4]{Walsh_2017}.

\begin{theorem}\label{GRcase}
Assume there exists $\psi \in \partial_c K$ such that $R(\psi)$ is flipped by $\Phi$. Then there exists a gauge-reversing bijection $S\colon C \to D$ such that $\Phi([x])=[S(x)]$ for all $x\in C$.
\end{theorem}
\begin{proof}
\Cref{preswm} allows us, after possibly 
replacing $\Phi$ by $\Phi^{-1}$ and then $S$ by $S^{-1}$, which is again gauge-reversing, to assume that $|R(\psi)\cap V_+|\ge 2$. By \Cref{globalswap}, for each $\phi \in \partial_cK$ there exists an extremal vector $d_\phi \in D_{usc}$ such that $\Phi$ yields a bijection between $R(\phi)$ and $F(d_\phi)$. We define $S \colon C \to D$ such that $M(d_\psi/S(x))=\psi(x)$ and $\Phi([x])=[S(x)]$ for all $x\in C$. Then $S$ is an anti-homogeneous bijection, which will be proven to be gauge-reversing.\\ 
\ind We claim that for all $\phi \in \partial_c K$ and $x\in C$ we have
\begin{equation}\label{cali}
M(d_\phi/S(x))=\phi(x).
\end{equation}
We apply \Cref{swm} and first treat the case where statement (i) holds, i.e.\ there exists $c \in C_{usc}$ such that $\phi(c)=\psi(c)=0$. Let $f_c \in F(d_\psi) \cap F(d_\phi)$ such that $\Phi(\xi_{c,\psi})=\xi_{d_\psi, f_c}$ and $\Phi(\xi_{c,\phi})=\xi_{d_\phi, f_c}$.
We have
$$M(c/x)\psi(x) = \xi_{c, \psi}(x) = \xi_{d_\psi,f_c}(\Phi([x]))= M(d_\psi/S(x))M(S(x)/f_c)=\psi(x)M(S(x)/f_c).$$
Since $\psi(x)>0$, it follows that $$M(c/x)=M(S(x)/f_c).$$ Now we have
$$M(c/x)\phi(x)=\xi_{c, \phi}(x) = \xi_{d_\phi, f_c}(\Phi([x]))=M(d_\phi/S(x))M(S(x)/f_c)=M(d_\phi/S(x))M(c/x).$$
We now cancel $M(c/x)>0$ to obtain \eqref{cali}.\\
\ind We now treat the case where alternative (i) in \Cref{swm} does not hold, so there exist $\chi \in \partial_c K$ and $a,b\in \partial V_+$ fulfilling (ii). We then repeat the argument given in case (i) with $a$ instead of $c$ to find that $M(d_\chi/S(x))=\chi(x)$ holds, and then with $b$ instead of $c$ to conclude $M(d_\phi/S(x))=\phi(x)$. This concludes the proof of \eqref{cali}.\\
\ind We will now show that $S$ is gauge-reversing. For $x,y \in C$, using \Cref{dcK} we have
\begin{equation}
M(x/y) = \sup_{\phi \in \partial_c K} \frac{\phi(x)}{\phi(y)} \le \sup_{\phi \in \partial_c K} \frac{M(d_\phi/S(x))}{M(d_\phi/S(y))} \le M(S(y)/S(x)).
\end{equation}
Interchanging $x$ and $y$ in this equation gives that $M(y/x)\le M(S(x)/S(y))$. The product of these inequalities is the equality $$M(x/y)M(y/x)=\exp d_H([x],[y]) = \exp d_H(\Phi([x]), \Phi([y])) = M(S(x)/S(y))M(S(y)/S(x)),$$ from where $M(x/y)=M(S(y)/S(x))$. We conclude that $S$ is gauge-reversing. %$$M(x/y)M(y/x)=\exp d_H([x],[y])=\exp d_H(\Phi([x]), \Phi([y])) = \exp d_H([\phi(x)], [\phi(y)]) = M(\phi(x)/\hi(y))M(\phi(y)/\phi(x)).$$ therefore both are equalities. Thus $M(x/y)=M(\phi(y)/\phi(x))$, as desired.
\end{proof}

\section{No flips occur}\label{noFlipSec}

The notation of \Cref{pureSec} remains in place. We will prove in \Cref{gaugePres} that $\Phi$ is induced by a gauge-preserving bijection if the following assumption holds.

\begin{assumption}\label{RR} There exists a bijection $\theta\colon \partial_c K \to \partial_c L$ such that for each $\psi \in \partial_c K$ one has
\begin{equation}\label{RRass}
\Phi[\{\xi_{a,\psi}: a \in R(\psi)\}]=\{\xi_{a',\theta(\psi)}: a' \in R(\theta(\psi))\}.
\end{equation}
\end{assumption}

The following proposition shows that if we cannot apply \Cref{GRcase} to either $\Phi$ or $\Phi^{-1}$ to prove that $\Phi$ is induced by a gauge-reversing bijection, then the above assumption is satisfied.

\begin{proposition}\label{ASSRR}
Suppose that $R(\psi)$ is not flipped for each $\psi \in \partial_c K$ and $R(\rho)$ is not flipped for each $\rho \in \partial_c L$. Then \Cref{RR} is satisfied.
\end{proposition}
\begin{proof}
By \Cref{psiflip}, for each $\psi \in \partial_c K$ there is a unique $\psi' \in \partial_c L$ fulfilling \eqref{apsiprime}. Setting $\theta(\psi) := \psi'$ defines a map $\theta\colon \partial_c K \to \partial_c L$ as postulated in \Cref{RR}. Similar reasoning applied to $\Phi^{-1}$ yields a map $\eta \colon \partial_c L \to \partial_c K$ such that for all $\rho \in \partial_c L$ we have $$\Phi^{-1}[\{\xi_{a',\rho}: a' \in R(\rho)\}]=\{\xi_{a,\eta(\rho)}: a \in R(\eta(\rho))\}.$$  It is then clear that $\eta$ is inverse to $\theta$, hence $\theta$ is the desired bijection.
\end{proof}

\Cref{RR} shall be in effect for the remainder of this section.  We start with a number of preparatory lemmas and propositions, and will then prove that $\Phi$ is induced by a gauge-preserving bijection.

\begin{proposition}\label{argminProp} Let $x,y \in C$, and let $x',y'\in D$ such that $\Phi([x])=[x']$ and $\Phi([y])=[y']$. Then
$$\argmax(x'/y') \cap \partial_cL = \theta(\argmax(x/y) \cap \partial_c K).$$
\end{proposition}
\begin{proof}
Let $\psi \in \partial_c K$. We claim that $\psi \in \argmax(x/y)$ if and only if there exists $a \in R(\psi)$ such that
\begin{equation}
    \xi_{a,\psi}(x)/\xi_{a,\psi}(y) = e_H([x],[y]).
\end{equation}
Indeed, choosing $a$ to be the multiple of $M(x/y)y - x$ with $M(a/v)=1$ and $f = I^{\infty}_\psi$ in \Cref{optPathProp} shows the forward direction, and the reverse direction follows by letting $a \in R(\psi)$ be arbitrary. Similarly, $\theta(\psi) \in \argmax(x'/y')$ if and only if there exists $a' \in R(\theta(\psi))$ such that
\begin{equation}
    \xi_{a',\theta(\psi)}(x')/\xi_{a',\theta(\psi)}(y') = e_H(\Phi([x]), \Phi([y])).
\end{equation}
Because $\Phi[\{\xi_{a,\psi}: a \in R(\psi)\}]=\{\xi_{a', \theta(\psi)}: a'\in R(\theta(\psi))\}$ by \Cref{RR}, it follows that $\psi \in \argmax(x/y)$ if and only if $\theta(\psi) \in \argmax(x'/y')$, as desired.
 \end{proof}

\begin{definition} For $\psi, \phi \in \partial_c K$ we define
\begin{equation}\label{Xpsch}
X(\psi, \phi) := \{[x] \in \P(C): \psi \in \argmin(x/v)\text{ and }\phi \in \argmax(x/v)\}.
\end{equation}
Moreover, we set
\begin{multline}\label{Rpsch}
R(\psi, \phi) := \{a \in R(C): \xi_{a, f} \text{ is the limit of an almost geodesic net in }X(\psi, \phi)\\ \text{for some }f \in F(a)\}.
\end{multline}
\end{definition}

\begin{lemma}\label{M1Lem} Let $a\in R(\psi, \phi)$. Then $a(\psi)=0$ and $a(\phi) = 1$.
\end{lemma}
\begin{proof}
Let $([x_\alpha])_\alpha$ be an almost geodesic net in $X(\psi, \phi)$ and let $\xi_{a,f} \in B(C)$ be its limit. Scale $x_\alpha$ such that $M(x_\alpha/v)=1$. It follows that $(x_\alpha)_\alpha$ is an almost non-increasing net with pointwise limit $a$. Because $x_\alpha \in X(\psi, \phi)$, we have $x_\alpha(\phi) = M(x_\alpha/v)=1$, from where $a(\phi)=1$. Similarly, $x_\alpha(\psi) = e_H(x_\alpha,v)^{-1} \to 0$, so $a(\psi) = 0$. 
\end{proof}

\begin{lemma}\label{Rphipsipres}
For all $\psi, \phi \in \partial_c K$ we have
\begin{equation}\label{PhiXpsch}
\Phi[X(\psi, \phi)] = X(\theta(\psi), \theta(\phi))
\end{equation}
and 
\begin{equation}\label{Rpschth}
\Phi[\{\xi_{g, \psi}: g \in R(\psi, \phi)\}] = \{\xi_{g' , \theta(\psi)}: g'\in R(\theta(\psi), \theta(\phi))\}.
\end{equation}
\end{lemma}
\begin{proof}
Let $x\in C$ and $x'\in D$ such that $\Phi([x])=[x']$. Since $\Phi([v])=[w]$, applying \Cref{argminProp} to the pair $(v,x)$ and using that $\argmin(x/v)=\argmax(v/x)$ gives that $\psi \in \argmin(x/v)$ if and only if $\theta(\psi) \in \argmin(x'/w)$. Similarly, applying the proposition to $(x,v)$ gives $\phi \in \argmax(x/v)$ if and only if $\theta(\phi) \in \argmax(x'/w)$. It follows that $[x] \in X(\psi, \phi)$ if and only if $[x']\in X(\theta(\psi), \theta(\phi))$, wherefore $\Phi[X(\psi, \phi)] = X(\theta(\psi), \theta(\phi))$.\\
\ind Now let $g \in R(\psi, \phi)$ and choose $h \in F(g)$ and an almost geodesic net $(p_\alpha)_\alpha$ in $X(\psi, \phi)$ converging to $\xi_{g,h}$. Set $\xi_{g',h'} := \Phi(\xi_{g,h})$. By the first part, $(\Phi(p_\alpha))_\alpha$ is an almost geodesic net in $X(\theta(\psi),\theta(\phi))$ converging to $\xi_{g', h'}$, from where $g'\in R(\theta(\psi), \theta(\phi))$.\\ 
\ind By \Cref{RR} we have $\Phi(\xi_{g, \psi}) = \xi_{g'', \theta(\psi)}$ for some $g'' \in R(\theta(\psi))$. We contend that $g'' = g'$. If $h = I^\infty_\psi$ this is clear, so assume $h \neq I^\infty_\psi$. Then $h'\neq I^\infty_{\theta(\psi)}$ by \Cref{RR}, while \Cref{akinProp} dictates that $\Phi(\xi_{g,h})=\xi_{g',h'}$  is akin to $\Phi(\xi_{g,\psi}) = \xi_{g'', \theta(\psi)}$. We conclude that $g''=g'\in R(\theta(\psi), \theta(\phi))$, which proves the inclusion `$\subset$' in \eqref{Rpschth}. The reverse inclusion follows by the same argument applied to $\Phi^{-1}$.
\end{proof}

\begin{definition}\label{nN} Let $\psi, \phi, \chi \in \partial_c K$ with $\psi \neq \phi$. We set
\begin{align}
n(\psi, \phi; \chi) &:= \inf \{\chi(g): g \in R(\psi, \phi)\}, \label{Apschrh} \\
N(\psi, \phi; \chi) &:= \sup \{\chi(g): g \in R(\psi, \phi)\}. \label{Bpschrh}
\end{align}
For each $e \in R(\chi)$ we also set
\begin{align}
n(\psi, \phi; \chi, e) &:= \inf \{(\xi_{a,\psi} \mid \xi_{e, \chi})_v: a \in R(\psi, \phi)\},\label{Apschrhe}\\
N(\psi, \phi; \chi, e) &:= \sup \{(\xi_{a,\psi} \mid \xi_{e, \chi})_v: a \in R(\psi, \phi)\}.\label{Bpschrhe}
\end{align}
\end{definition}

\begin{lemma}\label{ABsum1}
Let $\psi, \phi, \chi \in \partial_c K$ with $\psi \neq \phi$. Then we have
\begin{align*}
n(\psi, \phi; \chi) &= 1- N(\phi, \psi; \chi)\\ 
N(\psi, \phi; \chi) &= 1- n(\phi, \psi; \chi). 
\end{align*}
\end{lemma}
\begin{proof}
To establish both assertions, it suffices to prove that
$$\overline{\{1-\chi(a): a \in R(\psi, \phi)\}}=\overline{\{ \chi(b): b \in R(\phi, \psi)\}}.$$
Let $a \in R(\psi, \phi)$ and choose $f \in F(a)$ and an almost geodesic net $([x_\alpha])_\alpha$ in $X(\psi, \phi)$ with limit $\xi_{a,f}$. We may suppose that $M(x_\alpha/v)=1$. Then $(x_\alpha)_\alpha$ is an almost non-increasing net of continuous functions on $K$ converging pointwise to $a \in C_{usc}$. Therefore, we have $\chi(a) = \lim_\alpha \chi(x_\alpha)$.\\
\ind Fix $\alpha$ and write $x_\alpha = (1-\lambda_\alpha)a_\alpha + \lambda_\alpha v$ for some $\lambda_\alpha > 0$ and $a_\alpha \in \partial V_+$ with $M(a_\alpha/v)=1$. Since $x_\alpha \in X(\psi, \phi)$ we have $\psi \in \argmin(x_\alpha/v) = \argmin(a_\alpha/v)$ and $\phi \in \argmax(x_\alpha/v) = \argmax(a_\alpha/v)$. Let $b_\alpha = v-a_\alpha \in \partial V_+$ and note that $M(b_\alpha/v)=1$. We thus see that $\phi \in \argmin(b_\alpha/v)$ and $\psi \in \argmax(b_\alpha/v)$. Define $\ell_{b_\alpha, v}(t) = [b_\alpha + t^{-1} v]$. Then $\ell_{b_\alpha, v}$ is a geodesic net in $X(\phi, \psi)$ converging by \Cref{straight} to $\xi_{b_\alpha, f}$ for some $f \in F(b_\alpha)$. It follows that $b_\alpha = v - a_\alpha \in R(\phi, \psi)$.\\
\ind Recalling that $x_\alpha = (1-\lambda_\alpha)a_\alpha + \lambda_\alpha v$, where $\lim_\alpha \lambda_\alpha = 0$, we obtain from
$$\chi(a) = \lim_\alpha \chi(x_\alpha) = \lim_\alpha (1-\lambda_\alpha)\chi(a_\alpha) + \lambda_\alpha$$
and $\chi(b_\alpha) = \chi(v) - \chi(a_\alpha) = 1 - \chi(a_\alpha)$ that
$$1 - \chi(a) = \lim_\alpha (1-\lambda_\alpha)(1- \chi(a_\alpha)) = \lim_\alpha (1-\chi(a_\alpha)) = \lim_\alpha \chi(b_\alpha).$$
Since $b_\alpha \in R(\phi, \psi)$ for each $\alpha$, it follows that $1 - \chi(a) \in \overline{\{\chi(b): b \in R(\phi, \psi)\}}$.\\
\ind The inclusion `$\subset$' now follows readily; the inclusion `$\supset$' then holds by symmetry.
\end{proof}

\begin{lemma}\label{Apsiphirhoe}
Let $\psi, \phi, \chi \in \partial_c K$ with $\psi \neq \phi$ and let $e \in R(\chi)$.
\begin{enumerate}[label={\upshape(\arabic*)}]
\item It holds that
\begin{align}
n(\psi, \phi; \chi, e) &= n(\psi, \phi; \chi)\psi(e),\label{AeeA}\\
N(\psi, \phi; \chi, e) &= N(\psi, \phi; \chi)\psi(e).\label{BeeB}
\end{align}
\item Set $\psi' := \theta(\psi)$, $\phi':= \theta(\phi)$ and $\xi_{e', \chi'} = \Phi(\xi_{e, \chi})$. Then we have
\begin{align}
n(\psi, \phi; \chi, e) &= n(\psi', \phi'; \chi', e'),\\ N(\psi, \phi; \chi, e)&=N(\psi', \phi'; \chi', e').
\end{align}
\end{enumerate}
\end{lemma}
\begin{proof}
(1) Since $\psi(e)\ge 0$ and $(\xi_{a,\psi} \mid \xi_{e, \chi}) = \psi(e)\chi(a)$ for each $a\in R(\psi)$, we obtain
$$n(\psi, \phi; \chi, e) = \inf \{\psi(e)\chi(g): g \in R(\psi, \phi)\} = \psi(e) \inf \{\chi(g): g \in R(\psi, \phi)\} = \psi(e)n(\psi, \phi; \chi).$$
The proof that $N(\psi, \phi; \chi, e)=N(\psi, \phi; \chi)\psi(e)$ is similar.\\
(2) Because $\Phi$ preserves Gromov products, we find using
\eqref{Rpschth} and \eqref{Apschrhe} that
\begin{align*}
n(\psi, \phi; \chi, e) &= \inf \{(\xi_{a,\psi}\mid \xi_{e,\chi})_v : a \in R(\psi, \phi)\}\\
&= \inf \{(\xi_{a',\psi'}\mid \xi_{e',\chi'})_w: a'\in R(\psi',\phi')\} = n(\psi', \phi'; \chi', e'). \qedhere
\end{align*}
\end{proof}

\begin{proposition}\label{gRProp}
Let $\psi, \phi \in \partial_e K$ be distinct pure states. Define
\begin{equation}\label{labelE}
E := \{\phi, \psi\} \cup \{\chi \in \partial_c K: \exists e \in V_+, e(\chi) = 0, e(\psi) > 0, e(\phi) > 0 \}.
\end{equation}
Let $g_1,g_2\colon K \to [0, \infty)$ be affine weak*-upper semi-continuous functions such that $g_1|_E \le g_2|_E$. Then $g_1 \le g_2$.
\end{proposition}

The proof of this proposition relies on \Cref{qLem}. This lemma uses the Bishop--Phelps--Bollobás theorem, which we recall for the convenience of the reader.

\begin{theorem}[Bishop--Phelps--Bollobás]\label{BBP} Let $X$ be a real Banach space, let $\epsilon > 0$ and let $x\in B_X$ and $\eta \in B_{X^*}$ satisfy $\eta(x) > 1-\epsilon^2/2$. Then there exist $y\in S_X$ and $\sigma \in S_{X^*}$ such that $\sigma(y)=1$, $\lVert x-y\rVert < \epsilon$ and $\lVert \sigma - \eta \rVert < \epsilon$.
\end{theorem}
\begin{proof} See \cite[Cor. 2.4(a)]{Chica_2014}.
\end{proof}

\begin{lemma}\label{qLem}
Let $q\colon K \to \R$ be an affine, bounded and weak*-upper semi-continuous function. Let $\psi, \phi \in \partial_e K$ be pure states and define $E$ by \eqref{labelE}. If 
 $q(\psi) < \max_K q$ and $q(\phi) < \max_K q$, then for each $\epsilon > 0$ there exists $\chi \in E$ such that $q(\chi) > \max_K q - \epsilon$.
\end{lemma}
\begin{proof}
After applying an orientation-preserving affine transformation of $\R$, we may assume that $1 = \max q$ and $-1 = \inf q$. By assumption, we have $q(\phi) < 1$ and $q(\psi) < 1$. We seek $\chi \in E$ satisfying $q(\chi) > 1- \epsilon$, where $\epsilon > 0$ is given. Since $q$ is affine and weak*-upper semi-continuous, $q^{-1}(1)=q^{-1}[[1, \infty))$ is a non-empty weak*-closed face of $K$. Let $\eta$ be an extreme point of this face, so $\eta \in \partial_e K$ and $q(\eta) = 1$.\\
\ind The bidual $V^{**}$ is identified with the order unit space of bounded affine functions on $K$. Since $q[K] \subset [-1,1]$, we may view $q$ as an element of $B_{V^{**}}$. Let $\delta > 0$ be so small that
\begin{equation}
    2\delta < \epsilon, \quad q(\phi) + 2\delta < 1, \quad q(\psi) + 2\delta < 1.
\end{equation}
By Goldstine's theorem \cite[Ch. V, Prop. 4.1]{Con90}, there exists $x\in B_V$ such that
\begin{equation}
    \eta(x) > 1 - \frac{\delta^2}{2}, \quad |\phi(x) - q(\phi)| < \delta, \quad |\psi(x) - q(\psi)|<\delta.
\end{equation}
By the Bishop--Phelps--Bollobás \Cref{BBP} applied to $x\in B_V$ and $\eta \in S_{V^*}$, there exist $y \in S_V$ and $\sigma \in S_{V^*}$ such that
\begin{equation}
    \sigma(y) = 1, \quad \lVert x-y\rVert < \delta, \quad \lVert \sigma - \eta\rVert < \delta.
\end{equation}
It follows that $\phi(y) \le \phi(x) + \lVert x-y\rVert < q(\phi) + 2\delta < 1$, and similarly for $\psi$. Thus,
\begin{equation}\label{p<1}
\psi(y) < 1 \text{ and }\phi(y)<1.
\end{equation}Because $V^{*}$ is a base-norm space \cite[Prop. II.1.7]{Alfsen71}, we have $B_{V^*} = \co(K \cup -K)$, hence there exist $s\in [0,1]$ and $\sigma^+, \sigma^- \in K$ such that $\sigma = (1-s)\sigma^+ - s\sigma^-$. Then $2s = 1-\sigma(v) \le \lVert \eta - \sigma\rVert < \delta$, so $s<1$. It follows from $$1 = \sigma(y) = (1-s)\sigma^+(y) - s\sigma^-(y) \le 1-s + s = 1$$ that $\sigma^+(y) = 1$ and $\sigma^-(y) = -1$. We deduce that $\lVert \sigma^+ - \eta \rVert \le \lVert \sigma^+ - \sigma \rVert + \lVert \sigma - \eta \rVert \le 2s + \lVert \sigma - \eta \rVert < 2\delta$. Since $q\in B_{V^{**}}$, it follows that $q(\sigma^+) \ge q(\eta) - \lVert \eta - \sigma^+\rVert > 1 - 2\delta$.\\
\ind Let $F = \{\tau \in K: \tau(y) = 1\}$. Since $y \in S_V$ and $\sigma^+ \in F$, we have that $F$ is a non-empty weak*-closed face of $K$. Now $q|_F$ attains its maximum on $F$ at some extreme point $\chi \in \partial_e F = \partial_e K \cap F$. Then $q(\chi) \ge q(\sigma^+) > 1-2\delta > 1-\epsilon$. Let $e = v-y$. Since $\lVert y\rVert \le 1$ we have $e\in V_+$. Also, $e(\chi)=\chi(v)-\chi(y)=1-1=0$. Furthermore, \eqref{p<1} yields $e(\psi)=1-\psi(y) > 0$ and $e(\phi)>0$, whence $\chi \in E$. We conclude that $\chi \in E$ satisfies $q(\chi) > 1-\epsilon$, as desired.
\end{proof}
\begin{proof}[Proof~of~\Cref{gRProp}]
Assume that $g_1|_E \le g_2|_E$. By \cite[Cor. I.1.4]{Alfsen71}, the set $$A := \{a\in A(K)\colon a(\sigma) > g_2(\sigma)\text{ for all }\sigma \in K\}$$ is downward directed and has pointwise infimum $g_2$. To prove that $g_1 \le g_2$, we need only show that $g_1 \le a$ for all $a\in A$. Let $a\in A$. The function $q := g_1 - a$ is bounded, affine and weak*-upper semi-continuous. We will prove that $q\le 0$. Since $g_1(\chi) \le g_2(\chi) < a(\chi)$ for each $\chi \in E$, we have $q(\chi) < 0$ for all $\chi \in E$. It follows from \Cref{qLem} that $\max q = \sup \{q(\chi): \chi \in E\}$, hence $\max q \le 0$, as desired.
\end{proof}

\begin{lemma}\label{RatInv}
The map
\begin{equation}
U\colon \R^4 \to \R^4,\qquad
(\alpha, \beta, \gamma, \delta)
\mapsto (\alpha\gamma, \beta\gamma, (1-\alpha)\delta, (1-\beta)\delta)
\end{equation}
has a rational inverse
\begin{equation}
U^{-1}\colon \R^4 \dashrightarrow \R^4, \qquad 
(\kappa, \lambda, \mu, \nu)
\mapsto \left(
\frac{\kappa(\nu-\mu)}{\kappa\nu-\lambda\mu},
\frac{\lambda(\nu-\mu)}{\kappa\nu-\lambda\mu},
\frac{\kappa\nu-\lambda\mu}{\nu-\mu},
\frac{\kappa\nu-\lambda\mu}{\kappa-\lambda}
\right).
\end{equation}
Moreover, $U$ is injective on the set
\begin{equation}\label{abcdklmn}
\{(\alpha, \beta, \gamma, \delta) \in \R^4: (\alpha-\beta)\gamma\delta \neq 0\}
= U^{-1}[\{(\kappa, \lambda, \mu, \nu) \in \R^4: \kappa\nu-\lambda\mu \neq 0\}].
\end{equation}
\end{lemma}

\begin{proof}
Let $(\alpha, \beta, \gamma, \delta) \in \R^4$ and set $(\kappa, \lambda, \mu, \nu) := U((\alpha, \beta, \gamma, \delta))$.
Note that $$\kappa\nu-\lambda\mu=\alpha(1-\beta)\gamma\delta-\beta(1-\alpha)\gamma\delta=(\alpha-\beta)\gamma\delta,$$ which proves the displayed equality of sets.
Since $\nu-\mu=(\alpha-\beta)\delta$ and $\kappa-\lambda=(\alpha-\beta)\gamma$, it follows that $U^{-1}((\kappa, \lambda, \mu, \nu))$ is defined whenever $\kappa \nu - \lambda \mu \neq 0$. A calculation shows that in this case we have $U^{-1}(\kappa, \lambda, \mu, \nu)=(\alpha, \beta, \gamma, \delta)$. The injectivity assertion now follows.
\end{proof}

\begin{proposition}\label{pqlem}
Let $a, b \in \partial V_+$ such that $a+b=v$. Let $\psi, \phi \in \partial_e K$ be pure states with $a(\psi)=b(\phi)=0$. 
Let $a',b'\in R(D)$ be defined by $\Phi(\xi_{a,\psi})=\xi_{a', \theta(\psi)}$ and $\Phi(\xi_{b,\phi})=\xi_{b', \theta(\phi)}$. Then $a',b'\in \partial W_+$ and $a'+b'=w$.
% Let $\psi' = \theta(\psi)$ and $\phi' = \theta(\phi)$ using the assumption that reverse-Funk parts attached to pure states are preserved. Then we can write
% \begin{equation}
%     \hat{\Phi}(\xi_{a,\psi})=\xi_{a',\psi'}, \quad \hat{\Phi}(\xi_{b,\phi})=\xi_{b',\phi'},
% \end{equation}
% where $a', b' \in W_{usc}$ are such that $M(a'/w)=M(b'/w)=1$. Then it holds that $a'+b'=w$ and $a', b'\in \partial W_+$.
\end{proposition}

\begin{proof}
Note that $a\in R(\psi, \phi)$ because it is the limit of the geodesic $(\ell_{a,b}(t))_{t>1}$ by \Cref{straight} and $\ell_{a,b}(t) = [a + t^{-1}b] \in X(\psi, \phi)$ for all $t>1$. By symmetry we have $b\in R(\phi, \psi)$. Set $\psi' := \theta(\psi)$ and $\phi':= \theta(\phi)$. It follows from \Cref{Rphipsipres} that $a' \in R(\psi', \phi')$ and $b' \in R(\phi', \psi')$. Define
\begin{equation}
    E' := \{\phi', \psi'\} \cup \{\chi' \in \partial_c L: \exists e' \in W_+, e'(\chi')=0, e'(\psi')>0, e'(\phi')>0\}
\end{equation}
and similarly define $E$ as in \eqref{labelE}. We will first show that $a'+b'=w$. By \Cref{gRProp} it suffices to prove that $$a'(\chi')+b'(\chi')=1\text{ for each }\chi'\in E'.$$ By \Cref{M1Lem} we have
$a'(\psi')=0$ and $b'(\psi') = 1$, hence $a'(\psi')+b'(\psi')=0+1=1$. Similarly, $a'(\phi')+b'(\phi')=1+0=1$. Now let $\chi' \in E' \setminus \{\phi', \psi'\}$. Then by definition of $E'$ there exists $e'\in W_+$ with $M(e'/w)=1$ such that $e'(\chi')=0$, $e'(\phi')>0$ and $e'(\psi')>0$. Set $\xi_{e,\chi} := \Phi^{-1}(\xi_{e',\chi'})$.
We consider two cases.

\textbf{Case 1.} $n(\psi', \phi'; \chi') = N(\psi', \phi'; \chi')$.
Note that we also have $n(\phi', \psi'; \chi') = N(\phi', \psi'; \chi')$ by \Cref{ABsum1}, so $\chi'$ is constant on both $R(\phi', \psi')$ and $R(\psi', \phi')$.
Choose some $z\in X(\psi', \phi') \setminus \{[w]\}$, for example $z = \Phi([2a+b])$. Let $r', s' \in \partial W_+$ with $M(r'/w)=M(s'/w)=1$ such that the points $r'$, $z$, $w$ and $s'$ projectively lie on a line in that order. Then we have $r' + s' = w$. Since $r' \in R(\psi', \phi')$ and $s' \in R(\phi', \psi')$, we have $a'(\chi')+b'(\chi')=r'(\chi')+s'(\chi')=w(\chi')=1$.

\textbf{Case 2.} $n(\psi', \phi'; \chi') < N(\psi', \phi'; \chi')$.
Define
\begin{align}
(\alpha,\beta,\gamma,\delta) &=(n(\psi, \phi; \chi), N(\psi, \phi; \chi), \psi(e), \phi(e))
\end{align}
and similarly $\alpha', \beta', \gamma', \delta'$ but with primes everywhere. \Cref{ABsum1} and \Cref{Apsiphirhoe} yield the four equations
\begin{align*}
\kappa := n(\psi, \phi; \chi, e) &= \psi(e)n(\psi, \phi; \chi) = \alpha \gamma\\
\lambda := N(\psi, \phi; \chi, e) &= \psi(e)N(\psi, \phi; \chi) = \beta\gamma\\
\mu := N(\phi, \psi; \chi, e) &= \phi(e)(1-n(\psi, \phi; \chi)) = (1-\alpha)\delta\\
\nu := n(\phi, \psi; \chi, e) &= \phi(e)(1-N(\psi, \phi; \chi)) = (1-\beta)\delta
\end{align*}
and similarly for $\kappa', \lambda', \mu', \nu'$ defined with primes. By \Cref{Apsiphirhoe}(2) we have
\begin{equation}
    \kappa = \kappa', \lambda = \lambda', \mu = \mu', \nu = \nu'
\end{equation}
Let $U$ be the rational map in \Cref{RatInv}. We obtain
\begin{equation}
    U(\alpha, \beta, \gamma, \delta) = (\kappa, \lambda, \mu, \nu) = (\kappa', \lambda', \mu', \nu') = U(\alpha', \beta', \gamma', \delta').
\end{equation}

Since $\alpha'-\beta' = n(\psi', \phi'; \chi') - N(\psi', \phi'; \chi') \neq 0$ and $\gamma' = \psi'(e')>0$ and $\delta' = \phi'(e')>0$, it follows from \Cref{RatInv} that $U$ is injective on the preimage $U^{-1}[\{(\kappa', \lambda', \mu', \nu')\}]$. We deduce herefrom that $(\alpha, \beta, \gamma, \delta) = (\alpha', \beta', \gamma', \delta')$, so in particular $$\psi(e)=\gamma = \gamma' = \psi'(e').$$
% \kappa'\nu'-\lambda'\mu' \neq 0$ and $\gamma'=(\kappa'\nu'-\lambda'\mu')/(\nu'-\mu')$ and $\delta'=(\kappa'\nu'-\lambda'\mu')/(\kappa'-\lambda')$. Since $\kappa\nu-\lambda\mu=\kappa'\nu'-\lambda'\mu' \neq 0$, we find that $(\alpha-\beta)\gamma\delta \neq 0$ and may apply \Cref{RatInv} also to $(\alpha, \beta, \gamma, \delta)$ to deduce that $\gamma = (\kappa\nu-\lambda\mu)/(\nu-\mu)$ and $\delta=(\kappa\nu-\lambda\mu)/(\kappa-\lambda)$. It follows that
% \[
% e(\psi) = \gamma = \frac{\kappa\nu-\lambda\mu}{\nu-\mu}
% = \frac{\kappa'\nu'-\lambda'\mu'}{\nu'-\mu'}
% = \gamma' = e'(\psi').
% \]
% Similarly we find that
% \[
% e(\phi) = \delta = \frac{\kappa\nu-\lambda\mu}{\kappa-\lambda}
% = \frac{\kappa'\nu'-\lambda'\mu'}{\kappa'-\lambda'}
% = \delta' = e'(\phi').
% \]

\ind Next, we have
\begin{equation*}
\psi(e)\chi(a) = (\xi_{a,\psi} \mid \xi_{e,\chi})_v =
(\xi_{a',\psi'} \mid \xi_{e',\chi'})_w = \psi'(e')\chi'(a').
\end{equation*}
Since $\psi(e)=\psi'(e')>0$, it follows that $\chi(a)=\chi'(a')$. Similarly, we find that $\chi(b)=\chi'(b')$. We conclude that
$\chi'(a')+\chi'(b')=\chi(a)+\chi(b)=\chi(v)=1$. This proves that $a'+b'=w$.\\
\ind To see that $a',b'\in \partial W_+$, note that if the sum of two upper semi-continuous functions is continuous, then each of the summands must be continuous.
\end{proof}

\begin{remark}\label{couRem2}
The present remark is a continuation of \Cref{couRem}, whose notation we adopt. Let $\tilde{v} \in C$ and $\tilde{w} \in D$ be alternative order units with $\Phi([\tilde{v}])=[\tilde{w}]$, and consider the induced map $\tilde{\Phi} \colon \tilde{B}(C) \to \tilde{B}(D)$ on the sets of Busemann points with base-points $\tilde{v}$ and $\tilde{w}$. We claim that this map also satisfies the standing assumption of this section, \Cref{RR}.\\
\ind Note first that for all $\xi\in B(C)$ we have
\begin{equation}\label{rescale}
\widetilde{\Phi(\xi)} = \tilde{\Phi}(\tilde{\xi}).
\end{equation}
Indeed, for each $q\in \P(D)$, since $\Phi(\xi)([\tilde{w}])=\xi(\Phi^{-1}([\tilde{w}]))=\xi([\tilde{v}])$, 
 we have
\begin{equation*}
\tilde{\Phi}(\widetilde{\xi})(q)=\widetilde{\xi}(\Phi^{-1}(q))=
\xi([\tilde{v}])^{-1}\xi(\Phi^{-1}(q))=\Phi(\xi)([\tilde{w}])^{-1}\Phi(\xi)(q) =
\widetilde{\Phi(\xi)}(q) 
.
\end{equation*}
Furthermore, we have seen that for each $\psi \in \partial_c K$ and $a\in R(\psi)$ it holds that $\widetilde{\xi_{a,\psi}}=\xi_{\tilde{a}, \tilde{\psi}}$, where $\tilde{\psi} := \psi(\tilde{v})^{-1}\psi \in \partial_c \tilde{K}$ and $\tilde{a} := M(a/\tilde{v})^{-1}a \in \tilde{R}(\tilde{\psi})$ are positive multiples of $\psi$ and $a$. Using \eqref{RRass} and \eqref{rescale}, we find
$$
\tilde{\Phi}[\{\xi_{\tilde{a},\tilde{\psi}}: \tilde{a} \in \tilde{R}(\tilde{\psi})\}]=\{\xi_{\tilde{a}',(\widetilde{\theta(\psi)})}: \tilde{a}' \in \tilde{R}(\widetilde{\theta(\psi)})\}.
$$
It now follows that \Cref{RR} is satisfied by virtue of the unique bijection $\tilde{\theta}\colon \partial_c \tilde{K} \to \partial_c \tilde{L}$ such that $\tilde{\theta}(\tilde{\psi}) = \widetilde{\theta(\psi)}$.
\end{remark}

\begin{lemma}\label{line}
Let $a, b \in \partial V_+$ such that $\R_{>0}a+\R_{>0}b \subset C$. Then there exist $a', b' \in \partial W_+$ with $\R_{>0}a'+ \R_{>0}b'\subset D$ such that
\begin{equation}
%\Phi[\ell_{a,b}[\R_>0]]=\image \ell_{a',b'}.
\Phi[\P(\R_{>0}a+\R_{>0}b)]=\P(\R_{>0}a'+\R_{>0}b').
\end{equation}
\end{lemma}
\begin{proof}
We may assume that $a$ and $b$ are normalized so that $M(a/v)=M(b/v)=1$. Choose $\psi, \phi \in \partial_c K$ with $\psi(a)=\phi(b)=0$. Using \Cref{RR}, we can write $\xi_{a', \theta(\psi)} := \Phi(\xi_{a,\psi})$ and $\xi_{b', \theta(\phi)} := \Phi(\xi_{b,\phi})$.\\ 
\ind Let $p \in \P(\R_{>0}a+\R_{>0}b)$. Choose $\tilde{v} \in C$ with $[\tilde{v}]=p$ and $\tilde{w}\in D$ with $[\tilde{w}]=\Phi(p)$.
Using \Cref{couRem} we have $\widetilde{\xi_{a,\psi}}=\xi_{\tilde{a}, \tilde{\psi}}$ and $\widetilde{\xi_{b,\phi}}=\xi_{\tilde{b}, \tilde{\phi}}$, where $\tilde{a}$ and $\tilde{b}$ are
positive multiples of $a$ resp.\ $b$. We are going to apply \Cref{pqlem} but with tildes applied throughout; let us show its hypotheses are fulfilled.\\
\ind Since $\tilde{v} \in \R_{>0}\tilde{a} + \R_{>0}\tilde{b}$ and $M(\tilde{a}/\tilde{v})=M(\tilde{b}/\tilde{v})=1$, we have $\tilde{v}=\tilde{a}+\tilde{b}$. 
We verified in \Cref{couRem2} that \Cref{RR} remains valid. Moreover, by \eqref{rescale} we have $\tilde{\Phi}(\xi_{\tilde{a}, \tilde{\psi}}) = \xi_{\tilde{a}', \widetilde{\theta(\psi)}}$ and $\tilde{\Phi}(\xi_{\tilde{b}, \tilde{\phi}}) = \xi_{\tilde{b}', \widetilde{\theta(\phi)}}$, where $\tilde{a}'$ and $\tilde{b}'$ are positive multiples of $a'$ resp. $b'$.
We can now invoke \Cref{pqlem} to obtain $\tilde{w} = \tilde{a}'+\tilde{b}'$. It follows that $$\Phi(p)=[\tilde{w}] \in \P(\R_{>0}\tilde{a}'+\R_{>0}\tilde{b}') = \P(\R_{>0}a' + \R_{>0}b').$$
 This shows that $\Phi[\P(\R_{>0}a+\R_{>0}b)] \subset \P(\R_{>0}a'+\R_{>0}b')$. The reverse inclusion follows by applying the same argument to $\Phi^{-1}$.
%\ind Now suppose $\tilde{p} \in \ell_{a,b}$ is another point. Choose order units $\tilde{v} \in \tilde{p}$ and $\tilde{w} \in \Phi(\tilde{p})$. Let $\xi_{\tilde{a}, \tilde{\psi})$ be the Busemann point of $(\P(C), e_H, \tilde{p})$ with $\tilde 
%Note that $a'$ and $b'$ up to scaling do not depend on $v$, hence $\ell_{a', b'}$ does not depend on $v$. 
\end{proof}

\begin{theorem}\label{gaugePres}
If \Cref{RR} holds,  %there exists a bijection $\theta\colon \partial_c K \to \partial_c L$ such that $\Phi[R(\psi)]=R(\theta(\psi))$ for each $\psi \in \partial_c K$.
then $\Phi$ is induced by a gauge-preserving bijection.
\end{theorem}
\begin{proof}
We have shown in \Cref{line} that $\Phi$ sends straight-line geodesics in $\P(C)$ onto straight-line geodesics in $\P(D)$. There exists a unique bijection $S\colon C \to D$ fulfilling the two conditions $S(x) \in \Phi([x])$ and $M(S(x)/w)=M(x/v)$ for each $x\in C$. To show that $S$ is gauge-preserving, let $x,y \in C$ be linearly independent. Let $V_0 = \spn \{x, y, v\}$ and $W_0 = \spn \{S(x), S(y), w\}$. It follows from \Cref{line} that $\Phi$ restricts to a bijective Hilbert isometry $\Phi_0\colon \P(C \cap V_0) \to \P(D\cap W_0)$, hence $S(C \cap V_0) = D \cap W_0$. Since the order unit space $V_0$ admits a strictly positive state, it follows from \cite[Thm. 3.4]{LemRoeWor17} that $\Phi_0$ is induced by a gauge-preserving bijection $S_0\colon C \cap V_0 \to D \cap W_0$ with $S_0(v) = w$. But $S_0$ is the restriction of $S$, hence $M(S(x)/S(y))=M(S_0(x)/S_0(y))=M(x/y)$, as desired.
% \ind Let $x,y \in C$ with $M(x/y)=M(y/x)$ and let $p,q \in \partial V_+$ such that $p$, $x$, $y$ and $q$ lie on a line in that order. Let $\psi \in \argmin(x/y)$ and $\phi \in \argmax(x/y)$. Let $v \in (p,q)$ be any point in the interior of the line segment connecting $p$ and $q$. Scale $p$ and $q$ such that $M(p/v)=M(q/v)=1$, hence $p+q=v$. Let $\xi_{p', \psi'} = \Phi(\xi_{p,\psi})$ and $\xi_{q', \phi'} = \Phi(\xi_{q,\phi})$. Note that $p'$ and $q'$ up to scaling do not depend on $v$. It follows from \Cref{pqLem} that there exists $w \in \Phi([v])$ with $p'+q'=w$, hence $\Phi(v)$ is also on the projective line in $X$ connecting $p'$ and $q'$. We are through.
\end{proof}

% \begin{conjecture} Make \Cref{RR}. Then $\Phi$ is induced by a gauge-preserving bijection $C \to D$
% \end{conjecture}

% Show that for all $\chi$, $g \in R(\psi)$ we have
% $$\chi(g) = \theta(\chi)(\Phi(g)) =: \chi'(g').$$

% Then construct an map
% $$\tilde{\Phi}(g + \lambda v) = \Phi(g) + \lambda w$$
% and show this is additive. For this, I will 

% Idea: consider a state $\sigma$ such that $X(\chi, \sigma)$ is nonempty (i.e. there is $x \not\in \R_{>0}v$ with $\chi \in \argmin(x/v)$ and $\sigma \in \argmax(x/v)$).
% Then I can calculate $n(\psi, \chi; \chi) A(\chi, \sigma, \psi)$, the same with $\psi$ and $\chi$ interchanged, with $\chi$ and $\sigma$ interchanged, with one of the $A$'s replaced by a $B$, giving in total 16 possiblities. But there are only 8 quantities. It could still be that the system is underdetermined. 

% \begin{lemma}
% Let $x: \R \to X$ be a geodesic and let $\xi_{g,h} = \lim_{t\to -\infty} x(t)$ and $\xi_{f,k} = \lim_{t\to \infty}$. Then there exist nonempty subsets $\Xi_-, \Xi_+$ such that for all $t < s$ we have
% $$\Xi_- \subset \argmax(x(t)/h) \cap \argmax(x(s)/x(t)) \cap \argmax(f/x(s))$$
% and
% $$\Xi_+ \subset \argmax(g/x(t)) \cap \argmax(x(t)/x(s)) \cap \argmax(x(s)/h).$$
% \end{lemma}

\section{The isometry group of Hilbert's metric}\label{SatzSec}
We will now prove the main theorem of this article describing bijective Hilbert isometries, by combining the two cases studied in the previous two sections. As a corollary, we show that the Hilbert isometry group acts transitively on a Hilbert geometry only if its subgroup of collineations acts transitively. We also show that a Hilbert geometry has a canonical structure of analytic Banach manifold making it a quotient manifold of the open cone. Finally, we prove that each Hilbert isometry is real-analytic.

\begin{theorem}\label{Satz}
Let $(V, C)$ and $(W, D)$ be order unit spaces. Let $\Phi\colon \P(C) \to \P(D)$ be a bijective Hilbert isometry. Then there exists a gauge-preserving or gauge-reversing bijection $S\colon C \to D$ such that $\Phi([x])=[S(x)]$ for all $x\in C$.
\end{theorem}
\begin{proof}
Fix order units $v\in C$ and $w\in D$ with $\Phi([v])=[w]$, as we have assumed in the preceding sections. First assume that $V$ and $W$ are complete. We consider three cases.\\
\ind Case 1: there exists $\psi \in \partial_c K$ such that $R(\psi)$ is flipped by $\Phi$. Then $\Phi$ is induced by a gauge-reversing bijection according to \Cref{GRcase}.\\
\ind Case 2: there exists $\rho \in \partial_c L$ such that $R(\rho)$ is flipped by $\Phi^{-1}$. Then applying \Cref{GRcase} to $\Phi^{-1}$ shows there exists a gauge-reversing bijection $T\colon D \to C$ such that $\Phi^{-1}([y])=[T(y)]$ for all $y\in D$. Then $T^{-1}\colon C \to D$ is a gauge-reversing bijection which induces $\Phi$.\\
\ind Case 3: neither case $1$ nor case $2$ holds. In this case, \Cref{RR} is satisfied  by \Cref{ASSRR}, hence $\Phi$ is induced by a gauge-preserving bijection by \Cref{gaugePres}.\\
\ind We now drop the completeness assumption on $C$ and $D$. Let $\hat{V}$ resp.\ $\hat{W}$ be the completions of $V$ resp.\ $W$, and let $\hat{C}$ and $\hat{D}$ be their respective open cones. By \Cref{CHatVHatnew} we have that $(\P(\hat{C}), d_H)$ is the completion of the metric space $(\P(C), d_H)$, and likewise $(\P(\hat{D}), d_H)$ is the completion of $(\P(D), d_H).$ It follows that there exists a bijective Hilbert isometry $\hat{\Phi}\colon \P(\hat{C}) \to \P(\hat{D})$ extending $\Phi$. We have just shown that there exists a gauge-preserving or gauge-reversing bijection $\hat{S} \colon \hat{C} \to \hat{D}$ such that $\hat{\Phi}([x])=[\hat{S}(x)]$ for all $x\in \hat{C}$. Since $\hat{\Phi}[\P(C)]=\P(D)$, we see that $\hat{S}[C]=D$. Then $S = \hat{S}|_C \colon C \to D$ is a gauge-preserving or gauge-reversing bijection inducing $\Phi$.
\end{proof}

We denote by $\Aut(\P(V), \Omega)$ the group of projective automorphisms $g$ of $\P(V)$ such that $g[\Omega]=\Omega$. We identify $\Aut(\P(V), \Omega)$ with the group of bijective Hilbert isometries which are induced by a gauge-preserving bijection. 

\begin{corollary}\label{JBCor}
Let $\Omega \subset \P(V)$ be a complete Hilbert geometry. If $\Aut(\P(V), \Omega)$ is a proper subgroup of $\Aut(\Omega, d_H)$, then there exists a unital JB-algebra $A$ and a projective isomorphism $\Omega \cong \P(A^{\circ}_+)$.
\end{corollary}
\begin{proof}
Let $(V, C, v)$ be a complete order unit space such that $\Omega = \P(C)$. Suppose there exists a bijective Hilbert isometry of $\P(C)$ which is not induced by a gauge-preserving bijection of $C$. Then by  \Cref{Satz} it is induced by a gauge-reversing bijection of $C$. It then follows from \Cref{MAINTHM} that there exists a unital JB-algebra $A$ which is isomorphic to the order unit space $(V, C, v)$. We conclude that $\Omega = \P(C) \cong \P(A^{\circ}_+)$.
\end{proof}

\begin{remark}
The converse of \Cref{JBCor} is false. %If $A$ is a JB-algebra which is a spin factor or has dimension at most $2$, then each 
This will be discussed in \Cref{ProjSymSec}.
\end{remark}

We can now confirm a conjecture made by de la Harpe in \cite[p. 105]{DlH} for complete Hilbert geometries of arbitrary dimension. 

\begin{corollary}\label{DlHquestion}
Let $\Omega \subset \P(V)$ be a complete Hilbert geometry. Then the group $\Aut(\P(V), \Omega)$ of projective automorphisms of $\Omega$ acts transitively on $\Omega$ if and only if the Hilbert isometry group $\Aut(\Omega, d_H)$ acts transitively on $\Omega$.
\end{corollary}
\begin{proof}
The statement is trivial if $\Aut(\P(V), \Omega) = \Aut(\Omega, d_H)$. If $\Aut(\P(V), \Omega)$ is a proper subgroup of $\Aut(\Omega, d_H)$, then by \Cref{JBCor} we may assume that $\Omega = \P(A^{\circ}_+)$, where $A$ is a unital JB-algebra.
The subgroup of $\Aut(A, A^{\circ}_+)$ generated by $\{U_x: x\in A^{\circ}_+\}$ acts transitively on $A^{\circ}_+$, hence its image in $\Aut(\P(A), \P(A^{\circ}_+))$
acts transitively on $\Omega$. 
\end{proof}

Let $(V, C, v)$ be a complete order unit space. Since $C$ is an open subset of $V$, we may view $C$ as an analytic Banach manifold modeled on $V$. It is shown in \cite[Prop. 1.1]{Nuss} that the topologies on $C$ induced by the order unit norm $\lVert\cdot\rVert_v$ and by Thompson's metric $d_T$ agree. We now endow $\P(C)$ with a structure of analytic Banach manifold whose topology is induced by the metric $d_H$.

\begin{lemma}\label{BanMfd}
Let $(V, C, v)$ be a complete order unit space. Then $\P(C)$ has a unique structure of analytic Banach manifold such that the quotient map $q\colon C \to \P(C)$, $x \mapsto [x]$ is a surjective analytic submersion. Moreover, its topology is induced by $d_H$.\\
\ind For all $b\in C$ and $\psi \in V^*_+$ with $\psi(b)=1$ a global chart on $\P(C)$ in the analytic atlas is the inverse of the bijection
\begin{equation}
\tau_{b,\psi}\colon \Omega_{b,\psi} \to \P(C), \quad x \mapsto [b+x]
\end{equation}
defined on
\begin{equation}\label{Omegabpsi}
\Omega_{b,\psi} := \{x\in \ker \psi: b + x \in C\} \subset \ker \psi.
\end{equation}
\end{lemma}

\begin{proof}
Let $\Sigma := b+\Omega_{b,\psi} = \{y\in C: \psi(y)=1\}$. Since $\psi$ is strictly positive and homogeneous on $C$, the map $q|_\Sigma\colon \Sigma \to \P(C)$ is a bijection. For all $x,y \in \Sigma$ we have $M(x/y), M(y/x) \ge 1$, hence $d_T(x,y)\le d_H(x,y)\le 2d_T(x,y)$. It follows that $q|_\Sigma\colon (\Sigma, d_T) \to (\P(C), d_H)$ is a homeomorphism. It is shown in \cite[Prop. 1.1]{Nuss} that the norm topology and the topology induced by $d_T$ coincide on $\Sigma$. It follows that $\tau_{b,\psi}\colon \Omega_{b,\psi} \to \P(C)$ is a homeomorphism when the domain and target are given the topologies induced by the norm resp.\ the metric $d_H$.\\
\ind Now consider a second bijection $\tau_{c, \phi}$, where $c\in C$ and $\phi \in V^*_+$ fulfill $\phi(c)=1$. The map $\tau_{c,\phi}^{-1} \circ \tau_{b,\psi} \colon \Omega_{b,\psi} \to \Omega_{c, \phi}$ is analytic since
\begin{equation}
    (\tau_{c,\phi}^{-1} \circ \tau_{b,\psi})(x) = \tau_{c,\phi}^{-1}([b+x]) = \phi(b+x)^{-1}(b+x)-c.
\end{equation}
We conclude that there exists a unique structure of analytic Banach manifold on $\P(C)$ for which each map $\tau_{b,\psi}^{-1}$ is a global chart on $\P(C)$. We have that $q$ is analytic since $(\tau_{b, \psi}^{-1} \circ q)(x) = \psi(x)^{-1}x - b$ for each $x\in C$.\\
\ind To prove that $q$ is a surjective submersion, it suffices to give for each $b\in C$ an analytic section $f\colon \P(C) \to C$ such that $q \circ f = \Id_{\P(C)}$ and $f(q(b))=b$, see \cite[Cor. 8.3(ii)]{UpmeierSBMF}. Choose $\psi \in V^*_+$ with $\psi(b) = 1$, so that $\tau_{b,\psi}$ is an analytic chart. Define the analytic map $f\colon \P(C) \to C$ by $f(\tau_{b,\psi}(x))=b+x$ for all $x\in \Omega_{b,\psi}$, using the global charts $\tau_{b,\psi}^{-1}$ for $\P(C)$ and the inclusion map $C \to V$ for $V$. We have $f(q(b))=f(\tau_{b,\psi}(0))=b$ and $q(f(\tau_{b,\psi}(x)))=[b+x]=\tau_{b,\psi}(x)$ for each $x\in \Omega_{b,\psi}$. Since $\tau_{b,\psi}[\Omega_{b,\psi}]=\P(C)$, it follows that
$q\circ f = \Id_{\P(C)}.$\\
\ind Finally, the analytic structure on $\P(C)$ is uniquely determined by the condition that the surjection $q$ be an analytic submersion, cf.\ \cite[Cor. 8.4(i)]{UpmeierSBMF}.
\end{proof}

\begin{remark}
It follows that for each $b\in C$, the surjective differential $(Dq)_b$ of $q$ at $b$, 
\begin{equation}
    V \cong T_b(C) \stackrel{(Dq)_b}{\longrightarrow} T_{[b]}\P(C)
\end{equation}
descends to a linear isomorphism
\begin{equation}
\tau_b\colon V/\R b \stackrel{\sim}{\to} T_{[b]}\P(C). 
\end{equation}
If we choose a second point $\lambda b \in q^{-1}([b])$ with $\lambda > 0$, then we have 
\begin{equation}\label{taulambdab}
\tau_{\lambda b}^{-1} \circ \tau_{b} = \lambda \Id_{V/\R b}.
\end{equation}
Consequently, there does \emph{not} exist a canonical isomorphism $V/\R b \cong T_{[b]}(\P(C))$. On the flip side, since $\{ \lambda \Id_{V/\R b}: \lambda > 0\}$ is contained in the center of the general linear group $\Aut(V/\R b)$, we do have a canonical group isomorphism
\begin{equation}\label{autiso}
    \Aut(V/\R b) \cong \Aut(T_{[b]}\P(C)).
\end{equation}
\end{remark}

\begin{theorem}\label{Analytic}
Let $(V, C, v)$ be a complete order unit space. Then each bijective Hilbert isometry of $\P(C)$ is real-analytic.
\end{theorem}
\begin{proof}
Let $\Phi\colon \P(C) \to \P(C)$ be a bijective Hilbert isometry. By \Cref{Satz} there exists a gauge-preserving or gauge-reversing bijection $T\colon C \to C$ such that $\Phi \circ q = q \circ T$. If $T$ is gauge-preserving, then $T$ is analytic because by \Cref{ThmB} it extends to a linear automorphism of $V$. If $T$ is gauge-reversing, then $T$ is analytic by \cite[Thm. 5.20]{OCJB}. In each case, $T$ is analytic. Since $q$ is an analytic submersion, it follows from $\Phi \circ q = q \circ T$ that $\Phi$ is analytic.
\end{proof}

\begin{remark}\label{FinslerRem}
For each $b \in C$, let $|\cdot|_b$ be the \emph{variation norm} on $V/ \R b$ given by 
\begin{equation}
|x+\R b|_b := M(x/b)-m(x/b).
\end{equation}
In view of \eqref{taulambdab} and the equality $|\cdot|_b = \lambda |\cdot|_{\lambda b}$ of norms on $V/\R b$, for each $p\in \P(C)$ there exists a well-defined norm $|\cdot|_p$ on $T_p\P(C)$ such that for all $b\in C$ one has 
$$|\cdot|_{[b]} = |\tau_b^{-1}(\cdot)|_b.$$
The family of norms $(|\cdot|_p)$ is a so-called \emph{Banach--Finsler structure} on $\P(C)$, cf. \cite{Neeb02}. (We omit the verification that the norms are locally compatible via the charts $\tau_{b,\psi}$ with the norm on the model Banach space $\ker \psi$.) It is shown in \cite{Nuss} that the integrated distance of this Banach--Finsler structure is the Hilbert metric.
\end{remark}

\section{Projective symmetries}\label{ProjSymSec}
The aim of this section is to prove that each complete symmetric Hilbert geometry arises from a JB-algebra. The existence of a single gauge-reversing bijection on the corresponding cone already implies the existence of a JB-algebra structure. It remains to consider the case where all symmetries are projective, equivalently, induced by a gauge-preserving bijection. In this section, we will therefore study \emph{projectively symmetric} Hilbert geometries in the sense of the next definition.\\
\ind We will show in \Cref{ProjSym} that these Hilbert geometries are projectively equivalent to the open unit ball of a real inner product space. Consequently, complete projectively symmetric Hilbert geometries are up to isomorphism precisely the projectivizations of the cone of positive invertible elements in $\R$, $\R^2$ or a spin factor.\\
\ind We obtain Cartan's uniqueness theorem for Hilbert symmetries in \Cref{CUTtheorem}. We prove as \Cref{Thm1Intro} the equivalence of categories between pointed complete symmetric Hilbert geometries and unital JB-algebras, which was stated as \Cref{IntroThm1} in the introduction. 

\begin{definition}
Let $\Omega \subset \P(V)$ be a Hilbert geometry and $p\in \Omega$. A \emph{projective symmetry} of $\Omega$ at $p$ is an involutive projective transformation $s_p\colon \Omega \to \Omega$ such that $p$ is an isolated fixed point of $s_p$. A Hilbert geometry is called \emph{projectively symmetric} if it has a projective symmetry at each of its points.
\end{definition}

First, we show that each projective symmetry of a Hilbert geometry is conjugate via a projective equivalence to a point reflection.

\begin{lemma}\label{nf}
Let $\Omega \subset \P(V)$ be a Hilbert geometry and let $s_o\colon \Omega \to \Omega$ be a projective symmetry at the point $o\in \Omega$. Then there exist a real linear space $F$, a Hilbert geometry $\Theta \subset F (\subset \P(F\oplus \R))$ with $0_F \in \Theta$ and a projective equivalence $f\colon \Theta \to \Omega$ with $f(0_F)=o$ such that $\Theta = -\Theta$ and for all $p\in \Omega$ one has
\begin{equation}\label{so}
s_o(p) = f(-f^{-1}(p)).
\end{equation}
\end{lemma}

\begin{proof}
Let $(V, C, v)$ be an order unit space with $\Omega = \P(C)$ and $o = [v]$. We have that $s_o$ is induced by some automorphism $A$ of the order unit space $(V, C, v)$. Since $A^2$ induces $s_o^2 = \Id_\Omega$, we see that $A^2$ is a multiple of $\Id_{V}$ fixing the order unit $v$, hence $A^2 = \Id_{V}$. Then we have an eigenspace decomposition $$V = V_0 \oplus V_1, \quad V_i := \{y \in V: A(y) = (-1)^i y\}.$$
The fixed point set of $s_o$ is $\P(V_0) \cup \P(V_1) \subset \P(V)$. Since $o$ is an isolated fixed point of $s_o$, it follows that $\P(V_0) = \{o\}$, hence $V_0 = \R v$ is one-dimensional. Let $F := V_1$ and observe that $V = F \oplus \R v$. Therefore, we can identify $F$ with the open subset $\P(V) \setminus \P(V_1)$ of $\P(V)$ via the map $f(x) = \R(x + v)$, and let $\Theta = f^{-1}(\Omega)$. We have $f(0_F)=\R v = o$, and for each $x\in F$ also
$$s_o(f(x))=\R A(v+x)=\R (v-x)=\R(-x+v)=f(-x),$$
establishing \eqref{so}. Since $s_o(\Omega)=\Omega$, it follows that $\Theta = -\Theta$.\\
\ind We claim that $\Omega \cap \P(V_1) = \emptyset$. Indeed, suppose there exists some non-zero $x\in V_1$ such that $q := [x] \in \Omega \cap \P(V_1)$. By assumption, the projective line $L$ through $o = [v]$ and $q = [x]$ intersects $\Omega$ in a connected set. Hence, after possibly replacing $x$ by $-x$, we obtain that for all $t>0$ we have $[v+tx]\in \Omega$, hence $tx = f^{-1}([v+tx]) \in \Theta$ for all $t>0$. 
Since $\Theta = -\Theta$ it follows that $\Theta$ contains the line $\R x$. But then $\Omega$ contains the line $L = \{[v+tx]: t \in \R\} \cup \{[x]\}$, contradiction. We conclude that $\Omega \cap \P(V_1) = \emptyset$.\\
\ind Therefore, $f\colon \Theta \to \Omega$ is a bijection, hence a projective equivalence conjugating $s_o$ to point reflection in the origin of $F$.
\end{proof}

It follows that a projective symmetry $s_p$ at a point $p \in \Omega$ satisfies $(Ds_p)_p = -\Id$. Later in this section, we show the same holds for arbitrary symmetries. First, we record the following lemma. The proof of part (1) is similar to the proof that the isometry group of a Riemannian symmetric manifold acts transitively, cf.\ \cite[p. 170]{Helgason}.

\begin{lemma}\label{Lem12}
Let $\Omega \subset \P(V)$ be a projectively symmetric Hilbert geometry.
\begin{enumerate}[label={\upshape(\arabic*)}]
    \item The group $\Aut(\P(V), \Omega)$ acts transitively on $\Omega$.
    \item Let $U \subset V$ be a linear subspace with $\Theta := \P(U) \cap \Omega \neq \emptyset$. Then $\Theta \subset \P(U)$ is a projectively symmetric Hilbert geometry.
\end{enumerate}
\end{lemma}
\begin{proof}
(1) Let $p, q \in \Omega$. Let $L \subset \P(V)$ be the line through $p$ and $q$, and let $m \in L$ be the metric midpoint of $p$ and $q$, i.e.\ $d_H(p,m)=d_H(q,m)=\frac{1}{2}d_H(p,q)$. Let $s_m \in \Aut(\P(V), \Omega)$ be the projective symmetry of $\Omega$ at $m$. The projective line segment $L \cap \Omega$ is sent by $s_m$ to another such line segment. Since $(Ds_m)_m = -\Id$ by \Cref{nf}, it follows that 
\begin{equation}\label{Lstable}
s_m[L \cap \Omega] = L \cap \Omega.
\end{equation} Note that $L \cap \Omega$ is isometric to $\R$.
Because $d_H(p,m)=d_H(m,q)$
and $m$ is an isolated fixed point of $s_m$, it follows that $s_m(p) = q$, which proves (1).\\
(2) It suffices to prove that $s_m[\Theta]=\Theta$ for each $m \in \Theta$, because then $(s_m|_{\Theta})_{m\in \Theta}$ is the desired collection of projective symmetries for $\Theta \subset \P(U)$. Let $p \in \Theta$, and let $L$ be the line through $p$ and $m$. It follows from \eqref{Lstable} that $s_m(p) \in L \cap \Omega \subset \Theta$, as desired.
\end{proof}

%Given a normed space $F$ with open unit ball $\Omega$, is attached an order unit space $(V(F), V(F)^{\circ}_+,  \emph{generalizes spin factor}
%Therefore, the class of Hilbert geometries admitting a projectivey symmetry at some point corresponds to the class of so-called , namely the order unit spaces whose open cone is the cone over the open unit ball of some normed space.

\begin{lemma}\label{jgPLem}
Let $A$ be a unital JB-algebra. Then the following are equivalent:
\begin{enumerate}[label={\upshape(\arabic*)}]
    \item $A$ is isomorphic to $\R$, $\R^2$ or a JB-algebra spin factor;
    \item for each (some) gauge-reversing bijection $S$ of $A^\circ_+$ there exists a gauge-preserving bijection $T$ of $A^\circ_+$ such that $[S(x)]=[T(x)]$ for all $x\in A^\circ_+$;
    \item there exists a gauge-preserving bijection which induces a symmetry of $\P(A^\circ_+)$ at some point (at $[1_A]$).
\end{enumerate}
\end{lemma}
\begin{proof}
The case $\dim A = 1$ is trivial, so assume $\dim A \ge 2$. In \cite[Lemma 2.2]{RoeWorHi} it is shown that there exists a gauge-preserving bijection of $A^\circ_+$ inducing the same Hilbert isometry of $\P(A^\circ_+)$ as the inversion map $j(x) := x^{-1}$ if and only if (1) is satisfied. But for any two gauge-reversing bijections $S, S'$ of $A^{\circ}_+$ there exists a gauge-preserving bijection $U := S' \circ S^{-1}$ such that $U \circ S = S'$. The equivalence of conditions (1) and (2) now follows. Since the gauge-reversing bijection $j$ induces a $d_H$-symmetry of $\P(A^{\circ}_+)$ at $[1_A]$, it is also clear that (2) $\implies$ (3).
\\
\ind We now prove (3) $\implies$ (1). Suppose a gauge-preserving bijection induces a symmetry $s_{[e]}$ of $\P(A^\circ_+)$ at some point $[e]$, where $e\in A^{\circ}_+$; extend this bijection using \Cref{ThmB} to a linear order automorphism $T\colon A \to A$. After conjugating $T$ by the linear order automorphism $U_{e^{-1/2}}$ sending $e$ to $1_A$, we can assume that $e$ is the unit element of $A$. Then $[T(e)]=[e]$, so by scaling $T$ we may assume that $T(e)=e$. Then $T$ is a unital order automorphism of $A$, hence an involutive JB-algebra isomorphism by \cite[Thm. 2.80]{AS03}.\\
\ind Identifying $A/\R e$ with the tangent space of $\P(A^{\circ}_+)$ at $[e]$, we have $(Ds_{[e]})_{[e]} = -\Id_{A / \R e}$ as noted after \Cref{nf}. Since $s_{[e]}$ is induced by $T$, there exists a linear functional $\tau\colon A \to \R$ such that $T(x) = -x + 2\tau(x) e$ for each $x\in A$. Note that $\tau$ is positive and $\tau(e)=1$ since $T(e)=e$, i.e.\ $\tau$ is a state on $A$. Because $T(x)=-x + 2\tau(x)e$, the set of fixed points of $T$ is given by $\R e$. Since $T$ is an involutive JB-algebra automorphism of $A$, it fixes $x \circ T(x)$, so $x\circ T(x) \in \R e$, say $N(x)e = x \circ T(x)$ for some quadratic map $N\colon A \to \R$. But now $x$ satisfies the quadratic polynomial $$P(x, Y) := Y^2 - 2\tau(x)Y + N(x)e$$ in view of $$P(x, x) = x \circ (x - 2\tau(x)e) + N(x)e =  -T(x) \circ x + N(x)e = 0.$$
\ind Let $E := \ker \tau$ be the kernel of $\tau$. For each $x \in E$ we have $x^2 = -T(x) \circ x = -N(x) e$, hence $-N(x) = \lVert x^2 \rVert = \lVert x\rVert^2$. It follows that the symmetric bilinear form $\langle \cdot, \cdot \rangle$ on $E$ obtained from the quadratic form $-N|_E$ by polarization,
$$\langle x, y \rangle := -\tfrac{1}{2}(N(x+y)-N(x)-N(y)),$$  defines an inner product on $E$. Moreover, this inner product induces the original norm on $E$. Since $E = \ker \tau$ is closed in $A$, hence complete, we obtain that $E$ is a Hilbert space. If $\dim E \ge 2$, then $\R \oplus E$ is a JB-algebra spin factor with unit $(1, 0)$ for a unique Jordan product such that $(0, h)^2 = (\langle h,h\rangle, 0)$ for all $h \in E$ (cf. \Cref{HilbSpinFactor}). It is easy to see that $\R \oplus E \to A$, $(\lambda, h) \mapsto \lambda e + h$ is a Jordan isomorphism, hence an isometric isomorphism of JB-algebras. If $\dim E = 1$, then $\R \oplus E$ endowed with the same product is isomorphic to $\R^2$, and by the same argument, also to $A$. Therefore $A$ is isomorphic to either $\R^2$ or a spin factor.
\end{proof}

The equivalence of conditions (1) and (2) in the next theorem is likely known, at least in finite dimensions, but we could not find a suitable reference.

\begin{theorem}\label{ProjSym}
Let $\Omega \subset \P(V)$ be a Hilbert geometry, and let $(V, C)$ be the corresponding order unit space. Then the following are equivalent:
\begin{enumerate}[label={\upshape(\arabic*)}]
    \item $\Omega$ is projectively symmetric;
    \item $\Omega$ is projectively equivalent to the open unit ball of a real inner product space;
    \item there exists a gauge-reversing bijection on $C$ which induces the identity on $\P(C)$;
    \item the completion of $(V, C)$ is isomorphic to $\R$, $\R^2$ or a JB-algebra spin factor.
\end{enumerate}
\end{theorem}
\begin{proof}
We first show (1) $\implies$ (2). Let $o\in \Omega$. By \Cref{nf} we may assume that $\Omega$ is a subset of a linear space $E$ such that $\Omega=-\Omega$, $o = 0_E$ and $s_o(x) = -x$. Let $|\cdot|_\Omega$ be the Minkowski norm of $\Omega$. We will prove that $|\cdot|_\Omega$ satisfies the parallelogram law. This will prove that $E$ is an inner product space with open unit ball $\Omega$.\\
\ind Let $x,y \in \Omega$; it is to be shown that
\begin{equation}\label{Para}
    |x-y|_\Omega^2+|x+y|_\Omega^2=2(|x|_\Omega^2+|y|_\Omega^2).
\end{equation}
We may assume that $x$ and $y$ are linearly independent.
Let $E_0$ be the two-dimensional affine span of $\{x, y, 0\}$. By \Cref{Lem12}(2) we see that $\Omega_0 := \Omega \cap E_0$ is projectively symmetric. Since the group of projective isometries of $\Omega_0$ acts transitively by \Cref{Lem12}(1), it follows from \cite[Prop. 5(i)]{DlH} that $\Omega_0$ equals the interior of an ellipse or a triangle. However, since $s_o(x)=-x$ is point reflection, the latter case cannot occur. Therefore $\Omega_0$ must be the interior of an ellipse that is symmetric around $o=0_E$, from where the parallelogram identity \eqref{Para} is plain and (2) is proven.\\
% \ind Indeed, suppose that $\Omega_0$ is the interior of a triangle. Note that $s_0 extends to a projective involution of $\overline{\Omega_0}$, which restricts to a permutation of the set of vertices of the triangle $\overline{\Omega_0}$. This permutation on $3$ symbols has order at most $2$, hence has at least one fixed point, say $r$. Let $L$ be the affine line through $m$ and $r$. Then $s_m$ restricts to a Hilbert isometry of $L \cap \Omega$ by \Cref{Lstable} which fixes $m$ and $r$. It follows that $s_m(p)=p$ for each $p\in L \cap \Omega$, contradicting that $m$ is an isolated fixed point of $s_m$. \\
\ind Let $(\hat{V}, \hat{C})$ be the completion of $(V, C)$ and let $\hat{\Omega}$ be the metric space completion of $(\Omega, d_H)$. By \Cref{CHatVHatnew} we have that $\P(\hat{C})$ and $\hat{\Omega}$ are isometrically isomorphic.

(2) $\implies$ (4): It is not difficult to see that the completion of $V = \R \oplus E$ in the order unit norm given by $\lVert (\lambda, h)\rVert = |\lambda| + \langle h,h\rangle^{1/2}$ may be identified with the JB-algebra spin factor $\R \oplus \hat{E}$, where $\hat{E}$ is the Hilbert space completion of $(E, |\cdot|_\Omega)$ in case $\dim E \ge 2$, and with $\R^2$ or $\R$ if $\dim E\le 1$.

(4) $\implies$ (3): Since $\hat{V}$ is isomorphic to $\R$, $\R^2$ or a JB-algebra spin factor $\R \oplus \hat{E}$, by \Cref{jgPLem} there exists a gauge-preserving bijection $T$ such that $[T(x)]=[j(x)]$ for all $x\in \hat{C}$. It is easy to check that for $(\lambda, h) \in \hat{C}$ with $\lambda > \langle h,h\rangle^{1/2}$ one has
\begin{equation}
    j((\lambda, h))=(\lambda^2-\langle h,h\rangle)^{-1}(\lambda, -h).
\end{equation}
It follows that each unital linear subspace $F$ of $\hat{V}$ is a Jordan subalgebra and $j(F\cap \hat{C})=F\cap \hat{C}$, hence $T(F\cap \hat{C})=F \cap \hat{C}$. Setting $F = V$, we find that $T^{-1} \circ j$ is a gauge-reversing bijection of $C$ inducing the identity on $\P(C)$.

(3) $\implies$ (4): Let $S\colon C \to C$ be a gauge-reversing bijection such that $[S(x)]=[x]$ for all $x\in C$. It is shown in \cite[Lemma 5.38]{OCJB} that $S$ extends to a gauge-reversing bijection $\hat{S}$ on $\hat{C}$, and \cite[Lemma 5.37]{OCJB} implies that $[\hat{S}(x)]=[x]$ for all $x\in \hat{C}$. It now follows from \Cref{MAINTHM} that $\hat V$ is a JB-algebra, and then from \Cref{jgPLem} that $\hat{V}$ is isomorphic to $\R$, $\R^2$ or a JB-algebra spin factor.

(4) $\implies$ (1): It follows from \Cref{JBSym} that there exists a $d_H$-symmetry $s_p$ of $\hat{\Omega}$ at each $p\in \hat{\Omega}$. By \Cref{jgPLem} each $s_p$ can be induced by a gauge-preserving bijection of $\hat{C}$, hence $s_p$ is a projective transformation. It follows that $\hat{\Omega}$ is projectively symmetric. By \Cref{Lem12}(2) applied to the subspace $V \subset \hat{V}$, it follows that $\Omega = \hat{\Omega} \cap \P(V)$ is also projectively symmetric. 
\end{proof}

\begin{corollary}\label{properInclusion}
Let $(V, C, v)$ be a complete order unit space. Then $\Aut(\P(V), \P(C))$ is a proper subgroup of $\Aut(\P(C), d_H)$ if and only if $(V, C, v)$ is order isomorphic to a unital JB-algebra of dimension at least $3$ which is not a spin factor, in which case it has index $2$.
\end{corollary}
\begin{proof}
Combine \Cref{MAINTHM}, \Cref{Satz} and \Cref{ProjSym}.
\end{proof}

The following lemma has been proven using the theory of affine connections in \cite[Lemma 3.2]{Neeb02} and \cite[footnote 7 on p. 28]{Klotz}. For the convenience of the reader, we give a proof which only requires the inverse function theorem.

\begin{lemma}\label{KlotzNeeb}
Let $U$ be an open subset of a Banach space $X$ and let $s\colon U \to U$ be a continuously differentiable mapping with $s \circ s = \Id_U$. Suppose that $p \in U$ is an isolated fixed point of $s$. Then the derivative of $s$ at $p$ is given by $(Ds)_p = -\Id_X$.
\end{lemma}
\begin{proof}
By performing a translation, we may assume that $p = 0$. Let $T := (Ds)_p$. Then we have $T^2 = (Ds^2)_p = (D\Id_U)_p = \Id_X$. It follows that $X = X_+ \oplus X_-$, where $X_{\pm} = \{x\in X: Tx = \pm x\}$. To prove that $T = -\Id_X$, it is necessary and sufficient to prove that $X_+ = \{0\}$. Define $\phi\colon U \to X$ by $\phi(x)=\frac{1}{2}(x+Ts(x))$. Observe that $\phi \circ s = T \circ \phi$ and $(D\phi)_0 = \frac{1}{2}(\Id_X + T^2) = \Id_X$. By the inverse function theorem, there exists a neighborhood $U_0$ of $0$ in $U$ such that $\phi[U_0]$ is open and $\phi\colon U_0 \to \phi[U_0]$ is a homeomorphism. Write $\Fix(s) := \{q\in U: s(q)=q\}$. Since $0$ is an isolated point of $\Fix(s)$, by shrinking $U_0$ we may assume that $\Fix(s) \cap U_0 = \{0\}$. Replacing $U_0$ by $U_0 \cap s[U_0]$, we may also assume that $U_0$ is stable under $s$. It then follows from $T \circ \phi = \phi \circ s$ and injectivity of $\phi|_{U_0}$ that
$$X_+ \cap \phi[U_0] = \phi[U_0 \cap \Fix(s)] = \{\phi(0)\} = \{0\}.$$
Since $\phi[U_0]$ is a neighborhood of $0$ in $X$, it follows that $X_+ = \{0\}$, as we wanted to show.
\end{proof}

\begin{corollary}[Cartan's uniqueness theorem]\label{CUTtheorem}
Let $\Omega \subset \P(V)$ be a complete Hilbert geometry and let $p\in \Omega$. Then there exists at most one symmetry of $\Omega$ at $p$.
\end{corollary}
\begin{proof}
We may assume that $\dim V \ge 2$. Let $s_p, s'_p$ be two $d_H$-symmetries of $\Omega$ at $p$. \Cref{Analytic} yields that the Hilbert isometries $s_p$ and $s'_p$ are real-analytic. By \Cref{KlotzNeeb}, the derivatives of $s_p$ and $s'_p$ at $p$ are both equal to $-\Id$.\\
\ind First assume that $s_p$ and $s'_p$ are both induced by a gauge-reversing or both by a gauge-preserving bijection. Write $\Omega = \P(C)$ and let $b\in C$ with $[b]=p$. Then $s_p \circ s'_p$ is induced by a gauge-preserving bijection $T\colon C \to C$, and by scaling $T$ we may assume that $T(b)=b$. By the chain rule we have $D(s_p \circ s'_p)_p = (-\Id)^2 = \Id$. Using equation \eqref{autiso} we see that $T$ induces the identity on $V/\R b$. Therefore, there exists a linear functional $\lambda \colon V \to \R$ such that $T(x)=x+\lambda(x)b$. For each $x\in \partial V_+$, we have $(x+ \R b)\cap \partial V_+ = \{x\}$. It follows that $T(x)=x$ for all $x\in \partial V_+$. Since $\partial V_+$ spans $V$, we obtain $T=\Id_V$, hence $s_p \circ s'_p = \Id_{\P(C)}$. Since $s_p$ is involutive, we conclude that $s'_p = (s_p)^{-1} = s_p$.\\
\ind Now suppose that $s_p$ is induced by a gauge-preserving bijection and $s'_p$ is induced by a gauge-reversing bijection. Then $V$ is order isomorphic to a unital JB-algebra $A$ due to \Cref{MAINTHM}. Now \Cref{jgPLem}(3) $\implies$ (2) implies that $s'_p$ is also induced by a gauge-preserving bijection, and the previous case applies.
\end{proof}

We denote by $s_q$ the unique Hilbert symmetry of a complete Hilbert geometry at the point $q$, if it exists. Having established Cartan's uniqueness theorem for Hilbert symmetries, we can now define the morphisms of symmetric complete Hilbert geometries as those projective maps which intertwine the symmetries.

\begin{definition}\label{SymDef}
Let $\Omega \subset \P(V)$ and $\Theta \subset \P(W)$ be complete symmetric Hilbert geometries. We say that a map $f\colon \Omega \to \Theta$ is \emph{symmetric} if for all $p\in \Omega$ one has
\begin{equation}
    f \circ s_p = s_{f(p)} \circ f.
\end{equation}
\end{definition}

The following proposition implies that for unital JB-algebras, the base-point preserving projective symmetric maps are in bijection with the injective unital Jordan homomorphisms.

\begin{proposition}\label{SymHom}
Let $A$ and $B$ be unital JB-algebras. Let $T\colon A \to B$ be an injective positive unital linear map. Then $T$ is a Jordan homomorphism if and only if the induced projective map $f\colon \P(A^{\circ}_+) \to \P(B^{\circ}_+)$, $f([x])=[T(x)]$ is symmetric.
\end{proposition}
\begin{proof}
We have seen in the proof of \Cref{JBSym} that for each $a \in A^{\circ}_+$ the unique $d_H$-symmetry $s_{[a]}$ of $\P(A^{\circ}_+)$ at $[a]$ is given by
\begin{equation}
    s_{[a]}([x])=[U_a(x^{-1})].
\end{equation}
If $T$ is a Jordan homomorphism, then for all $a,x\in A^{\circ}_+$, we have
\begin{equation}
f(s_{[a]}([x]))=[T(U_a(x^{-1}))]=[U_{T(a)}(T(x)^{-1})]=s_{[T(a)]}([T(x)])=s_{f([a])}(f([x])),
\end{equation}
showing that $f$ is a symmetric map.\\
\ind Conversely, assume that $f$ is a symmetric map. For each $a\in A^{\circ}_+$ we have then
\begin{equation}\label{aja}
[T(a)^2]= [U_{T(a)}(1_B)] = s_{f([a])}(f([1_A])) = f(s_{
[a]}([1_A]))=f([a^2])=[T(a^2)].
\end{equation}
Let $h\in A$ be non-zero. We will prove that $T(h^2)=T(h)^2$. Suppose that $w : = T(h^2) - T(h)^2 \neq 0$. Let $t\in \R$ be sufficiently small so that $|t|<\lVert h\rVert^{-1}$. We have $ 1_A+th \in A^{\circ}_+$, hence \eqref{aja} with $a:= 1_A+th$ says that $T((1_A+th)^2)$ is a multiple of $T(1_A+th)^2$. Therefore,
\begin{equation*}
T((1_A+th)^2) - T(1_A+th)^2 = (1_B+2tT(h)+t^2T(h^2)) - (1_B + 2tT(h) + t^2T(h)^2) = t^2w
\end{equation*}
is also a multiple of $T(1_A+th)^2$. Since $w\neq 0$, it follows that $T(1_A+th)^2 \in \R w$ is conversely a multiple of $w$. Since $\R w$ is closed, we find that $1_B = \lim_{t \to 0} T(1_A+th)^2 \in \R w$. It follows that $$4 t T(h) = T(1_A+th)^2 - T(1_A-th)^2 \in \R w = \R 1_B,$$ so for some $\lambda \in \R$ we have $T(h)=\lambda 1_B = T(\lambda 1_A)$. Since $T$ is injective, it follows that $h = \lambda 1_A$. Since $T(1_A)=1_B$ by assumption, it follows that $T(h^2) = \lambda^2 1_B = T(h)^2$, contradicting $w\neq 0$. We conclude that $T(h^2)=T(h)^2$ for all $h\in A$. It follows by polarization that $T$ is a unital Jordan homomorphism.
\end{proof}

We now come to the main result of this section, which has been stated as \Cref{IntroThm1} in the introduction.

\begin{theorem}\label{Thm1Intro}
The category of pointed complete symmetric Hilbert geometries with base-point preserving symmetric projective maps is equivalent to the category of unital JB-algebras with injective unital Jordan homomorphisms. 
\end{theorem}
\begin{proof}
We have seen in \Cref{JBSym} that the Hilbert geometry attached to the open cone of a unital JB-algebra is symmetric.\\
\ind Conversely, let $\Omega \subset \P(V)$ be a complete symmetric Hilbert geometry and let $(V, C)$ be the corresponding complete order unit space. If $\Omega$ is projectively symmetric, then $(V, C)$ is isomorphic to a unital JB-algebra by \Cref{ProjSym}. If not, there exists a symmetry $s_p\colon \Omega \to \Omega$ which is not projective. It follows from \Cref{Satz} that $s_p$ is induced by a gauge-reversing bijection of $C$. Now \Cref{MAINTHM} implies that $(V, C)$ is isomorphic to $(A, A^\circ_+)$ for a unital JB-algebra $A$.\\
\ind We now prove the statement on the level of morphisms. Let $\Omega$ and $\Theta$ be pointed complete symmetric Hilbert geometries. Then there exist  unital JB-algebras $A$ and $B$ and base-point preserving projective isomorphisms $\Omega \cong \P(A^{\circ}_+)$ and $\Theta \cong \P(B^{\circ}_+)$, where as usual $[1_A]$ and $[1_B]$ are chosen as base-points. We have seen in \Cref{equivalence} that the base-point preserving projective maps $f\colon \Omega \to \Theta$ correspond bijectively to the injective unital positive linear maps $T\colon A \to B$. \Cref{SymHom} shows that $f$ is a symmetric map if and only if $T$ is a Jordan homomorphism. We conclude.
\end{proof}

\begin{remark}
In \Cref{SymDef}, we did not demand that symmetric maps between complete symmetric Hilbert geometries be Hilbert isometries. The reason behind this decision is that when $f$ is a projective symmetric map, then $f$ is automatically a $d_H$-isometry. Indeed, the injective Jordan homomorphism $T$ inducing $f$ is bipositive by \cite[Prop. 1.35, equation (1.45)]{AS03}. Consequently, $T$ is gauge-preserving and the projective map $f$ induced by $T$ is a Hilbert isometry.\\
\ind Without the projectivity assumption, a symmetric map need not be isometric. Let $\Sigma$ be a compact Hausdorff space, and consider the associative JB-algebra $V := C(\Sigma)$ with open cone $C := \{a\colon \Sigma \to (0, \infty) \text{ continuous}\}$. It is well known that the (possibly infinite-dimensional) simplex $(\P(C), d_H)$ is isometric to some Banach space $X$, cf.\ \cite{WalshID}. The (unique) symmetry of the Banach space $X$ at the point $p\in X$ is the point reflection $s_p(x) := 2p - x$. It follows that for $\lambda \in \R \setminus \{0\}$, scalar multiplication $g(x) := \lambda x$ defines a symmetric map $g\colon X \to X$. However, if $|\lambda|\neq 1$, then $g$ is not an isometry. For an explicit example, the map $f\colon \P(C) \to \P(C)$ given by $f([a])=[\sqrt{a}]$ for all $a\in C$ is symmetric but not a Hilbert isometry.
\end{remark}

\section{Thompson isometries}\label{ThompsonSec}
In this section, we determine the Thompson isometries between the open cones of order unit spaces.\\
\ind Let $(V, C, v)$ be an order unit space. The (multiplicative) \emph{Thompson distance} between $x,y\in C$ is defined by
\begin{equation}
    e_T(x, y) := \max\{M(x/y), M(y/x)\}.
\end{equation}
Then $d_T := \log e_T\colon C \times C \to \R_{\ge 0}$ is a metric on $C$, see \cite[Prop. 4.2]{NollSch77}.
Each gauge-preserving or gauge-reversing bijection is a $d_T$-isometry, but it is possible for there to exist other $d_T$-isometries. These will be described using the following concept.

\begin{definition} Let $V$ be a directed ordered vector space. 
\begin{enumerate}[label={\upshape(\arabic*)}]
\item Suppose that $V = V_0 \oplus V_1$ is the direct sum of linear subspaces $V_0, V_1 \subset V$, that is, $V_0 + V_1 = V$ and $V_0 \cap V_1 = \{0\}$. We say that $V = V_0 \oplus V_1$ is an \emph{order direct sum} if the corresponding projections $P_0\colon V \to V_0$ and $P_1\colon V \to V_1$ are both positive.
\item A subspace $E$ of $V$ is called a \emph{projection band} if there exists a subspace $E^{\perp}\subset V$ such that $V = E \oplus E^{\perp}$ is an order direct sum. The space $E^{\perp}$ is uniquely determined and will be called the \emph{complementary} projection band of $E$.
\end{enumerate}
\end{definition}

Let $(V, C, v)$ be an order unit space which is an order direct sum $V = V_0 \oplus V_1$. 
%Let $x, y \in V$ and set $x_i = P_i(x)$ and $y_i = P_i(y)$ for $i=0,1$.
The positivity requirement on the two projections $P_i\colon V \to V_i$ amounts to requiring that for $x_0, y_0 \in V_0$ and $x_1, y_1\in V_1$ we have
\begin{equation}
x_0 + x_1 \le y_0 + y_1 \iff x_0 \le y_0 \text{ and }x_1 \le y_1.
\end{equation}
Set $C_i := P_i[C]$ and $v_i := P_i(v)$ for $i \in \{0, 1\}$. Then $(V_i, C_i, v_i)$ are order unit spaces such that $C = C_0 + C_1$ and $v = v_0 + v_1$.
Moreover, for $x = x_0 + x_1$ and $y = y_0 + y_1$ with $x_0,y_0 \in C_0$ and $x_1,y_1 \in C_1$ we have
\begin{equation}\label{dT01}
d_T(x_0+x_1, y_0+y_1) = \max\{d_T(x_0, y_0), d_T(x_1, y_1)\}.
\end{equation}
%Let $(V, C, v)$ and $(W, D, w)$ be order unit spaces. Suppose that $V = V_1 \oplus V_2$ is the order direct sum of order unit spaces $(V_i, C_i, v_i)$ for $i \in \{0,1\}$, 
\ind Now let $(W, D, w)$ be a second order unit space which also is an order direct sum $W = W_0 \oplus W_1$ of order unit spaces $(W_i, D_i, w_i)$ for $i \in \{0,1\}$. Let $\Phi_0\colon C_0 \to D_0$ be a gauge-preserving bijection and $\Phi_1\colon C_1 \to D_1$ be a gauge-reversing bijection. Then the map $\Phi \colon C \to D$ defined for $x_i \in C_i$ by
\begin{equation}
\Phi(x_0 + x_1) = \Phi_0(x_0) + \Phi_1(x_1)
\end{equation}
is a Thompson isometry. We will show in \Cref{dTIsowhat} that each bijective Thompson isometry arises in this way, by considering the induced bijection on singleton Busemann points, which we now define and describe.

\begin{definition} Let $(V, C, v)$ be an order unit space.
\begin{enumerate}[label={\upshape(\arabic*)}]
\item We say that a function $\xi \colon C \to \R_{>0}$ is a \emph{Busemann point} of $(C, e_T, v)$ if there exists an almost geodesic net $(x_\alpha)_\alpha$ in $(C, d_T)$ such that for all $y\in C$ one has
\begin{equation}
    \xi(y) = \lim_\alpha e_T(y, x_\alpha)e_T(v, x_\alpha)^{-1}.
\end{equation}
\item We say that $\xi$ is a \emph{singleton Busemann point} if for every other Busemann point $\xi'\neq \xi$ one has $\sup_{y \in C} |\log \xi(y) - \log \xi'(y)|= \infty$. The set of singleton Busemann points is denoted $B_s(C)$.
\end{enumerate}
\end{definition}

The Busemann points of Thompson's metric on the open cone of a complete order unit space have been determined in \cite{WalshID}. We shall have need only to consider singleton Busemann points.
For this purpose, it is convenient to introduce some notation.\\
\ind For  $a\in R(C)$, $f\in F(C)$ we define $\zeta_a, \eta_f\colon C \to \R_{>0}$ by 
\begin{equation}
\zeta_a(x)=M(a/x), \quad \eta_f(x)=M(x/f).
\end{equation}
We call $a\in C_{usc} \setminus \{0\}$ an \emph{extremal vector} of $C_{usc}$ if $\{b\in C_{usc}: 0\le b \le a\} = \{\lambda a: \lambda \in [0,1]\}$. The set of extremal vectors $a$ of $C_{usc}$ which are normalized so that $M(a/v)=1$ is denoted
\begin{equation}
    R_e(C) := \{a \in R(C): a \text{ is an extremal vector of }C_{usc}\}.
\end{equation}
Recall that $K$ denotes the state space of $(V, C, v)$ and $\partial_e K$ its set of extreme points.

\begin{lemma}\label{eTs} Let $(V, C, v)$ be a complete order unit space with state space $K$. Then we have
\begin{equation}
    B_s(C) = \{\zeta_a\colon a \in R_e(C)\} \cup \{\psi|_C: \psi \in \partial_e K\}.
\end{equation}
\end{lemma}
\begin{proof}
Let $\xi$ be a singleton Busemann point of $(C, e_T)$. According to \cite[Thm. 6.3, Thm. 7.1, Cor. 10.3]{WalshID} we have either $\xi = \zeta_a$ for some $a\in R(C)$ or $\xi = \eta_f$ for some $f\in F(C)$.\\
\ind Suppose first that $\xi = \eta_f$ for some $f\in F(C)$. It is shown in \cite[Cor. 7.4, Prop. 10.2]{WalshID} that $\eta_f$ is a singleton Busemann point of $(C, e_T)$ if and only if $f = I^{\infty}_\psi$ for some $\psi \in \partial_e K$.\\ 
\ind Suppose then that $\xi = \zeta_a$. According to \cite[Cor. 5.2, Prop. 10.2]{WalshID}, we have that $\zeta_a$ is a singleton Busemann point of $(C, e_T)$ if and only if there does not exist $b \in R(C) \setminus \{a\}$ with $M(a/b), M(b/a)<\infty$.\\
\ind Suppose that $a$ is an extremal vector of $C_{usc}$, so $b\in C_{usc}$ and $M(b/a)<\infty$ imply $b=\lambda a$ for some $\lambda > 0$. Since $M(b/v)=M(a/v)=1$ it follows that $a=b$, hence $\zeta_a$ is a singleton Busemann point.\\
\ind Conversely, suppose that $a$ is not an extremal vector of $C_{usc}$. Let $b_0 \in C_{usc}$ with $M(b_0/a) < \infty$ but $b_0$ is not a multiple of $a$. Let $b$ be the positive multiple of $a+b_0$ such that $M(b/v)=1$. Since $a\in R(C)$, by the definition of $R(C)$ we have $a\not \in C$. Hence, either $a$ is upper semi-continuous but not continuous, or $a$ is continuous and there is $\phi \in K$ with $a(\phi)=0$. In the former case, since $b_0$ is upper semi-continuous, we find that $b$ is not continuous. In the latter case, since $M(b_0/a)<\infty$ we have $b_0(\phi)=0$, hence $b(\phi)=0$. In either case, $b\in C_{usc}\setminus C$ with $M(b/v)=1$, that is, $b\in R(C)$. Now it is clear that $M(a/b)M(b/a)<\infty$. Since $b_0$ is not a multiple of $a$, we have $b\neq a$. Therefore, $\zeta_a$ is not a singleton Busemann point.
\end{proof}

\begin{lemma}\label{dTs01} Let $(V, C, v)$ be the order direct sum $V = V_0 \oplus V_1$ of order unit spaces $(V_0, C_0, v_0)$ and $(V_1, C_1, v_1)$. Let $P_i \colon V \to V_i$ be the corresponding positive projections for $i \in \{0,1\}$. Then we have
\begin{equation}
    B_s(C) = \{\xi_0 \circ P_0|_C: \xi_0 \in B_s(C_0)\} \sqcup \{\xi_1 \circ P_1|_C: \xi_1 \in B_s(C_1)\}.
\end{equation}
\end{lemma}
\begin{proof}
We have seen above that $(C, d_T)$ is the $\ell_{\infty}$-product of the metric spaces $(C_0, d_T)$ and $(C_1, d_T)$. The singleton Busemann points of arbitrary $\ell_{\infty}$-products have been characterized in \cite[Cor. 8.5]{WalshID}. The present lemma is merely a reformulation of this corollary in the multiplicative language. %Alternatively, this may be verified directly from
%one may verify that $D_{\usc} = (D_0)_{\usc} \times (D_1)_{\usc}$ implies $R_e(D) = R_e(D_0) \sqcup R_e(D_1)$, and that the state space of $(V, C, v)$ is the direct convex sum of 
\end{proof}

We now characterize the surjective Thompson isometries between the open cones of order unit spaces. The proof is an adaptation of the proof in \cite[Sect. 10]{Walsh_2017} to the infinite-dimensional setting. We mention that the surjective Thompson isometries between cones of positive invertible elements in C*-algebras have been classified in \cite[Thm. 9]{HatMol} in algebraic terms. Standard results on JB-algebras imply the equivalence of their algebraic description to our order-theoretic description.

\begin{theorem}\label{dTIsowhat}
Let $(V, C, v)$ and $(W, D, w)$ be order unit spaces and let $\Phi\colon C \to D$ be a bijective Thompson isometry. Then there uniquely exist order direct sum decompositions $V = V_0 \oplus V_1$ and $W = W_0 \oplus W_1$, a gauge-preserving bijection $\Phi_0\colon C_0 \to D_0$  and a gauge-reversing bijection $\Phi_1\colon C_1 \to D_1$ such that $\Phi(x_0 + x_1) = \Phi_0(x_0)+\Phi_1(x_1)$ for all $x_0\in C_0$ and $x_1 \in C_1$.
\end{theorem}

\begin{proof}
We first prove the theorem under the additional assumption that $V$ and $W$ are complete. Let $K$ and $L$ be the state spaces of $V$ resp.\ $W$. By selecting different order units if necessary, we may assume that $\Phi(v) = w$.\\
\ind Since $\Phi$ preserves the detour distance, it induces a bijection $\Phi\colon B_s(C) \to B_s(D)$ between the sets of singleton Busemann points of $(C, e_T, v)$ and $(D, e_T, w)$. There exist disjoint unions $R_e(C) = R^0_e(C) \sqcup R^1_e(C)$ and $\partial_e K = \partial^0_eK \sqcup \partial^1_eK$, and similarly for $R_e(D)$ and $\partial_e L$, such that the bijection $\Phi\colon B_s(C) \to B_s(D)$ is described by the following diagram: 
\[
\begin{tikzcd}[column sep=small, row sep=large]
R^0_e(C) \arrow[d]
  & \sqcup
  & R^1_e(C) \arrow[drr]
  & \sqcup
  & \partial^1_e K \arrow[dll, crossing over]
  & \sqcup
  & \partial^0_e K \arrow[d] \\
R^0_e(D)
  & \sqcup
  & R^1_e(D)
  & \sqcup
  & \partial^1_e L
  & \sqcup
  & \partial^0_e L.
\end{tikzcd}
\]
For each $\lambda > 0$ and $i\in \{0,1\}$ we define the maps $R^\lambda_i \colon C \to C$ by
\begin{align}\label{Rlambda01}
R^\lambda_0(x) &= \lambda^{-1} \Phi^{-1}(\lambda \Phi(x)),\\
R^\lambda_1(x) &= \lambda^{-1} \Phi^{-1}(\lambda^{-1} \Phi(x)). \nonumber
\end{align}
Let $\psi \in \partial^0_eK$ and $\chi \in \partial^1_eK$. Then there exist $\psi' \in \partial^0_e L$ and $d_\chi \in R^1_e(D)$ such that $\psi'(\Phi(x)) = \psi(x)$ and $M(d_\chi/\Phi(x))=\chi(x)$ for all $x \in C$. We find that
\begin{equation}
    \psi(R^\lambda_0(x)) = \lambda^{-1} \psi(\Phi^{-1}(\lambda \Phi(x))) = \lambda^{-1} \psi'(\lambda \Phi(x)) = \psi'(\Phi(x)) = \psi(x)
\end{equation}
and
\begin{equation}
\chi(R^\lambda_0(x)) = \lambda^{-1} \chi(\Phi^{-1}(\lambda \Phi(x))) = \lambda^{-1} M(d_\chi/ (\lambda \Phi(x))) = \lambda^{-2} M(d_\chi / \Phi(x)) = \lambda^{-2} \chi(x).
\end{equation}
Hence for all $\phi \in \partial_e K$ and $x,y\in C$ we have $\phi(x)/\phi(y) = \phi(R^\lambda_0(x))/\phi(R^\lambda_0(y))$. It follows from \Cref{dcK} that $R^\lambda_0\colon C \to C$ is a gauge-preserving bijection, and from \Cref{ThmB} that $R^\lambda_0$ extends to a linear order automorphism of $V$, which we denote by the same symbol.\\
\ind We claim that $(R^\lambda_0)_{\lambda > 0}$ converges as $\lambda \to \infty$ in the $\lVert\cdot\rVert_v$-operator norm. Indeed, for $\lambda, \mu > 0$ and $\phi \in \partial_e K$ we have
$\lVert (R^\lambda_0)^*(\phi) - (R^\mu_0)^*(\phi) \rVert \le |\lambda^{-2} - \mu^{-2}|$. Since $B_{V^*}$ is the weak*-closed convex hull of $\partial_e K \cup -\partial_e K$, it follows that the operator $(R^\lambda_0)^* - (R^\mu_0)^* \colon V^* \to V^*$ has norm at most $|\lambda^{-2} - \mu^{-2}|$, and the same holds for its predual $R^\lambda_0 - R^\mu_0$. Therefore $(R^\lambda_0)_{\lambda>0}$ converges as $\lambda \to \infty$ in operator norm to $P_0\colon V \to V$, say. Since $(R^\lambda_0)(V_+) = V_+$ for all $\lambda > 0$ and $V_+$ is $\lVert\cdot\rVert_v$-closed, it follows that $P_0(V_+) \subset V_+$. Moreover, we have $\psi \circ P_0 = \psi$ for $\psi \in \partial^0_e K$ and $\chi \circ P_0 = 0$ for $\chi \in \partial^1_e K$. It follows that $P_0 = P_0^2$. Since $\partial_e K$ separates points on $V$, we obtain 
\begin{equation}
\ker P_0 = \{x\in V: \psi(x) = 0 \text{ for all }\psi \in \partial_e^0K\}.
\end{equation}
\ind Similarly, we find that $(R^\lambda_1)_{\lambda>0}$ converges as $\lambda \to \infty$ in operator norm to a positive projection $P_1\colon V \to V$ such that $\psi \circ P_1 = 0$ for $\psi \in \partial^0_e K$ and $\chi \circ P_1 = \chi$ for $\chi \in \partial^1_e K$. We see that $\ker P_1 = \{x\in V\colon \chi(x) = 0 \text{ for all }\chi \in \partial_e^1K\}$. Moreover, one checks that $(P_0+P_1)^*(\phi)= \phi$ for all $\phi \in \partial_e K$, from where $P_0 + P_1 = \Id_V$. Set $V_i := P_i[V]$, $C_i := P_i[C]$ and $v_i := P_i(v)$. It follows that $V = V_0 \oplus V_1$ is an order direct sum. Moreover, we have 
\begin{equation}
V_i = \ker P_{1-i} = \{x\in V: \phi(x) = 0 \text{ for all }\phi \in \partial_e^{1-i}K\}.
\end{equation}
\ind We now repeat the above construction for the bijective $e_T$-isometry $\Phi^{-1}$ to obtain an order direct sum $W = W_0 \oplus W_1$ of order unit spaces $(W_i, D_i, w_i)$. Let $Q_i\colon W \to W_i$ be the corresponding positive projections. Analogously, we have
\begin{equation}
    W_i = \{x\in W: \sigma(x) = 0 \text{ for all }\sigma \in \partial_e^{1-i}L\}.
\end{equation}
\ind Let $x,y \in C$. We claim that $P_0(x)=P_0(y)$ if and only if $Q_0(\Phi(x))=Q_0(\Phi(y))$. Indeed, we have
\begin{equation}
    P_0(x) = P_0(y) \iff x - y \in \ker P_0 \iff \psi(x) = \psi(y) \text{ for all } \psi \in \partial_e^0 K.
\end{equation}
Similar equivalences hold for $Q_0(\Phi(x))$ and $Q_0(\Phi(y))$. Since $\Phi$ induces a bijection between $\partial_e^0K$ and $\partial_e^0L$, the claim follows (cf.\ \cite[Lemma 10.4]{Walsh_2017}).\\
\ind Recall next from \Cref{dTs01} that each singleton Busemann point of $(C, e_T)$ factors via either $P_0$ or $P_1$, and similarly that there exists a bijection between $B_s(D)$ and $B_s(D_0) \sqcup B_s(D_1)$. It follows that $\Phi\colon B_s(C) \to B_s(D)$ maps $\{\xi_0 \circ P_0|_C: \xi_0 \in B_s(C_0)\}$ onto $\{\xi_0 \circ Q_0|_D: \xi_0 \in B_s(D_0)\}$, and consequently also preserves their respective complements $\{\xi_1 \circ P_1|_C: \xi_1 \in B_s(C_1)\}$ and $\{\xi_1 \circ Q_1|_D: \xi_1 \in B_s(D_1)\}$ (cf.\ \cite[Lemma 10.5]{Walsh_2017}).\\
\ind Let $x,y \in C$. We claim that $P_1(x)=P_1(y)$ if and only if $Q_1(\Phi(x))=Q_1(\Phi(y))$.
Indeed, we have
\begin{align*}
P_1(x) = P_1(y) &\iff \xi_1(P_1(x)) = \xi_1(P_1(y)) \text{ for all }\xi_1 \in B_s(C_1)\\
&\iff \xi(x) = \xi(y) \text{ for all } \xi \in \{\xi_1\circ P_1|_C: \xi_1 \in B_s(C_1)\}.
\end{align*}
The analogous equivalence holds for $\Phi(x)$ and $\Phi(y)$. The claim now follows from the fact, established in the previous paragraph, that $\Phi$ preserves the quantified subsets of Busemann points (cf.\ \cite[Lemma 10.6]{Walsh_2017}).\\
\ind Because we have shown for $i\in \{0,1\}$ that $x,y\in C$ satisfy $P_i(x)=P_i(y)$ if and only if $Q_i(\Phi(x))=Q_i(\Phi(y))$, there exist bijections $\Phi_i \colon C_i \to D_i$ such that $\Phi(x_0+x_1)=\Phi_0(x_0)+\Phi_1(x_1)$ for all $x_i \in C_i$.\\
\ind Let us show that $\Phi_0$ and $\Phi_1$ are $d_T$-isometries. Let $z_1 \in C_1$ be arbitrary and identify $C_0$ with the slice $C_0 \times \{z_1\} \subset C$. Then we have a commutative diagram
\[
\begin{tikzcd}[row sep=large]
C_0 \arrow[d, "\Phi_0"'] \arrow[r, phantom, "\cong"]
  & C_0 \times \{z_1\} \arrow[d, "\Phi"] \\
D_0 \arrow[r, phantom, "\cong"]
  & D_0 \times \{\Phi_1(z_1)\}.
\end{tikzcd}
\]
The horizontal arrows and the right arrow are isometries, hence the left arrow $\Phi_0$ is an isometry. Similarly one sees that $\Phi_1$ is an isometry.\\
\ind We now show that $\Phi_0$ is homogeneous of degree $1$. Indeed, for $\mu > 0$ and $x\in C$ we have
\begin{align*}
Q_0(\Phi(\mu x)) &= \lim_{\lambda \to \infty} \lambda^{-1}\Phi(\lambda \Phi^{-1}(\Phi(\mu x)))\\
&= \mu \cdot \lim_{\lambda \to \infty} (\lambda\mu)^{-1}\Phi(\lambda\mu x)\\
&= \mu \cdot \lim_{\lambda \to \infty} \lambda^{-1}\Phi(\lambda \Phi^{-1}(\Phi(x))) = \mu Q_0(\Phi(x)).
\end{align*}
Since $Q_0 \circ \Phi = \Phi_0 \circ P_0$ and $C_0 = P_0[C]$, it follows that $\Phi_0$ is homogeneous of degree $1$. Similarly, one shows that $\Phi_1$ is homogeneous of degree $-1$.\\
\ind Since $\Phi_0\colon C_0 \to D_0$ and $\Phi_1 \colon C_1 \to D_1$ are bijective $d_T$-isometries which are homogeneous of degree $1$ resp. of degree $-1$, we may cite \cite[Prop. 7.2 and Prop. 7.3]{NollSch77} to conclude that $\Phi_0$ is gauge-preserving and that $\Phi_1$ is gauge-reversing. This proves the theorem in case $V$ and $W$ are complete.\\
\ind Now let $(V, C, v)$ and $(W, D, w)$ be not necessarily complete order unit spaces and let $\Phi \colon C \to D$ be a bijective Thompson isometry. Let $(\hat{V}, \hat{C}, v)$ and $(\hat{W}, \hat{D}, w)$ be the respective completions. It is shown in \cite[Lemma 5.37]{OCJB} that $(\hat{C}, d_T)$ is the completion of $(C, d_T)$. It follows that there exists a bijective Thompson isometry $\hat{\Phi}\colon\hat{C} \to \hat{D}$ extending $\Phi$. In the preceding part of the proof, we have constructed complementary positive idempotent linear maps $P_i\colon \hat{V} \to \hat{V}$ and $Q_i\colon \hat{W} \to \hat{W}$, as well as a gauge-preserving bijection $\hat{\Phi}_0 \colon P_0(\hat{C}) \to Q_0(\hat{D})$ and a gauge-reversing bijection $\hat{\Phi}_1\colon P_1(\hat{C}) \to Q_1(\hat{D})$ such that $\hat{\Phi}(x)=\hat{\Phi}_0(P_0(x))+\hat{\Phi}_1(P_1(x))$ for each $x\in \hat{C}$.\\
\ind We will show that $P_i[V] \subset V$ and $Q_i[W] \subset W$. Let $x = x_0 + x_1 \in C$ with $x_i = P_i(x) \in P_i(\hat{C})$. Let $y = \Phi(x) \in D$ and $y_i = \hat{\Phi}_i(x_i) \in Q_i(\hat{D})$, so that $y = \Phi(x) = \hat{\Phi}_0(x_0) + \hat{\Phi}_1(x_1) = y_0 + y_1$. Choose some $\lambda > 1$ and  use the fact that $\hat{\Phi}_i$ is homogeneous of degree $(-1)^i$ to calculate
\begin{equation}
R^\lambda_0(x) = \lambda^{-1}\Phi^{-1}(\lambda y) = \lambda^{-1} (\hat{\Phi}_0^{-1}(\lambda y_0) + \hat{\Phi}_1^{-1}(\lambda y_1)) = x_0 + \lambda^{-2}x_1.
\end{equation}
Since $R^\lambda_0(C)=C$, it follows that $\{x_0, x_1\} \subset \spn \{x, R^\lambda_0(x)\} \subset V$. Since $V = C - C$, we conclude that $P_i[V] \subset V$. Similarly, one shows that $Q_i[W] \subset W$.\\
\ind Let $V_i := P_i[V]$ and $W_i := Q_i[W]$. We see that $V = V_0 \oplus V_1$ and $W = W_0 \oplus W_1$ are order direct sum decompositions. Let $C_i := P_i[C]$ and $D_i = Q_i[D]$. We find that $C = C_0 + C_1$ and $D = D_0 + D_1$. Since also $\hat{\Phi}[C]=\Phi[C]=D$, it follows that $\hat{\Phi}_i[C_i] \subset D_i$. Hence we may define $\Phi_i := \hat{\Phi}_i|_{C_i}\colon C_i \to D_i.$ Then $\Phi_0$ and $\Phi_1$ are gauge-preserving resp.\ gauge-reversing bijections such that $\Phi(x)=\Phi_0(P_0(x))+\Phi_1(P_1(x))$ for all $x \in C$.\\
\ind To show the uniqueness assertion, suppose $V = V_0 \oplus V_1$ and $W = W_0 \oplus W_1$ are order direct sums and $\Phi_0$ and $\Phi_1$ are maps as above. With the notation of \eqref{Rlambda01}, the band projections $P_i\colon V \to V_i$ are determined by $P_i(x) = \lim_{\lambda \to \infty} R^\lambda_i(x)$ for $x\in C$, hence $V_i = P_i[V]$ is uniquely determined by $\Phi$. The same argument applied to $\Phi^{-1}$ shows that $W_0$ and $W_1$ are also uniquely determined.
\end{proof}
%The theorem is shown in \cite{Walsh18}[Theorem 1.5] under the assumption that $V$ be finite-dimensional. This assumption may be lifted by making some minor technical adjustments. We will now briefly indicate the necessary modifications, assuming the reader to be familiar with the contents of [ibidem, §10].\\

\section{The isometry group of Thompson's metric}\label{groupSec}
In this section, we will study the isometry group of Thompson's metric for a complete order unit space $(V, C, v)$, and relate it to the group of linear order automorphisms of $V$. For this purpose, we study the \emph{JB-projection bands} of $V$, i.e.\ projection bands $E$ in $V$ having a compatible JB-algebra structure.\\
\ind After some preliminary results, we prove in \Cref{JProjBand} that the set of JB-projection bands $\JBands(V)$ is an ideal in the Boolean algebra of all projection bands of $V$. For monotone complete $V$, we show in \Cref{mcpid} that $\JBands(V)$ is a principal ideal, i.e.\ there exists a unique largest JB-projection band of $V$. However, \Cref{YExa} shows this is not true for general $V$. Note that $\JBands(V)$, being an ideal in a Boolean algebra, has a structure of elementary abelian $2$-group. We show in \Cref{dsp} that $\Aut(C, d_T)$ is directly spanned by the group of linear order automorphisms $\Aut(V, C)$ and an elementary abelian $2$-group $J_v$ isomorphic to $\JBands(V)$. For each order direct sum decomposition $V = E \oplus E^{\perp}$ with $E \in \JBands(V)$, the product of the inversion in $E^{\circ}_+$ and the identity on $(E^{\perp})^{\circ}_+$ contributes an element $\rho_E$ of $J_v$. Our final result \Cref{ses} describes the isotropy group $\Aut(C, d_T, v)$ for Thompson's metric at a point, without loss of generality $v$, as a split extension of $\Aut(V, C, x)$ by $\JBands(V)$, split by the restriction map $\Aut(V, C, x) \to \Aut(C, d_T, x)$, $T \mapsto T|_C$.

\ind The following theorem was shown by J. Gl\"uck in the more general setting of pre-Riesz spaces. First some terminology. An ordered vector space $Y$ is called \emph{monotone complete} if each non-empty upwards directed subset of $Y$ which is bounded above has a supremum. Given complementary projection bands $Y := E \oplus E^{\perp}$, we denote by $\pi_E\colon Y \to E$ the \emph{band projection} onto $E$ with $\ker \pi_E = E^{\perp}$.

\begin{theorem}\label{GlueckThm}
Let $(V, C, v)$ be an order unit space. Let $\PrBands(V)$ be the set of projection bands in $V$ ordered by inclusion. Then $\PrBands(V)$ is a Boolean algebra, and the infimum and supremum of two projection bands $E, F \subset V$ are given by
\begin{equation}
    E \wedge F = E \cap F, \quad E \vee F = E + F.
\end{equation}
Moreover, any two band projections commute.
If $V$ is monotone complete, then $\PrBands(V)$ is a complete Boolean algebra and for each non-empty $\Ec \subset \PrBands(V)$ and $x\in V_+$ we have
\begin{equation}\label{piSup}
    \pi_{\sup \Ec}(x) = \sup_{E \in \Ec} \pi_E(x).
\end{equation}
\end{theorem}
\begin{proof}
Excepting the final statement, these results are shown in \cite[Thm. 3.8]{GlueckBand} for pre-Riesz spaces, which include (Archimedean) order unit spaces. Now assume that $V$ is monotone complete. It is shown in \cite[Thm. 3.13]{GlueckBand} that for each non-empty $\Fc \subset \PrBands(V)$ and $x\in V_+$ one has
\begin{equation}
    \pi_{\inf \Fc}(x) = \inf_{F \in \Fc}\pi_F(x).
\end{equation}
Taking $\Fc = \{E^\perp: E \in \Ec\}$ and noting that $\pi_{E^\perp}=\Id_V - \pi_E$ and $\sup \Ec = (\inf \Fc)^\perp$, we find for $x\in V_+$ that
$$x- \pi_{\sup \Ec}(x) = \pi_{(\sup \Ec)^\perp}(x) = \pi_{\inf \Fc}(x) = \inf_{F\in \Fc} \pi_F (x) = \inf_{E\in \Ec} (x - \pi_E(x)) = x - \sup_{E\in \Ec} \pi_{E}(x),$$
from where \eqref{piSup} follows.
\end{proof}

\begin{corollary}\label{osumc}
Let $(V, C, v)$ be an order unit space admitting two order direct sum decompositions $V = V_0 \oplus V_1$ and $V = V'_0 \oplus V'_1$. Then they have a common refinement, given by the order direct sum decomposition
\begin{equation}\label{00011011}
V = (V_0 \cap V'_0) \oplus    (V_0 \cap V'_1)\oplus    (V_1 \cap V'_0)\oplus    (V_1 \cap V'_1).    
\end{equation}
\end{corollary}
\begin{proof}
The decomposition is immediate from the fact that $\pi_{V_0}$ and $\pi_{V'_0}$ commute.
\end{proof}

For the remainder of this section, we assume that $(V, C, v)$ is a \emph{complete} order unit space. Note that each projection band of $V$ is then also norm complete.

\begin{definition}\label{JPBDef}
A \emph{JB-projection band} in $V$ is a projection band $E$ which is order isomorphic to a JB-algebra, equivalently, for which $E^{\circ}_+$ admits a gauge-reversing bijection. We let $j_E \in \Aut(E^\circ_+, d_T)$ be the inversion map of the unique JB-algebra structure on $E$ for which $\pi_E(v) \in E^{\circ}_+$ is the identity. We also write $\rho_E = \Id_{(E^\perp)^{\circ}_+} \times j_E \in \Aut(V^\circ_+, d_T)$, where $E^\perp$ is the complementary projection band.
\end{definition}

Recall that a non-empty subset $I$ of a Boolean algebra $B$ is called an \emph{ideal} if for all $x,y\in I$ and $z\in B$ with $z\le x$ one has $x \vee y \in I$ and $z\in I$. A \emph{principal ideal} in $B$ is an ideal of the shape $I_x := \{y \in B: y \le x\}$ for some $x\in B$. We also write $x \boxplus y = (x \wedge y^{\perp}) \vee (y \wedge x^{\perp})$ for the addition in the corresponding Boolean ring. We remark that $(B, \boxplus)$ is an elementary abelian $2$-group containing $I$ as a subgroup.\\
\ind In the particular case that $B := \PrBands(V)$ is the Boolean algebra of projection bands in an order unit space $V$, we have $\pi_{E \boxplus F} = (\pi_E - \pi_F)^2$ for all projection bands $E,F\subset V$. Moreover, $E + F = (E \boxplus F) \oplus (E \cap F)$. In particular, if $E\cap F = \{0\}$, then $E \boxplus F = E \oplus F$. The reader will now understand our use of the symbol $\boxplus$ rather than $\oplus$, which is more customary in the literature on Boolean algebras.

\begin{lemma}\label{PZPZPZ}
Let $A$ be a unital JB-algebra and let $\Pc(Z(A))$ be the set of central projections in $A$. %Since $Z(A)$ is an associative commutative rings, it set of idempotents $\Pc(Z(A))$ is an abelian group under the operation $p \oplus q := (p-q)^2$.
The map
$\Pc(Z(A)) \to \PrBands(A)$, $p \mapsto U_p[A]$ is an isomorphism of Boolean algebras. Moreover, each projection band in $A$ is a unital JB-subalgebra and an ideal in $A$.
\end{lemma}
\begin{proof}
An operator $T\colon A \to A$ is called \emph{central} if there exists $\lambda > 0$ such that $-\lambda \Id_A \le T \le \lambda \Id_A$. It is shown in \cite[Thm. 8.12]{KaRovG} that the $\R$-subalgebra of $\Lc(A)$ consisting of all central operators on $A$ is isomorphic to $Z(A)$. Since each band projection is central, it follows that $\Pc(Z(A))$ is isomorphic to the Boolean algebra of band projections, which is identified with $\PrBands(A)$.\\
\ind Let $E$ be a projection band in $A$. Then there exists a central projection $p$ in $A$ with $E = U_p[A]$. Consequently, $E$ is a unital JB-subalgebra of $A$ with identity element $p$ (cf. \cite[Prop. 1.43]{AS03}). Since $p$ is central, the operator $U_p$ commutes with all multiplication operators $T_x\colon y \mapsto x \circ y$ in $A$, so $T_x[U_p[A]]\subset U_p[A]$, hence $U_p[A]$ is an ideal.
\end{proof}

\begin{proposition}\label{JProjBand}
The set of JB-projection bands $\JBands(V)$ in $V$ is an ideal in $\PrBands(V)$ and the map
\begin{equation}
    (\JBands(V), \boxplus) \to (\Aut(C, d_T, v), \circ), E \mapsto \rho_E
\end{equation}
is an injective group homomorphism. Its image $J_v$ is an elementary abelian $2$-group.
\end{proposition}
\begin{proof}
Let $E_0 \in \PrBands(V)$ and $E \in \JBands(V)$ satisfy $E_0\le E$. Write $E = E_0 \oplus E_1$, where $E_0$, $E_1$ are projection bands in $E$. It follows from \Cref{PZPZPZ} applied to $A = E$ that $E_0$ and $E_1$ are unital JB-subalgebras of $A$, and that for $x_i \in (E_i)^{\circ}_+$ we have
\begin{equation}\label{tyujE01}
j_E(x_0 + x_1) = j_{E_0}(x_0) + j_{E_1}(x_1).
\end{equation}
We conclude that $E_0 \in \JBands(V)$.\\
\ind Now let $E_1, F_1 \in \JBands(V)$. Let $E_0, F_0 \in \PrBands(V)$ be the respective complements such that $V = E_0 \oplus E_1$ and $V = F_0 \oplus F_1$. Set $V_{ij} = E_i \cap F_j$, and note that by \Cref{osumc}
\begin{equation*}
    V = V_{00} \oplus V_{01} \oplus V_{10} \oplus V_{11}.
\end{equation*}
Since $V_{01} \le F_1$ and $V_{10} \le E_1$, by the previous paragraph $V_{01}$ and $V_{10}$ are JB-projection bands, hence their direct sum $E_1 \boxplus F_1 = V_{01} \oplus V_{10}$ is also a JB-projection band.\\
\ind Since $\rho_{E_1}=\Id_{(E_0)^{\circ}_+} \times j_{E_1}$ relative to $V=E_0 \oplus E_1$, \eqref{tyujE01} gives for all $x_{ij} \in (V_{ij})^{\circ}_+$ that
\begin{equation*}
\rho_{E_1}(x_{00}+x_{01}+x_{10}+x_{11}) = x_{00}+x_{01} + j_{E_1}(x_{10}+x_{11}) =
x_{00}+x_{01} + j_{V_{10}}(x_{10})+j_{V_{11}}(x_{11}).
\end{equation*}
Similarly, we find that
\begin{equation*}
\rho_{F_1}(x_{00}+x_{01}+x_{10}+x_{11}) = x_{00}+x_{10} + j_{F_1}(x_{01}+x_{11}) =
x_{00}+j_{V_{01}}(x_{01}) + x_{10}+j_{V_{11}}(x_{11}).
\end{equation*}
Finally, since $E_1 \boxplus F_1 = V_{01} \oplus V_{10}$, we see that
\begin{equation*}
\rho_{E_1 \boxplus F_1}(x_{00}+x_{01}+x_{10}+x_{11}) =
    x_{00}+j_{V_{01}}(x_{01})+j_{V_{10}}(x_{10})+x_{11}.    
\end{equation*}
We conclude that
\begin{align*}
    (\rho_{E_1} \circ \rho_{F_1})(x_{00}+x_{01}+x_{10}+x_{11}) &= x_{00}+j_{V_{01}}(x_{01})+j_{V_{10}}(x_{10})+x_{11} \\
    %= (\rho_{F_1} \circ \rho_{E_1})(x_{00}+x_{01}+x_{10}+x_{11}) &=
    &= (\rho_{E_1 \boxplus F_1})(x_{00}+x_{01}+x_{10}+x_{11}).
\end{align*}
This proves that 
\begin{equation}\label{boxproved}
\rho_{E_1} \circ \rho_{F_1} = \rho_{E_1 \boxplus F_1}, % = \rho_{F_1} \circ \rho_{E_1},
\end{equation}
hence the map $E \to \rho_E$ is a group homomorphism. Injectivity is clear. Since $(\JBands(V), \boxplus)$ is an elementary abelian $2$-group, the same holds for any quotient group. Since $E_1 + F_1 = V_{01} \oplus V_{10} \oplus V_{11}$ is the direct sum of three JB-projection bands, it follows that $E_1 \vee F_1 \in \JBands(V)$. This shows that $\JBands(V)$ is an ideal in $\PrBands(V)$.
\end{proof}

It is natural to ask if the ideal $\JBands(V)$ is principal, i.e.\ if there exists a largest JB-projection band in $V$. The following example shows this is not the case.

\begin{example}\label{YExa}
Inside the lattice $\R^4$, there is a directed hyperplane $$Y = \{(y_0, y_1, y_2, y_3): y_0+y_3=y_1+y_2\},$$ whose positive cone $Y_+ = \R^4_+ \cap Y$ is spanned by four extremal rays. We consider the topological space $S := \{0\} \cup \{\frac{1}{n}: n \in \Z_{\neq 0}\}$ and let
\begin{equation}
V := \{f\colon S \to \R^4 \text{ continuous}: f(t) \in Y\text{ for all } t < 0\}
\end{equation}
with the induced ordering from $C(S, \R^4)$. Define $v\in V$ by $v(t)=(1,1,1,1)$ for all $t\in S$. Then $V$ is a complete order unit space with order unit $v$.\\ \ind For each $n\in \Z_{\ge 1}$, the set $E_n := \{f\in V: f(t)=0 \text{ for }t<\frac{1}{n}\}$ is a JB-projection band, because $E_n$ is the $n$-fold direct sum of $\R^4$. Now suppose that $E$ is a JB-projection band in $V$. We will prove that $E\subset E_m$ for some $m>0$. Suppose there exists $n < 0$ and $f\in E$ such that $f(\frac{1}{n})\neq 0_Y$; since $E$ is spanned by $E_+$ we may suppose that $f(\frac{1}{n}) \in Y_+ \setminus \{0\}$. We consider 
\begin{equation*}
E' := \{f\in V: f(t)=0 \text{ for all }t\in S \setminus \{\tfrac{1}{n}\}\},\end{equation*} which is a projection band in $V$ isomorphic to $Y$. Note that the element $f' \in E'$ such that $f'(1/n)=f(1/n)$ belongs to $E$, hence $E\cap E'\neq \{0\}$. Since $Y$ has no non-trivial projection bands \cite[Ex. 3.4(a)]{GlueckBand}, it follows that $E' \subset E$ and then by \Cref{JProjBand} that $E'$ is a JB-projection band. But the four-ray cone $Y_+$ does not admit a JB-algebra structure, because each three-dimensional JB-algebra is isomorphic to $\R^3$ or a spin factor \cite[Prop. III.4.4 and Thm. V.3.7]{FaKor}. This contradiction proves that $f(t)=0$ for all $f\in E$ and $t < 0$; because $f$ is continuous we have $f(t)=0$ for all $t\le 0$, as desired.\\
\ind It follows that $\pi_{E^\perp}(v)(0)=(1,1,1,1)$. By continuity, there is $m>0$ such that $\pi_{E^\perp}(v)(t)\in \R^4_{>0}$ for all $0<t<\frac{1}{m}$. Then for $f\in E$ we have $f(t)=0$ for all $0<t<\frac{1}{m}$, which we previously showed for $t\le 0$. We conclude that $E \subset E_m$. Since the totally ordered set $(\{E_m: m > 0\}, \subset) \cong (\Z_{>0}, \le)$ does not have a greatest element, it follows that the ideal of JB-projection bands in $V$ does not have a greatest element. 
\end{example}

However, if $V$ is monotone complete (e.g. a Banach dual space), then $\JBands(V)$ has a greatest element.

\begin{proposition}\label{mcpid}
Let $(V, C, v)$ be a monotone complete order unit space. Then $\JBands(V)$ is a principal ideal in $\PrBands(V)$, i.e.\ $V$ has a (unique) largest JB-projection band.
\end{proposition}
\begin{proof}
According to \Cref{GlueckThm}, the Boolean algebra $\PrBands(V)$ is complete, so its ideal $\JBands(V)$ has a least upper bound $E_0 := \sup \JBands(V)$ and furthermore, for each $x\in V_+$ we have $\pi_{E_0}(x) = \sup_{E\in \JBands(V)} \pi_E(x)$. It follows that for $x,y \in E_0$ one has 
\begin{equation}\label{piEdet}
x\le y \iff \pi_E(x) \le \pi_E(y)\text{ for all }E \in \JBands(V).
\end{equation}
In particular, $\pi_E(x)=0$ for all $E\in \JBands(V)$ only if $x=0$.\\
\ind Set $v_0 := \pi_{E_0}(v)$. Let $x\in (E_0)^{\circ}_+$, so that $\lambda^{-1}v_0 \le x \le \lambda v_0$ for some $\lambda > 0$. We claim that the set $$D_x := \{j_E(\pi_E(x)): E \in \JBands(V)\}$$ has a supremum in $V$. For each $E \in \JBands(V)$ we have $\lambda^{-1}\pi_E(v) \le \pi_E(x) \le \lambda \pi_E(v)$, hence $\pi_E(x) \in E^\circ_+$. Since $j_E$ is order-reversing, we obtain $\lambda^{-1}\pi_E(v) \le j_E(\pi_E(x)) \le \lambda \pi_E(v) \le \lambda \pi_{E_0}(v).$ Therefore, $\lambda \pi_{E_0}(v)$ is an upper bound of $D_x$. Moreover, since the ideal $\JBands(V)$ is upwards directed, we see by \eqref{tyujE01} that $D_x$ is upwards directed. Since $V$ is monotone complete, we conclude that $D_x$ has a supremum
\begin{equation}
    j_{E_0}(x) := \sup_{E\in \JBands(V)} j_E(\pi_E(x)).
\end{equation}
Moreover, since $j_E(\pi_E(x))\ge \lambda^{-1} \pi_E(v)$ and $\sup \{\pi_E(v): E\in \JBands(V)\} = \pi_{E_0}(v) = v_0$, we obtain $j_{E_0}(x) \ge \lambda^{-1}v_0$ so that $j_{E_0}(x) \in (E_0)^\circ_+$. Therefore $j_{E_0}\colon (E_0)^\circ_+ \to (E_0)^\circ_+$ is a well-defined map.\\
\ind We claim that $\pi_F(j_{E_0}(x))=j_F(\pi_F(x))$ for each $F \in \JBands(V)$. Indeed, for each JB-projection band $E \in \JBands(V)$ containing $F$ we have $\pi_F \circ j_E = j_F \circ \pi_F$ by \eqref{tyujE01}, from where
$$\pi_F(j_{E_0}(x)) = \pi_F ( \sup_{E\supset F} j_E(\pi_E(x))) = \sup_{E\supset F} \pi_F(j_E(\pi_E(x))) = j_F(\pi_F(\pi_E(x)))=j_F(\pi_F(x)),$$
where $E$ ranges over the set of JB-projection bands containing $F$, which is cofinal in $\JBands(V)$.\\
\ind Using \eqref{piEdet} it is now straightforward to deduce that $j_{E_0}\colon (E_0)^\circ_+ \to (E_0)^\circ_+$ is an order anti-isomorphism and is homogeneous of degree $-1$ from the corresponding property of the maps $j_E$ for $E \in \JBands(V)$. We conclude that $E_0$ is a JB-projection band.
% %\sup_{\substack{E \in \JBands(V),\\ E \supset F}}
% It follows from $j_F^2=\Id_{F^\circ_+}$ that
% $\pi_F(j_{E_0}^2(x)) = j_F(\pi_F(j_{E_0}(x)))=j_F^2(\pi_F(x))=\pi_F(x)$.
% Since $\{\pi_F: F \in \JBands(V)\}$ separates points on $E_0$, it follows that $j_{E_0}^2(x)=x$. Using a similar method, one shows that $j_{E_0}$ is homogeneous of degree $-1$ and order-reversing. Therefore, $j_{E_0}$ is a gauge-reversing bijection, from where $E_0 \in \JBands(V)$. We conclude that $\JBands(V)$ is the principal ideal in $\PrBands(V)$ generated by $E_0$.
\end{proof}

We conclude our investigation of $\JBands(V)$ and turn to Thompson isometries. The next proposition shows that each base-point preserving bijective Thompson isometry from or to $(C, v)$ uniquely factors as a unital linear order isomorphism precomposed with (resp.\ followed by) an element of the group $J_v := \{\rho_E: E \in \JBands(V)\}$. In fact, the former assignment yields a functor from the category of base-point preserving bijective Thompson isometries to its (wide) subcategory of base-point preserving gauge-preserving bijections.

\begin{proposition}\label{PhirhoT}
Let $(V, C, v)$ and $(W, D, w)$ be complete order unit spaces and let $\Phi\colon C \to D$ be a bijective Thompson isometry with $\Phi(v)=w$. Then there uniquely exist a JB-projection band $E$ in $V$, a JB-projection band $F$ in $W$ and a linear order isomorphism $t^v_w(\Phi)\colon V \to W$ with $t^v_w(\Phi)(v)=w$ such that
\begin{equation}
\rho_F \circ t^v_w(\Phi) = \Phi = t^v_w(\Phi) \circ \rho_E. 
\end{equation}
We have $t^v_v(\Id_C)=\Id_V$. If $(U, B, u)$ is a third order unit space and $\Phi'\colon B \to C$ a bijective Thompson isometry with $\Phi'(u)=v$ then it holds that
\begin{equation}\label{tFunct}
    t^u_w(\Phi \circ \Phi') = t^v_w(\Phi) \circ t^u_v(\Phi').
\end{equation}
\end{proposition}
\begin{proof}
By \Cref{dTIsowhat} there uniquely exist order direct sum decompositions $V = V_0 \oplus V_1$ and $W = W_0 \oplus W_1$, a gauge-preserving bijection $\Phi_0\colon C_0 \to D_0$ as well as a gauge-reversing bijection $\Phi_1\colon C_1 \to D_1$ such that $\Phi = \Phi_0 \times \Phi_1$. Set $v_i := \pi_{V_i}(v)$ and $w_i := \pi_{W_i}(w)$, and note that $\Phi_i(v_i)=w_i$ for $i\in \{0,1\}$. By \cite[Thm. 5.20]{OCJB}, the gauge-reversing bijection $\Phi_1$ is analytic, so the derivative $D\Phi_1(v_1)\colon V_1 \to W_1$ exists, and $-D\Phi_1(v_1)\colon (V_1, C_1, v_1) \to (W_1, D_1, w_1)$ is an isomorphism of order unit spaces. Furthermore, $j_{V_1} := [-D\Phi_1(v_1)]^{-1} \circ \Phi_1$ is the unique $d_T$-symmetry of $C_1$ at $v_1$. Therefore, $E := V_1$ is a JB-projection band. Since $\Phi_0$ extends to a linear order isomorphism, its derivative at $v_0$ is an isomorphism of order unit spaces $D\Phi_0(v_0)\colon (V_0, C_0, v_0) \to (W_0, D_0, w_0)$. It follows that
\begin{equation}
t^v_w(\Phi) := D\Phi_0(v_0) \times -D\Phi_1(v_1)\colon V_0 \oplus V_1 \to W_0 \oplus W_1
\end{equation}
is an isomorphism of order unit spaces $t^v_w(\Phi)\colon (V, C, v) \to (W, D, w)$. Moreover, because we have $\Phi_0 = D\Phi_0(v_0)|_{C_0}$ and $\Phi_1 = -D\Phi_1(v_1) \circ j_{V_1}$, we obtain
\begin{equation}
\Phi = \Phi_0 \times \Phi_1 = (D\Phi_0(v_0) \times -D\Phi_1(v_1)) \circ (\Id_{C_0} \times j_{V_1}) = t^v_w(\Phi)\circ \rho_{E}.
\end{equation}
It follows from the uniqueness statement in \Cref{dTIsowhat} that the projection band $E$ is uniquely determined by $\Phi$, hence so is $t^v_w(\Phi) = \Phi \circ \rho_E^{-1}$.\\
\ind We now apply the same argument to the bijective $d_T$-isometry $\Phi^{-1}\colon D \to C$ to find a unique projection band $F$ in $W$ and isomorphism of order unit spaces $t^w_v(\Phi^{-1})\colon (W, D, w) \to (V, C, v)$ such that $\Phi^{-1} =  t^w_v(\Phi^{-1}) \circ \rho_F$, where
\begin{equation}
    t^w_v(\Phi^{-1}) = D\Phi^{-1}_0(w_0) \times -D\Phi^{-1}_1(w_1) = t^v_w(\Phi)^{-1}.
\end{equation}
Since $\rho_F = \rho_F^{-1}$, we find that $\Phi = (\Phi^{-1})^{-1} = \rho_F \circ t^v_w(\Phi)$.\\
\ind Set $t :=  t^v_w(\Phi)$ and $t' := t^u_v(\Phi')$, and write $\Phi = t \circ \rho_E$ and $\Phi' = \rho_{F'} \circ t'$ for JB-projection bands $E$ and $F'$ in $V$. Using equation \eqref{boxproved} we find that $\rho_E \circ \rho_{F'} = \rho_{E \boxplus F'}$. Moreover, there exists a JB-projection band $G$ in $U$ such that $\rho_{E \boxplus F'} \circ t' = t' \circ \rho_{G}$. It follows that
\begin{equation}
\Phi \circ \Phi' = (t \circ \rho_E) \circ (\rho_{F'} \circ t') = t \circ \rho_{E \boxplus F'} \circ t' = (t \circ t') \circ \rho_G.
\end{equation}
By the established uniqueness statement, we have that $t^u_w(\Phi \circ \Phi') = t \circ t'$, as desired.
\end{proof}

We now arrive at the main theorems of this section, shedding some light on the structure of the group of Thompson isometries of $C$ and its isotropy subgroups. Recall that in \Cref{JProjBand} we defined the elementary abelian $2$-group
\begin{equation}\label{Jv}
J_v := \{\rho_E: E \in \JBands(V)\} \subset \Aut(C, d_T, v).
\end{equation}

\begin{theorem}\label{dsp} Let $(V, C, v)$ be a complete order unit space. The isometry group $\Aut(C, d_T)$ is directly spanned by the subgroups $J_v$ and $\Aut(V, C)$, that is, there is a bijection
\begin{equation}
    \Aut(V, C) \times J_v \to \Aut(C, d_T), \quad (T, \rho_E) \mapsto T \circ \rho_E.
\end{equation}
\end{theorem}
\begin{proof}
We first prove surjectivity. Let $\Phi\colon C \to C$ be a bijective $d_T$-isometry. \Cref{PhirhoT} gives a factorization $\Phi = t^v_{\Phi(v)}(\Phi) \circ \rho_E$ for a JB-projection band $E$ and $t^v_{\Phi(v)}(\Phi) \in \Aut(V, C)$, as desired.\\
\ind To establish injectivity, it suffices to prove that  $\Aut(V, C) \cap J_v = \{\Id_C\}$. Indeed, if $E$ is a JB-projection band of $V$, then the map $\rho_E = \Id_{E^\perp} \times j_E$ is gauge-preserving only if $E = \{0\}$, that is, only if $\rho_E = \Id_V$.
\end{proof}

The isotropy group $\Aut(C, d_T, v)$ normalizes
$J_v$, which yields the short exact sequence in our final theorem. 

\begin{theorem}\label{ses}
Let $(V, C, v)$ be a complete order unit space. The isotropy group for Thompson's metric at the point $v$ is a canonically split extension of the group of unital linear order automorphisms by an elementary abelian $2$-group, the splitting $\Aut(V, C, v) \to \Aut(C, d_T, v)$ being given by $T \mapsto T|_C$:
\begin{equation}
    0 \to \JBands(V) \hookrightarrow \Aut(C, d_T, v) \stackrel{t^v_v}{\longrightarrow} \Aut(V, C, v) \to 1.
\end{equation}
\end{theorem}
\begin{proof}
Let $\Phi \in \Aut(C, d_T, v)$. By \Cref{dsp} we can write $\Phi = t \circ \rho_E$ for a unique JB-projection band $E$ and $t := t^v_v(\Phi) \in \Aut(V, C)$. Since $v = \Phi(v) = t(\rho_E(v)) = t(v)$, we have in fact that $t \in \Aut(V, C, v)$. It follows from equation \eqref{tFunct} that $t^v_v\colon \Aut(C, d_T, v) \to \Aut(V, C, v)$ is a group homomorphism. Its kernel is the image $J_v = \{\rho_E: E \in \JBands(V)\}$ of the  elementary abelian $2$-group $(\JBands(V), \boxplus)$ under the map $E \mapsto \rho_E$ by \Cref{JProjBand}. Finally, the inclusion map $\Aut(V, C, v) \to \Aut(C, d_T, v)$ is a section of $t^v_v$, since $t^v_v(T|_C)=T$ for each $T\in \Aut(V, C, v)$. It follows that $t^v_v$ is surjective, hence the sequence is exact.
\end{proof}

\section[A Banach--Lie group structure on the Hilbert and Thompson isometry groups]{A Banach--Lie group structure on the Hilbert and\\ Thompson isometry groups}\label{BLSec}

In this section, we endow the groups of Hilbert and Thompson isometries for a complete order unit space $(V, C)$ with the structure of a Banach--Lie group, thus establishing \Cref{IntroThm3}. Our strategy is as follows. First, we prove in \Cref{UpmAut} that the group $\Aut(V, C)$ of linear order automorphisms of $(V, C)$ is a Banach--Lie group. We then define the subgroup $\Aut^1(V, C)$ of projection band preserving automorphisms. We show in \Cref{scosum} that $\Aut^1(V, C)$ is an open subgroup in $\Aut(V, C)$ and hence a Banach--Lie group in its own right. We prove in \Cref{BPBCor} that $\Aut^1(V, C)$ can be seen as a normal subgroup of the group of all Thompson isometries $G := \Aut(C, d_T)$.\\
\ind We will give $G$ the Banach--Lie group structure such that $N := \Aut^1(V, C)$ becomes an open normal subgroup. According to \Cref{GNS}, it suffices to find a set $S \subset G$ such that $G$ is generated by $S$ and conjugation by each $s \in S$ induces a diffeomorphism of $N$. We will show that the set $S := J_v \cup \Aut(V, C)$ fulfills these hypotheses, where $J_v = \{\rho_E: E \in \JBands(V)\}$ is the elementary abelian $2$-group considered in \eqref{Jv} of the preceding section. The main difficulty is showing for each JB-projection band $E$ that conjugation by $\rho_E$ defines a diffeomorphism of $N$, which is resolved in \Cref{LemInt(rho)} using \Cref{Aut01decomp} and \Cref{djpk-1}. Finally, we execute our strategy in \Cref{BLgroupTHM}, which is the main theorem of this section.\\
 % In the extreme case that each Thompson isometry is a gauge-preserving bijection, i.e.\ $\Aut(C, d_T) \cong \Aut(V, C)$, this is not difficult, see \Cref{UpmAut}. In the opposite extreme case, where $C$ is Thompson-symmetric, equivalently, $V$ is order isomorphic to a JB-algebra, this follows from results by . One could hope in general that $C$ would admit an order decomposition $C = C_1 \times C_2$ and combine these two results to endow $\Aut(C, d_T) = \Aut(C_1, d_T) \times \Aut(C_2, d_T)$ with the desired Banach--Lie group structure.
%\ind We remark that in case $V$ has a compatible JB-algebra structure, then $C$ and $\P(C)$ are symmetric Banach manifolds. %Klotz proved in \cite[Thm. 5.22]{Klotz} that the automorphism groups of symmetric Banach manifolds can be endowed with a natural structure of Banach--Lie group structure.
\ind Recall that a (real) Banach--Lie group is a Banach manifold $M$ endowed with a group structure such that the product map $M \times M \to M$ and the inversion map $M \to M$ are analytic, cf. \cite[Sect. 6]{UpmeierSBMF}.\\
\ind Throughout this section, $(V, C, v)$ denotes a complete order unit space. We denote by $\gl(V)$ the Banach--Lie algebra of bounded operators on the Banach space $(V, \lVert \cdot \rVert_v)$. The group $\GL(V)$ of invertible bounded linear operators on $V$ is a Banach--Lie group with Lie algebra $\gl(V)$. Let
\begin{equation}
    \Aut(V, C) = \{g\in \GL(V): g[C] = C\}.
\end{equation}
We say that $X\in \gl(V)$ is an order derivation of $(V, C)$ if $X$ generates a one-parameter subgroup of automorphisms of $C$, and write 
\begin{equation}
    \aut(V, C) := \{X \in \gl(V): \exp(tX) \in \Aut(V, C) \text{ for all } t\in\R\}.
\end{equation}
Then $\aut(V, C)$ is a closed Lie subalgebra of $\gl(V)$, which contains the central element $\Id_V$.

\begin{lemma}\label{UpmAut}
Let $(V, C, v)$ be a complete order unit space. Then there exists a unique structure of Banach--Lie group on $\Aut(V, C)$ such that the exponential map $\exp\colon \aut(V, C) \to \Aut(V, C)$ is a local diffeomorphism at $0$. Moreover, the map $\Aut(V, C) \times C \to C$ is analytic.
\end{lemma}
\begin{proof}
Since $C$ is the interior of its closure $\overline{C} = V_+$, we see that $$\Aut(V, C) = \{g\in \GL(V): g[V_+] \subset V_+\text{ and } g^{-1}[V_+] \subset V_+\}$$ is a closed subgroup of $\GL(V)$. Hence by \cite[Cor. 7.8]{UpmeierSBMF}, there exist a topology and analytic structure on $\Aut(V, C)$ making it into a real Banach--Lie group with Lie algebra $\aut(V, C)$ (see  \cite[p. 387]{UpmeierSBMF}), and the inclusion map $\Aut(V, C) \to \GL(V)$ is analytic. Since the action map $\GL(V) \times V \to V$, $(g, x) \mapsto g(x)$ is analytic, it follows that $\Aut(V, C) \times C \to C$ is analytic.
\end{proof}

We denote by $\Aut^0(V, C)$ the connected component of the identity of the Banach--Lie group $\Aut(V, C)$. We also define another subgroup
\begin{equation}\label{Aut1def}
\Aut^1(V, C) := \{g\in \Aut(V, C): g[E]=E \text{ for each }E \in \PrBands(V)\}
\end{equation}
consisting of all projection band preserving linear order automorphisms of $(V, C)$.

\begin{lemma}\label{scosum}
The group $\Aut^1(V, C)$ contains $\Aut^0(V, C)$.
\end{lemma}
\begin{proof}
Let $V = V_0 \oplus V_1$ be an order direct sum. Let $g\in \Aut(V, C)$. Write $V^g_i = g^{-1}[V_i]$, so that $$V = g^{-1}[V] = g^{-1}[V_0] \oplus g^{-1}[V_1] = V^g_0 \oplus V^g_1.$$ 
\Cref{osumc} yields that the two decompositions have a refinement $V = \bigoplus_{i,j=0}^1 (V_i \cap V^g_j)$ which is also an order direct sum; let $\pi^g_{ij}\colon V \to V_i \cap V^g_j$ be the projection. Since $\pi^g_i := g^{-1}\pi_i g$ is the band projection onto $V_i^g$, we find that $$g^{-1}\pi_0 g - \pi_0 =  \pi^g_0 - \pi_0 = (\pi^g_{00}  + \pi^g_{10}) - (\pi^g_{00}+\pi^g_{01}) = \pi^g_{10} - \pi^g_{01}.$$
If $g$ does not preserve the decomposition $V = V_0 \oplus V_1$, then $\pi^g_{01} \neq 0$ or $\pi^g_{10} \neq 0$ and we have
$$
\lVert g^{-1}\pi_0 gv - \pi_0 v \rVert =  \lVert \pi^g_0v - \pi_0v\rVert = \max \{\lVert\pi^g_{01}v\rVert, \lVert\pi^g_{10}v\rVert\} = 1.$$

\ind Now let $E \in \PrBands(V)$ and define the function $f_E\colon \Aut(V, C) \to \R$ by $$f_E(g) := \lVert g^{-1}\pi_{E}gv-\pi_E v\rVert.$$ We have shown above that $f_E(g)=0$ if $g[E]=E$ and $f_E(g) = 1$ if $g[E] \neq E$. Because the map $\Aut(V, C) \times C \to C$ is analytic, it follows that the function $f_E\colon \Aut(V, C) \to \{0, 1\}$ is continuous. Since $f_E(\Id_V)=0$ and $\Aut^0(V, C)$ is connected, we conclude that \[\Aut^0(V, C) \subset \bigcap_{E\in \PrBands(V)} f_E^{-1}(0) = \Aut^1(V, C). \qedhere\]
% Now suppose that $\gamma \colon \R_+ \to \Aut(V, C)$ is a strongly continuous one-parameter (semi)group. Since $\pi_0$ is bounded and $\lim_{t\to 0} \lVert \gamma(t)x-x \rVert = 0$ for all $x\in V$, we have
% $$\limsup_{t \to 0} \lVert \pi_0 \gamma(t)v - \gamma(t)\pi_0 v \rVert \le \limsup_{t\to 0} \lVert \pi_0(\gamma(t)v-v)\rVert + \lVert \gamma(t)(\pi_0 v)-\pi_0v\rVert \to 0.$$
% It follows that there exists $\delta > 0$ such that the decomposition $V = V_0 \oplus V_1$ is preserved by $\gamma(t)$ for all $|t| < \delta$, hence for all $t$ by the semigroup property $\gamma(s+t)=\gamma(s)\gamma(t)$, 
\end{proof}

\begin{lemma}\label{Aut01decomp}
Let $(V, C)$ be the order direct sum of the order unit spaces $(V_0, C_0)$ and $(V_1, C_1)$, so that $C = C_0 \times C_1$. Then the natural map
\begin{align*}
    \Aut(C_0, d_T) \times \Aut(C_1, d_T) &\to \Aut(C, d_T),\\
    (g_0, g_1) &\mapsto g_0 \times g_1
\end{align*}
restricts to isomorphisms of Banach--Lie groups
\begin{equation}\label{Aut1Iso}
    \Aut^1(V_0, C_0) \times \Aut^1(V_1, C_1) \stackrel{\sim}{\to} \Aut^1(V, C)
\end{equation}
and
\begin{equation}\label{Aut0Iso}
    \Aut^0(V_0, C_0) \times \Aut^0(V_1, C_1) \stackrel{\sim}{\to} \Aut^0(V, C).
\end{equation}
\end{lemma}
\begin{proof}
Let $g_i \in \Aut^1(V_i, C_i)$, $i \in \{0,1\}$. It is clear that the map $g_0 \times g_1 \in \GL(V)$ defined by $(g_0 \times g_1)(x_0, x_1)=g_0(x_0)+g_1(x_1)$ for $x_i \in V_i$ belongs to $\Aut(V, C)$. In order to show that $g_0 \times g_1 \in \Aut^1(V, C)$, suppose that $V = V'_0 \oplus V'_1$ is an order direct sum decomposition. \Cref{osumc} yields a common refinement \eqref{00011011}, hence $V_i \cap V'_j$ is a projection band in $V_i$ for $i,j \in \{0,1\}$; since $g_i \in \Aut^1(V_i, C_i)$ we have $g_i[V_i \cap V'_j]=V_i \cap V'_j$. It follows that
\begin{equation}
    (g_0 \times g_1)[V'_j] = g_0[V_0 \cap V'_j] \oplus g_1[V_1 \cap V'_j] = (V_0 \cap V'_j) \oplus (V_1 \cap V'_j) = V'_j.
\end{equation}
Therefore $g_0 \times g_1 \in \Aut^1(V, C)$.\\
\ind Conversely, let $g\in \Aut^1(V, C)$. Because $g$ preserves all projection bands, we have $g[V_i]=V_i$. Let $g_i \in \GL(V_i)$ be the restriction of $g$ to $V_i$. We claim that $g_i \in \Aut^1(V_i, C_i)$. Since $g[V_+]=V_+$ and $(V_i)_+ = V_i \cap V_+$, we have $g_i[(V_i)_+]=(V_i)_+$, hence $g_i \in \Aut(V_i, C_i)$. To show $g_i \in \Aut^1(V_i, C_i)$, suppose that $V_0 = V_{00} \oplus V_{01}$ and $V_1 = V_{10} \oplus V_{11}$ are order direct sums. Then $V = V_{00}\oplus V_{01} \oplus V_{10} \oplus V_{11}$, hence $V_{ij}$ is a projection band in $V$ for $i,j\in \{0,1\}$. Because $g\in \Aut^1(V, C)$ is projection band preserving, we find that $g_i[V_{ij}]=g[V_{ij}]=V_{ij}$. This shows that $g_i \in \Aut^1(V_i, C_i)$. We conclude that \eqref{Aut1Iso} is a bijective group homomorphism.\\
\ind We claim that there exists an isomorphism of Lie algebras
\begin{align}\label{autiso2}
    \aut(V_0, C_0) \oplus \aut(V_1, C_1) \stackrel{\sim}{\to} \aut(V, C), \\
    (X_0, X_1) \mapsto X_0 + X_1. \notag
\end{align}
Clearly, this map is a continuous Lie algebra isomorphism onto its image, hence it suffices to prove surjectivity. Let $X \in \aut(V, C)$, so that $e^{tX}\in \Aut(V, C)$ for all $t\in \R$. Using \Cref{scosum} we see that $e^{tX}[V_i]\subset V_i$ for all $t\in \R$, and differentiation gives $X[V_i]\subset V_i$. Let $X_i \in \Lc(V_i)$ be the restriction of $X$ to $V_i$. Then for $x_0 \in C_0$, $x_1 \in C_1$ and $t\in \R$ we have
$$e^{tX_0}x_0+e^{tX_1}x_1 = e^{tX}(x_0+x_1)\in C = C_0 \times C_1,$$
from where $e^{tX}[C_i] \subset C_i$ for $i\in \{0,1\}$. It follows that $X_i \in \aut(V_i, C_i)$ and surjectivity is established.\\
\ind Since the exponential mappings of $\Aut^1(V_0,C_0)\times \Aut^1(V_1, C_1)$ and of $\Aut(V, C)$ are local analytic diffeomorphisms at $0$ and intertwine \eqref{Aut1Iso} with \eqref{autiso2}, it follows that the former map is a local analytic diffeomorphism at the identity. Since it is also a bijective group homomorphism, it is an analytic isomorphism of Banach--Lie groups. It restricts to an isomorphism of the respective connected components of the identity, which are $\Aut^0(V_0, C_0) \times \Aut^0(V_1, C_1)$ and $\Aut^0(V, C)$.
\end{proof}

\begin{example}\label{Aut0notnormal}
Note that in general $\Aut(V, C)$ is not normal in $\Aut(C, d_T)$. For example, let $(V, C) = (\R^2, \R^2_{>0})$ and define $S,T\colon C \to C$ by $S(x,y)=(x^{-1},y)$ and $T(x,y)=(y,x)$. Then $(STS)(x,y)=(y^{-1}, x^{-1})$, so $T \in \Aut(V, C)$ but $STS^{-1}=STS \not\in \Aut(V, C)$.
\end{example}

\begin{corollary}\label{BPBCor}
The group $\Aut^1(V, C)$ is normal in $\Aut(C, d_T)$.
%$\Aut^0(C)$ (or the subgroup generated by all strongly continuous $1$-parameter subgroups) is a normal subgroup of $\Aut(C, d_T)$
\end{corollary}
\begin{proof}
The kernel of the natural homomorphism from $\Aut(V, C)$ to the permutation group on $\PrBands(V)$ is $\Aut^1(V, C)$, so $\Aut(V, C)$ normalizes $\Aut^1(V, C)$. We now consider $\rho_{E} \in J_v$, where $E \in \JBands(V)$ is a JB-projection band with unit element $e = \pi_E(v)$, and $F := E^{\perp} \in \PrBands(V)$ is its complement.\\
\ind Let $T\in \Aut^1(V, C)$, so by virtue of the isomorphism \eqref{Aut1Iso} we have $T = T_0 \times T_1$ for some $T_0 \in \Aut^1(F, F^{\circ}_+)$ and $T_1 \in \Aut^1(E, E^\circ_+)$. 
Since $E$ is a JB-algebra, we can write $T_1 = U_x \circ T'$ for suitable $x\in E^{\circ}_+$ and $T' \in \Aut(E, E^{\circ}_+, e)$. Since $U_x \in \Aut^0(E, E^{\circ}_+) \subset \Aut^1(E, E^{\circ}_+)$, also $T' \in \Aut^1(E, E^{\circ}_+, e)$. Then $j_E$ centralizes $T'$, while $(j_E \circ U_x \circ j_E)(z)=(U_x(z^{-1}))^{-1}=U_{x^{-1}}(z)$ for $z\in E^{\circ}_+$. We find that $T'_1 := j_E \circ T|_E \circ j_E = U_{x^{-1}} \circ T' \in \Aut^1(E, E^{\circ}_+)$. Since $\rho_E = \Id_{E^{\perp}} \times j_E$, we conclude that $$\rho_E \circ T \circ \rho_E^{-1} = T_0 \times T'_1 \in \Aut^{1}(F, F^{\circ}_+) \times \Aut^{1}(E, E^{\circ}_+) = \Aut^1(V, C).$$
%Let $j$ be the symmetry of $E$ at $v$ and $s(x)=U_{T(v)}(x^{-1}$ the symmetry of $E$ at $T(v)$. Then for $x\in E^{\circ}_+$ we have $j_E(T(j_E(x)))=j_E(T(x^{-1}))=j_E(U_{T(x)}(x^{-1}))
%= j_E \circ s = 
\Cref{dsp} asserts that $\Aut(C, d_T)$ is generated by $\Aut(V, C) \cup J_v$, which is included in the normalizer of $\Aut^1(V, C)$ by what we have just shown.
\end{proof}

\begin{lemma}\label{GNS}
Let $G$ be a group, $N$ a subgroup and $S$ a subset such that $G$ is generated by $N \cup S$. Suppose that $N$ is endowed with a structure of Banach--Lie group. Assume that each $s\in S$ normalizes $N$ and that the conjugation map $\Int(s)\colon N \to N$, $\Int(s)(x) = sxs^{-1}$ is an analytic diffeomorphism of $N$. Then $N$ is normal in $G$ and $G$ has a unique structure of Banach--Lie group such that the inclusion map $N \to G$ is an analytic isomorphism onto an open subgroup of $G$.
\end{lemma}
\begin{proof}
The set of elements of $G$ normalizing $N$ and inducing via conjugation an analytic diffeomorphism of $N$ is closed under inverses and multiplication, contains $S$ by assumption and $N$ since the group operations of $N$ are analytic. Therefore, we may suppose without loss of generality that $S = G$, whence $N$ is normal. In this case, this result can be found in \cite[Cor. II.2.3]{NeebTow}.
\end{proof}

\begin{lemma}\label{djpk-1}
Let $V$ be a JB-algebra with identity element $v$ and open cone $C$. Let $j\in \Aut(C, d_T)$ be its inversion map, given by $j(x)=x^{-1}$ for each $x\in C$. Then $\Int(j)\colon \Aut(V, C) \to \Aut(V, C)$, $\Int(j)(g)=jgj^{-1}=jgj$ is an involutive isomorphism of the Banach--Lie group $\Aut(V, C)$.
\end{lemma}

\begin{proof}
First, note that $j=j^{-1}$, and for each gauge-preserving bijection $T \in \Aut(V, C)$, the map $jTj$ is also a gauge-preserving bijection of $C$. Therefore, $\Int(j)\colon \Aut(V, C) \to \Aut(V, C)$ is well-defined.\\
\ind According to \cite[Cor. 22.30]{UpmeierSBMF}, the Banach--Lie algebra of $\Aut(V, C)$ admits the topological direct sum decomposition
\begin{equation}\label{autTds}
\aut(V, C) = \aut(V, C, v) \oplus T_V,
\end{equation}
where
\begin{equation}
\aut(V, C, v) = \{\delta \in \aut(V, C): \delta(v) = 0\}, \quad T_V = \{T_x: x \in V\},
\end{equation}
and $T_x\colon V \to V$ is the multiplication map $T_x(y) := x\circ y$. 
Note that this is a topological direct sum, because the projection onto $\aut(V, C, v)$ is given by %$\aut(V, C) \to \aut(V, C, v)$, 
$\delta \mapsto \delta - T_{\delta(v)}.$ Moreover, $U_{\exp x} = \exp(T_{2x})$ for each $x \in V$ \cite[Cor. 22.8*]{UpmeierSBMF} and $(U_y(z))^{-1}=U_{y^{-1}}(z^{-1})$ for all $y,z\in C$.\\
\ind Now consider the mapping
\begin{align*}
    \phi \colon \aut(V, C, v) \oplus T_V &\to \Aut(V, C),\\
    (\delta, T_x) &\mapsto \exp (\delta) \exp(T_x) = \exp(\delta)U_{\exp (x/2)}.
\end{align*}
This map is a local diffeomorphism at $0$, because its derivative at $0$ is the isomorphism in \eqref{autTds}. For $T\in \Aut(V, C, v)$ and $y, z\in C$ we have, using the fact that $T$ is a Jordan automorphism of $V$, that
$jT j(z)=jT(z^{-1})=j(T(z)^{-1})=T(z)$ and
$j U_y j(z) = (U_y(z^{-1}))^{-1}=U_{y^{-1}}(z)$.
Since $\exp(x/2)^{-1}=\exp(-x/2)$, it follows that
\begin{equation}
    j \phi(\delta, T_x)j = j \exp(\delta)U_{\exp (x/2)} j =
    (j\exp(\delta)j)(j U_{\exp(x/2)} j)=\exp(\delta)U_{\exp(-x/2)}=\phi(\delta, T_{-x}).
\end{equation}
We conclude that the automorphism of $\Aut(V, C)$ given by $\Int(j)$ is a diffeomorphism on a neighborhood $U$ of the identity $\Id_V \in \Aut(V, C)$. 
If $s \in \Aut(V, C)$, then for $x\in sU$ we have $\Int(j)(x)=\Int(j)(s)\Int(j)(s^{-1}x)$, so that $\Int(j)|_{sU}=\ell_{\Int(j)s}\Int(j)|_U \circ \ell_{s^{-1}}$. It follows that $\Int(j)$ is an involutive diffeomorphism of $\Aut(V, C)$.
\end{proof}

\begin{proposition}\label{LemInt(rho)}
Let $(V, C, v)$ be a complete order unit space and let $V_1 \in \JBands(V)$. Then $\Int(\rho_{V_1})\colon \Aut^1(V, C) \to \Aut^1(V, C)$ is analytic.
\end{proposition}
\begin{proof}
Let $V_0$ be the complement of $V_1$, so $V = V_0 \oplus V_1$. It suffices to show that $\Int(\rho)$ is analytic on the identity component $\Aut^0(V, C)$ of $\Aut^1(V, C)$. In view of \eqref{Aut0Iso} we have an isomorphism of Banach--Lie groups
\begin{equation}
\Aut^0(V, C) = \Aut^0(V_0, C_0) \times \Aut^0(V_1, C_1), \quad  g \mapsto (g|_{V_0}, g|_{V_1}).
\end{equation}
Under this isomorphism, we have $\Int(\rho) = \Int(\Id_{C_0}) \times \Int(j_{V_1}) = \Id \times \Int(j_{V_1})$. It therefore suffices to prove that $\Int(j_{V_1})$ is an analytic isomorphism of $\Aut^0(V_1, C_1)$. Since $V_1$ is isomorphic to a JB-algebra, according to \Cref{djpk-1}, the map $\Int(j_{V_1})\colon \Aut(V_1, C_1) \to \Aut(V_1, C_1)$ is analytic, hence so is its restriction to the identity component $\Aut^0(V_1, C_1)$. This completes the proof of the proposition.
\end{proof}

The following theorem achieves the main aim of this section. We first show in part (1) that the Thompson isometry group is naturally a Banach--Lie group by applying \Cref{GNS} to the group $\Aut^1(V, C)$ of projection band preserving linear order automorphisms of $(V, C)$. We then deduce in part (2) the same result for the Hilbert isometry group, which is a quotient of a subgroup of the Thompson isometry group by virtue of \Cref{Satz}. We herewith confirm a conjecture of de la Harpe \cite[p. 103]{DlH} for complete Hilbert geometries of arbitrary dimension.

\begin{theorem}\label{BLgroupTHM}
Let $(V, C, v)$ be a complete order unit space.
\begin{enumerate}[label={\upshape(\arabic*)}]
    \item The Thompson isometry group $\Aut(C, d_T)$ can be given a topology and an analytic structure such that it becomes a Banach--Lie group with Lie algebra $\aut(V, C)$.
    \item The Hilbert isometry group $\Aut(\P(C), d_H)$ can be given a topology and an analytic structure such that it becomes a Banach--Lie group with Lie algebra $\aut(V, C)/ \R \Id_V$.
\end{enumerate}
\end{theorem}
\begin{proof}
(1) Let $G = \Aut(C, d_T)$. Using \Cref{UpmAut} we give its subgroup $\Aut(V, C)$ the structure of Banach--Lie group with Lie algebra $\aut(V, C)$. It follows from \Cref{scosum} that the group $N := \Aut^1(V, C)$ is an open subgroup of $\Aut(V, C)$, hence $N$ inherits a structure of Banach--Lie group. Moreover, \Cref{BPBCor} gives that $N$ is normal in $\Aut(C, d_T)$. We are going to apply \Cref{GNS} to the normal subgroup $N \subset G$ and the set $S := \Aut(V, C) \cup J_v$, where $J_v = \{\rho_E: E \in \JBands(V)\}$. Let $g\in S$; it is to be shown that $\Int(g)\colon N \to N$ is analytic. In the case that $g = \rho_E \in J_v$ with $E\in \JBands(V)$, we showed this in \Cref{LemInt(rho)}. It is also clear in case $g\in \Aut(V, C)$, because $N$ is an open Banach--Lie subgroup of $\Aut(V, C)$. Now, it follows from \Cref{dsp} that the Thompson isometry group $G = \{T\rho_E: T\in  \Aut(V, C), \rho_E \in J_v\}$ is generated by $S$. Note that by construction, $\Aut(V, C)$ is an open Banach--Lie subgroup of $\Aut(C, d_T)$.\\
(2) We define the open subgroup $G'$ of $G$ as follows. If each Hilbert isometry is induced by a gauge-preserving bijection, we let $G' := \Aut(V, C)$; otherwise, we let $G'$ be the subgroup consisting of all gauge-preserving and gauge-reversing bijections of $C$, which contains $\Aut(V, C)$ as a subgroup of index $2$. Let $$H := \{\lambda \Id_C: \lambda > 0\} \subset \Aut(V, C)$$ be the group of \emph{homotheties} of $C$. In each case, $H$ is a normal subgroup of $G'$. Since homotheties induce the identity on $\P(C)$, we obtain by \Cref{Satz} an isomorphism of abstract groups
\begin{equation}
  G'/H \stackrel{\sim}{\to} \Aut(\P(C), d_H).  
\end{equation}
\ind Now $H$ is a Banach--Lie group whose Lie algebra $\mathfrak{h} := \R \cdot \Id_V$ is complemented in $\mathfrak{g} := \aut(V, C)$ by the Hahn--Banach theorem. It follows that $H$ is a closed split normal Banach--Lie subgroup of $G'$. 
By \cite[Satz 13.1]{Mais} (see also \cite[Ch.~III, Sect.~1.6, Prop.~11(i)]{Bourbaki72} and \cite[Thm. II.2]{GlNe}), the topological quotient group $G'/H$ can be given a structure of Banach--Lie group with Lie algebra 
\begin{equation}
\mathfrak{g}/\mathfrak{h} := \aut(V, C)/\R \Id_V.
\end{equation}
We transport this structure along the isomorphism $G'/H \cong \Aut(\P(C), d_H)$ and conclude.
% and denote its image $N$. We give $N$ the structure of Banach--Lie group such that the above map is an isomorphism onto $N$.
% By \Cref{Satz}, $N$ is a normal subgroup of index $1$ or $2$ in $\Aut(\P(C), d_H)$. If the index is $1$, we are done. If the index is $2$, let $j$ be the $d_T$-symmetry of $C$ around $v$ and let $s$ be the $d_H$-symmetry of $\P(C)$ around $[v]$, so that $s([x])=[j(x)]$ for all $x\in C$. We are going to apply \Cref{GNS} with $S = \{s\}$.\\
% \ind Note that for $h\in H$ we have $\Int(j)(h)=h^{-1} \in H$, from where $\Int(j)$ induces an automorphism of $N=\Aut(V, C)/H$, which is seen to be $\Int(s)$. Since $\Int(j)\colon \Aut(V, C) \to \Aut(V, C)$ is analytic, and the map $\Aut(V, C) \to N$ is a surjective analytic submersion, it follows that $\Int(s)$ is an analytic diffeomorphism. We conclude using \Cref{GNS} that $\Aut(\P(C), d_H)$ has a unique structure of Banach--Lie group such that $N$ is an open subgroup, with common Lie algebra $\mathfrak{g}/\mathfrak{h} = \aut(V, C)/\R \Id_V$.  
\end{proof}

%It is clear from the proof that $\Aut(V, C)$ is an open subgroups of $\Aut(C, d_T)$, and hence $\Aut(\P(V), \P(C))$ is an open subgroup of $\Aut(\P(C), d_H)$, proving \Cref{IntroThm3}. 

\section*{Acknowledgements}
Cormac Walsh was partially funded by ANR-23-CE40-0012-03.\\
\\
The authors are grateful to Hendrik Lenstra for helpful conversations about \Cref{HgOUSSec} and for suggesting \Cref{HendrikCor}.

\section*{AI disclosure}
The work on this article started in the spring of 2025 and was for the major part carried out without the aid of AI models. In fall 2027, the authors attempted to obtain a proof of \Cref{Satz} using ChatGPT-5.6 Pro Max, but initially this did not yield meaningful progress. Later, ChatGPT-5.6 Plus High did succeed in proving \Cref{gRProp} (the statement of this proposition was provided by the authors), but only after it was given the hint to use the Bishop--Phelps--Bollobás theorem. Moreover, Claude Opus High 5.5 gave a proof of \Cref{OpenLem}, \Cref{BusemannFactorUniqueness} and \Cref{ProjSym}, which was later simplified by the authors. Finally, Claude was used to scan and fix typos and errors. The authors have written the article manually and did not use AI systems to draft or write parts of this article. The authors take full responsibility for the mathematical contents of this article. 

\bibliography{references}

\end{document}